\documentclass[leqno,12pt]{article} 
\usepackage{amsmath, amssymb}
\usepackage{amsthm} 
 \usepackage{stmaryrd}
 \usepackage[all]{xy}
 \usepackage{yhmath}

 \allowdisplaybreaks[4]
\newcommand{\vv}{\mathrm{v}}
\newcommand{\cc}{\mathrm{c}}
\newcommand{\hh}{\mathrm{h}}
\newcommand{\sal}{\mathrm{sal}}

\theoremstyle{plain} 
\newtheorem{theorem}{\indent\sc Theorem}[section]
\newtheorem{lemma}[theorem]{\indent\sc Lemma}
\newtheorem{corollary}[theorem]{\indent\sc Corollary}
\newtheorem{prop}[theorem]{\indent\sc Proposition}

\theoremstyle{definition} 
\newtheorem{defn}[theorem]{\indent\sc Definition}
\newtheorem{rem}[theorem]{\indent\sc Remark}
\newtheorem{example}[theorem]{\indent\sc Example}

\makeatletter
\def\address#1#2{\begingroup
\noindent\parbox[t]{7.8cm}{%
\small{\scshape\ignorespaces#1}\par\vskip1ex
\noindent\small{\itshape E-mail address}%
\/: #2\par\vskip4ex}\hfill%
\endgroup}%
\makeatother
\title{\uppercase{Koszul-Vinberg structures on Left-symmetric algebroids and their associated Poisson structures}} 
\author{
\bigskip \\
\textsc{Naoki Kimura and Tomoya Nakamura$^{*}$} 
}
\date{} 
\begin{document}

\maketitle

\footnote{ 
$^{*}$The second author was partially supported by JSPS KAKENHI Grant Number JP23K12977, JP26K16988.
}

\begin{abstract}
A Koszul-Vinberg manifold is a generalization of a Hessian manifold, and their relation is similar to the relation between Poisson manifolds and symplectic manifolds.  
Koszul-Vinberg structures and Poisson structures on manifolds extend to the structures on algebroids. 

It is known that a Riemannian manifold $M$ with a flat connection yields a Hermitian structure on its tangent bundle $TM$.   
This gives a correspondence between Hessian structures on $M$ and K\"{a}hler structures on $TM$. 

In this paper, we consider a generalization of this correspondence.  
We show that there is a correspondence between Koszul-Vinberg structures on a left-symmetric algebroid $A$ and Poisson structures on its prolonged Lie algebroid ${\mathcal{L}A}$.  
We also present several variations of such correspondence; 
a correspondence between compatible pairs of Koszul-Vinberg structures and compatible pairs of Poisson structures;  
a correspondence between Koszul-Vinberg-Nijenhuis structures and Poisson-Nijenhuis structures.  
Furthermore, we give a correspondence between Jacobi-Koszul-Vinberg structures and Jacobi structures.


  \end{abstract}




\section{Introduction}

A Poisson manifold is a generalization of a symplectic manifold and a non-degenerate Poisson manifold is equivalent to a symplectic manifold.  A Jacobi manifold, which is also a generalization of a contact manifold, is a further generalization of a Poisson manifold.  Poisson and Jacobi structures on manifolds extend to the structures on Lie and Jacobi algebroids respectively.  
These structures are defined as skew-symmetric tensor fields on algebroids.   
The Poissonization of a Jacobi structure on a Jacobi algebroid $(A,\phi_0)$ yields a Poisson structure on a Lie algebroid $A\times \mathbb{R}$.  The Poissonization of a Jacobi structure is a generalization of the symplectization of a contact structure. 

A Koszul-Vinberg manifold was introduced in \cite{BB2} (it is called a contravariant pseudo-Hessian manifold in \cite{BB2}) as a generalization of a (pseudo-)Hessian manifold. Their relation is similar to the relation between Poisson manifolds and symplectic manifolds.  A non-degenerate Koszul-Vinberg manifold is equivalent to a (pseudo-)Hessian manifold.  
In \cite{KN}, the authors introduced a Jacobi-Koszul-Vinberg manifold as a further generalization of a Koszul-Vinberg manifold.  
Koszul-Vinberg and Jacobi-Koszul-Vinberg structures on manifolds also extend to the structures on left-symmetric and Jacobi-left-symmetric algebroids, respectively.  
These structures on algebroids are defined as symmetric tensor fields and are regarded as symmetric analogs of Poisson and Jacobi structures, respectively. 
The Koszul-Vinbergization of a Jacobi-Koszul-Vinberg structure, which is an analogy of the Poissonization of a Jacobi structure, is also defined in \cite{KN}.  
There are studies on Koszul-Vinberg structures in terms of analogy of Poisson geometry such as \cite{ABB1}, \cite{ABB2}, \cite{BB2} and \cite{WLS}. 

For a pair $(g,\nabla)$ of a Riemannian metric and a flat and torsion-free affine connection on a manifold $M$, one can define a Hermitian structure $(J,\bar{g},\omega)$ on its tangent bundle $TM$.  This construction of the Hermitian structure on $TM$ is called the Dombrowski's construction. Shima \cite{Shi2} proved that in Dombrowski's construction, the pair $(g,\nabla)$ satisfies the Codazzi equation if and only if the fundamental $2$-form $\omega$ is closed.  This gives a correspondence between Hessian structures on $M$ and K\"{a}hler structures on $TM$. 

In this paper, we consider a generalization of this correspondence.  
We show that there is a correspondence between Koszul-Vinberg structures on a left-symmetric algebroid $A$ and Poisson structures on its prolonged Lie algebroid ${\mathcal{L}A}$.  
We remark that Abouqateb, Boucetta and Bourzik \cite{ABB1} already found a correspondence between Koszul-Vinberg structures on an affine manifold ($M,\nabla$) and Poisson structures on its tangent bundle $TM$.  Since Koszul-Vinberg structures on an affine manifold ($M,\nabla$) are regarded as the structures on the standard left-symmetric algebroid $TM_\nabla$, we extend the correspondence for Koszul-Vinberg structures on a general left-symmetric algebroid.  
We also present several variations of this correspondence;
a correspondence between compatible pairs of Koszul-Vinberg structures on a left-symmetric algebroid $A$ and compatible pairs of Poisson structures on ${\mathcal{L}A}$;  
a correspondence between Koszul-Vinberg-Nijenhuis structures on a left-symmetric algebroid $A$ and Poisson-Nijenhuis structures on ${\mathcal{L}A}$.  
Furthermore, we give a correspondence between Jacobi-Koszul-Vinberg structures on a Jacobi-left-symmetric algebroid ($A,\phi_0$) and Jacobi structures on a Jacobi algebroid $(\mathcal{L}A,\phi_0^\hh)$.  
Moreover, we prove that these correspondences are ``preserved"
under the Koszul-Vinbergization of a Jacobi-Koszul-Vinberg structure and the Poissonization of a Jacobi structure.  
In addition, we present examples of Jacobi-Koszul-Vinberg structures on $\mathbb{R}^2$, their Koszul-Vinbergizations on $\mathbb{R}^3$, the corresponding Jacobi structures on $\mathbb{R}^5 \cong T\mathbb{R}^2\oplus \mathbb{R}$, and the corresponding Poisson structures on $\mathbb{R}^6 \cong T\mathbb{R}^3$.

This paper is organized as follows.  In Section \ref{Preliminaries}, we recall the definitions and properties of several notions such as Lie algebroids, Poisson structures, left-symmetric algebroids and Koszul-Vinberg structures.  
In Subsection \ref{Lie algebroids and Poisson structures}, we review the definitions of Lie algebroids,  the prolongation of a Lie algebroid, Poisson structures, compatible pair of two Poisson structures, and Poisson-Nijenhuis structures. 
In Subsection \ref{Correspondence between Hessian and Kahler structures}, we explain a correspondence between Hessian structures on a manifold $M$ and K\"{a}hler structures on $TM$. 
In Subsection \ref{Affine connections on Lie algebroids}, we recall the definition of affine connections on Lie algebroids and the fact that an affine connection on a Lie algebroid gives a decomposition of the prolongation of the Lie algebroid into the vertical bundle and the horizontal bundle. 
In Subsection \ref{Left-symmetric algebroids and Koszul-Vinberg structures}, we describe the definitions of Koszul-Vinberg manifolds, left-symmetric algebroids, Koszul-Vinberg structures, compatible pair of two Koszul-Vinberg structures and Koszul-Vinberg-Nijenhuis structures on left-symmetric algebroids. We explain a correspondence between Koszul-Vinberg structures on an affine manifold $(M,\nabla)$ and Poisson structures on $TM$ whose symplectic leaves admit K\"{a}hler structures. 
In Subsection \ref{Jacobi algebroids and Jacobi structures}, we review the definitions of Jacobi algebroids and Jacobi structures, which are generalizations of Lie algebroids and Poisson structures, respectively.  We describe the Poissonization of a Jacobi structure at the end of Subsection \ref{Jacobi algebroids and Jacobi structures}. 
In Subsection \ref{Jacobi-left-symmetric algebroids and Jacobi-Koszul-Vinberg structures}, we introduce a Jacobi-left-symmetric algebroid as a generalization of a left-symmetric algebroid.  We define a Jacobi-Koszul-Vinberg structure on a Jacobi-left-symmetric algebroid as a generalization of a Koszul-Vinberg structure on a left-symmetric algebroid.  We remark that a Jacobi-Koszul-Vinberg structure on a Jacobi-left-symmetric algebroid $A$ induces a Jacobi-left-symmetric algebroid structure on its dual bundle $A^*$.  We also define the Koszul-Vinbergization of a Jacobi-Koszul-Vinberg structure as an analogy to the Poissonization of a Jacobi structure.  At the end of Section \ref{Preliminaries}, we give the definition of a Jacobi-Koszul-Vinberg manifold, which is considered as a symmetric analogue of a Jacobi manifold.  
In Section \ref{Koszul-Vinberg structures on left-symmetric algebroids and their associated Poisson structures}, we prove that there is a correspondence between Koszul-Vinberg structures on a left-symmetric algebroid $A$ and Poisson structures on the prolongation $\mathcal{L}A$ of $A$.
In Section \ref{Koszul-Vinberg structures with compatible structures on left-symmetric algebroids and their associated Poisson structures with compatible structures}, we show that the correspondence in Section \ref{Koszul-Vinberg structures on left-symmetric algebroids and their associated Poisson structures} preserves several compatible structures with Koszul-Vinberg and Poisson structures.
 In Subsection \ref{Compatible Koszul-Vinberg structures 
and their associated compatible Poisson structures}, we prove that there is a correspondence between compatible Koszul-Vinberg pairs on a left-symmetric algebroid and compatible Poisson pairs on its prolonged Lie algebroid.
 In Subsection \ref{Koszul-Vinberg-Nijenhuis structures 
and their associated Poisson-Nijenhuis structures}, we prove that a correspondence between Koszul-Vinberg-Nijenhuis structures on a left-symmetric algebroid and Poisson-Nijenhuis structures on its prolonged Lie algebroid.
In Section \ref{Isomorphisms between several algebroids}, we verify several algebroid isomorphisms, which are used in Section \ref{Jacobi-Koszul-Vinberg structures on Jacobi-left-symmetric algebroids and their associated Jacobi structures}.
In Section \ref{Jacobi-Koszul-Vinberg structures on Jacobi-left-symmetric algebroids and their associated Jacobi structures}, we prove that there is a correspondence between Jacobi-Koszul-Vinberg structures on a Jacobi-left-symmetric algebroid $(A,\phi_0)$ and Jacobi structures on its prolonged Jacobi algebroid $(\mathcal{L}A,\phi_0^\hh)$ of $(A,\phi_0)$. 
Moreover, we prove that for any Jacobi-Koszul-Vinberg manifold, the Poisson structure corresponding to the Koszul-Vinbergization of the Jacobi-Koszul-Vinberg structure coincides with the Poissonization of the Jacobi structure corresponding to the Jacobi-Koszul-Vinberg structure.

\section{Preliminaries}\label{Preliminaries}
In this section, we recall the definitions and properties of several notions such as Lie, left-symmetric, Jacobi and Jacobi-left-symmetric algebroids, as well as Poisson, Koszul-Vinberg, Jacobi and Jacobi-Koszul-Vinberg structures on algebroids. 

\subsection{Lie algebroids and Poisson structures}\label{Lie algebroids and Poisson structures}
A {\it Lie algebroid} over a manifold $M$ is a vector bundle
$p_A:A\rightarrow M$ equipped with a Lie bracket 
$[\cdot,\cdot]_{A}:\Gamma (A)\times \Gamma(A)\rightarrow \Gamma (A)$ 
and a bundle map $\rho_{A}:A\rightarrow TM$ over $M$, called the {\it anchor}, satisfying the following condition: for any $X,Y$ in $\Gamma (A)$ and $f$ in $C^{\infty }(M)$,
 \begin{align*}
[X,fY]_{A}=f[X,Y]_{A}+(\rho_{A}(X)f)Y,
 \end{align*}
where we denote the map $\Gamma(A)\rightarrow \Gamma(TM)=\mathfrak{X}(M)$ induced by the anchor, the same symbol $\rho_{A}$. 
For any Lie algebroid $(A,[\cdot,\cdot]_A,\rho_A)$ over $M$, it follows that for any $X$ and $Y$ in $\Gamma(A)$,
 \begin{align*}
\rho_A([X,Y]_{A})=[\rho_A(X),\rho_A(Y)],
 \end{align*}
where the bracket on the right hand side is the usual Lie bracket on $\mathfrak{X}(M)$.

Let $(A,[\cdot,\cdot]_A,\rho_A)$ be a Lie algebroid over $M$, $(B,[\cdot,\cdot]_B,\rho_B)$ a Lie algebroid over $N$ and $f:M\rightarrow N$ a diffeomorphism. A bundle map $F:A\rightarrow B$ over $f:M\rightarrow N$
is a {\it Lie algebroid homomorphism} from $(A,[\cdot,\cdot]_A,\rho_A)$ to $(B,[\cdot,\cdot]_B,\rho_B)$ if it satisfies
\begin{align*}
F([X,Y]_A)&=[F(X),F(Y)]_B\qquad  (X,Y\in \Gamma(A)),\\
Tf\circ\rho_A&=\rho_B\circ F:A\rightarrow TN,
\end{align*}
where $Tf:TM\rightarrow TN$ is the tangent map of $f$. A Lie algebroid homomorphism $(F,f)$ is a {\it Lie algebroid isomorphism} if it is also a bundle isomorphism. We say that $(A,[\cdot,\cdot]_A,\rho_A)$ and $(B,[\cdot,\cdot]_B,\rho_B)$ are {\it Lie algebroid isomorphic} if there exists a Lie algebroid isomorphism between them, denoted by $(A,[\cdot,\cdot]_A,\rho_A)\cong(B,[\cdot,\cdot]_B,\rho_B)$.

\begin{example}

For any manifold $M$, the tangent bundle $(TM,[\cdot,\cdot],\mbox{id}_{TM})$ is a Lie algebroid over $M$, where $[\cdot,\cdot]$ is the usual Lie bracket on the vector fields $\mathfrak{X}(M)=\Gamma(TM)$. We call $TM=(TM,[\cdot,\cdot],\mbox{id}_{TM})$ {\it the standard Lie algebroid} over $M$.
%
\end{example}

\begin{example}\label{A oplus R}
Let $A$ be a Lie algebroid over a manifold $M$ and set $A\oplus \mathbb{R}:=A\oplus(M\times \mathbb{R})$. 
Then $(A\oplus \mathbb{R},[\cdot,\cdot]_{A\oplus\mathbb{R}},\rho_{A}\circ\mbox{pr}_1)$ is also a Lie algebroid over $M$, where the bracket $[\cdot,\cdot]_{A\oplus\mathbb{R}}$ is defined by
\begin{align*}
[(X,f),(Y,g)]_{A\oplus\mathbb{R}}&:=([X,Y]_{A},\rho_{A}(X)g-\rho_{A}(Y)f)
\end{align*}
for any $(X,f),(Y,g)$ in $\Gamma(A\oplus \mathbb{R})\cong \Gamma(A)\times C^\infty(M)$ and the map $\mbox{pr}_1:A\oplus \mathbb{R}\rightarrow A$ is the canonical projection to the first factor. 
\end{example}

\begin{example}[\cite{IP} \cite{Mart} the prolongation of a Lie algebroid]\label{the prolongation of a Lie algebroid}
Let $p_A:A\rightarrow M$ be a vector bundle over $M$ and $([\cdot,\cdot]_A,\rho_A)$ a Lie algebroid structure on $A$. A vector bundle $\mathcal{L}A$ over $A$ is defined by the following: the total space of $\mathcal{L}A$ is the total space of the pull-back of $Tp_A:TA\rightarrow TM$ by the anchor map $\rho_A$, i.e.,
\begin{align*}
\mathcal{L}A:=\{(b,v)\in A\times TA\,|\, \rho_A(b)=Tp_{A}(v)\}.
\end{align*}
The projection $p_{\mathcal{L}A}:\mathcal{L}A\rightarrow A$ is given by $p_{\mathcal{L}A}(b,v):=p_{TA}(v)$ for any $(b,v)$ in $\mathcal{L}A$, where the map $p_{TA}: TA\rightarrow A$ is the tangent projection. 
It follows that $\mathrm{rank}\,\mathcal{L}A=2\:\mathrm{rank}\,A$. 
\\
Let $(x^1,\dots,x^n)$ be local coordinates on $M$, $\{e_1,\dots,e_m\}$ a local frame on $\Gamma(A)$ and $(x^1,\dots,x^n,y^1,\dots,y^m)$ local coordinates on $A$ defined by $\{e_1,\dots,e_m\}$, where $n:=\dim M$ and $m:=\mathrm{rank}\, A$. Then we can take 
$
\left\{\frac{\partial}{\partial x^1},\dots,\frac{\partial}{\partial x^n},\frac{\partial}{\partial y^1},\dots,\frac{\partial}{\partial y^m}\right\}
$ 
as a local frame on $\mathfrak{X}(A)(=\Gamma(TA))$. Moreover, we can take 
$
\left\{X_a:=(e_a\circ p_A,\rho_A(e_a)), V_a:=\left(0,\frac{\partial}{\partial y^a}\right)\right\}_{a=1}^m
$ 
as a local frame on $\Gamma(\mathcal{L}A)$. For any $\displaystyle s:=\sum_{a=1}^m s^ae_a$ in $\Gamma(A)$, we define the {\it vertical lift} $s^{\mathrm{v}}$ and the {\it complete lift} $s^{\mathrm{c}}$ as sections of $\mathcal{L}A$ as follows:
\begin{align*}
s^\vv=\sum_{a=1}^m s^aV_a,\qquad 
s^\cc=\sum_{a=1}^m \left(s^aX_a+\sum_{b=1}^m\left(\rho_A(e_b)s^a-\sum_{d=1}^mC_{db}^as^d\right)y^bV_a\right),
\end{align*}
where $C_{ab}^c$'s are functions on $M$ defined by $\displaystyle [e_a,e_b]_A=\sum_{c=1}^mC_{ab}^ce_c$. In particular,
\begin{align*}
e_a^\vv=V_a,\qquad 
e_a^\cc=X_a+\sum_{b,d=1}^mC_{ad}^b y^d V_b\left(=X_a+\sum_{d=1}^m y^d [e_a,e_d]_A^\vv\right).
\end{align*}
We define a Lie algebroid structure $([\cdot,\cdot]_{\mathcal{L}A},\rho_{\mathcal{L}A})$ on $\mathcal{L}A$ as follows. The anchor map $\rho_{\mathcal{L}A}:\mathcal{L}A\rightarrow TA$ is given by $\rho_{\mathcal{L}A}((b,v)):=v$ for any $(b,v)$ in $\mathcal{L}A$. Since the vertical lifts and the complete lifts generate $\Gamma(\mathcal{L}A)$, it is sufficient to define the Lie bracket $[\cdot,\cdot]_{\mathcal{L}A}$ for these lifts: for any $X$ and $Y$ in $\Gamma(A)$,
\begin{align}
[X^\vv,Y^\vv]_{\mathcal{L}A}:=0,\quad 
[X^\vv,Y^\cc]_{\mathcal{L}A}:=[X,Y]_A^\vv,\quad 
[X^\cc,Y^\cc]_{\mathcal{L}A}:=[X,Y]_A^\cc.\label{vvvccc}
\end{align}
A Lie algebroid structure on $\mathcal{L}A$ satisfying the conditions (\ref{vvvccc}) is unique. We call $\mathcal{L}A=(\mathcal{L}A,[\cdot,\cdot]_{\mathcal{L}A},\rho_{\mathcal{L}A})$ the {\it prolongation} of $A$.

For the standard Lie algebroid $A=TM$, the anchor map $\rho_{\mathcal{L}TM}:\mathcal{L}TM\rightarrow TTM$ is a Lie algebroid isomorphism. This implies that 
\begin{align*}
\mathcal{L}TM\cong TTM.
\end{align*}
\end{example}

Let $(A,[\cdot,\cdot]_A,\rho_A)$ be a Lie algebroid over $M$. The {\it Schouten bracket} on $\Gamma (\bigwedge ^*A)$ is defined similarly to the Schouten bracket $[\cdot ,\cdot ]$ on the multivector fields $\mathfrak{X}^*(M)$ and is denoted by the same symbol $[\cdot,\cdot]_A$ as the Lie bracket on $\Gamma (A)$. 
The {\it differential} of the Lie algebroid $A$ is an operator $d_A:\Gamma (\bigwedge ^k A^*)\rightarrow \Gamma (\bigwedge ^{k+1} A^*)$ defined by, for any $\omega $ in $\Gamma (\bigwedge^k A^*)$ and $X_0,\dots ,X_k$ in $\Gamma(A)$,
\begin{align*}
(d_A \omega)(X_0, \dots ,X_k)&=\sum_{i=0}^k(-1)^i\rho_A (X_i)(\omega(X_0,\dots ,\hat{X_i},\dots ,X_k))\nonumber \\
&\qquad+\sum _{i<j}^{}(-1)^{i+j}\omega ([X_i,X_j]_A , X_0,\dots ,\hat{X_i},\dots ,\hat{X_j},\dots ,X_k).
\end{align*}
The differential $d_A$ satisfies $d_A^2=0$. 
For any $X$ in $\Gamma (A)$, the {\it Lie derivative\index{Lie derivative}} $\mathcal{L}_X^A:\Gamma (\bigwedge ^k A^*)\rightarrow \Gamma (\bigwedge ^k A^*)$ is defined by the {\it Cartan formula} $\mathcal{L}_X^A:=d_A \iota _X +\iota _X d_A$ and $\mathcal{L}_X^A$ is extended on $\Gamma (\bigwedge ^*A)$ in the same way as the usual Lie derivative $\mathcal{L}_X$. Then it follows that $\mathcal{L}_X^AD=[X,D]_A$ for any $D$ in $\Gamma (\bigwedge^{*}A)$. 


A {\it Poisson structure} on a Lie algebroid $A$ over a manifold $M$ is a $2$-section $\pi$ in $\Gamma(\bigwedge^2 A)$ satisfying $[\pi,\pi]_A=0$. In particular, $\pi$ in $\Gamma(\bigwedge^2TM)$ is a {\it Poisson structure on $M$} if $\pi$ is a Poisson structure on $(TM,[\cdot,\cdot],\mathrm{id}_{TM})$. Then a pair $(M,\pi)$ is called a {\it Poisson manifold}. 
For a non-degenerate $\pi$ in $\Gamma(\bigwedge^2 A)$ and the corresponding non-degenerate $\omega$ in $\Gamma(\bigwedge^2 A^*)$, that is, $\omega^{\flat}=-(\pi^{\sharp})^{-1}$, $\pi$ is Poisson if and only if $d_A\omega=0$, i.e., $\omega$ is a {\it symplectic structure}. Here a bundle map $\pi^\sharp:A^{*}\rightarrow A$ over $M$ is defined by $\langle \pi^\sharp \xi,\eta\rangle:=\pi(\xi,\eta)$ and $\omega^\flat:A\rightarrow A^{*}$ over $M$ is defined by $\langle \omega^\flat X,Y\rangle:=\omega(X,Y)$.
For any $2$-section $\pi $ in $\Gamma (\bigwedge^2A)$, we define a skew-symmetric bilinear bracket $[\cdot,\cdot]_{\pi} $ on $\Gamma (A^*)$ by, for any $\xi,\eta$ in $\Gamma (A^*)$,
\begin{align}\label{pi bracket}
[\xi,\eta]_{\pi}:=\mathcal{L}_{\pi^\sharp \xi}^{A}\eta -\mathcal{L}_{\pi^\sharp \eta}^{A}\xi -d_{A}\langle \pi^\sharp \xi,\eta \rangle.
\end{align}
Moreover, it follows that
 \begin{align}\label{Schouten bracket of pi pi property}
[\pi ,\pi ]_{A}(\xi,\eta,\cdot)=2([\pi^\sharp \xi,\pi^\sharp \eta ]_{A}-\pi^\sharp[\xi,\eta]_{\pi}).
\end{align}
A triple $A^*_\pi:=(A^*,[\cdot,\cdot]_\pi,\rho_\pi)$, where $\rho_\pi:=\rho_A\circ\pi^\sharp$, is a Lie algebroid if and only if $\pi$ is Poisson on $(A, [\cdot,\cdot]_A,\rho_A)$. 

Two Poisson structures $\pi_1$ and $\pi_2$ on $A$ are {\it compatible} if $\pi_1+\pi_2$ is also Poisson. This condition is equivalent to $[\pi_1,\pi_2]_A=0$. By (\ref{Schouten bracket of pi pi property}), it follows that for any $\pi_1$ and $\pi_2$ in $\Gamma(\bigwedge^2A)$,
\begin{align}\label{Schouten bracket of pi1 pi2 property}
[\pi_1,\pi_2]_A(\xi,\eta,\cdot)=[\pi_1^\sharp \xi,\pi_2^\sharp \eta ]_{A}+[\pi_2^\sharp \xi,\pi_1^\sharp \eta ]_{A}-\pi_1^\sharp[\xi,\eta]_{\pi_2}-\pi_2^\sharp[\xi,\eta]_{\pi_1}   
\end{align}
for any $\xi$ and $\eta$ in $\Gamma(A^*)$.

A {\it Nijenhuis structure} on $A$ over $M$ is a $(1,1)$-section $N$ in $\Gamma(A^*\otimes A)$ satisfying $\mathcal{T}^A_N=0$, where $\mathcal{T}^A_N$ is defined by, for any $X$ and $Y$ in $\Gamma(A)$,
\begin{align*}
\mathcal{T}^A_N(X,Y):=[NX,NY]_A-N([NX,Y]_A+[X,NY]_A-N[X,Y]_A).
\end{align*}
For any $(1,1)$-section $N$ in $\Gamma (A^*\otimes A)$, we define a skew-symmetric bilinear bracket $[\cdot,\cdot]_N $ on $\Gamma (A)$ by, for any $X$ and $Y$ in $\Gamma (A)$,
\begin{align*}
[X,Y]_N:=[NX,Y]_A+[X,NY]_A-N[X,Y]_A.
\end{align*}
A triple $A_N:=(A,[\cdot,\cdot]_N,\rho_N)$, where $\rho_N:=\rho_A\circ N$, is a Lie algebroid if and only if $N$ is Nijenhuis on $(A, [\cdot,\cdot]_A,\rho_A)$. For the differential $d_N$ of a Lie algebroid $A_N$, it follows that $d_N=N^*d_A$.

A {\it Poisson-Nijenhuis structure} \cite{GU} on $A$ over $M$ is a pair consisting of a Poisson structure $\pi$ and a Nijenhuis structure $N$ on $A$ satisfying $\pi^\sharp \circ N^*=N\circ \pi^\sharp$ and $[\cdot,\cdot]_\pi^{N^*}=[\cdot,\cdot]_{N,\pi}$, where
\begin{align}
[\alpha,\beta]_\pi^{N^*}&=[N^*\alpha,\beta]_\pi+[\alpha,N^*\beta]_\pi-N^*[\alpha,\beta]_\pi,\label{bracket_pi^N*}\\
[\alpha,\beta]_{N,\pi}&=\mathcal{L}_{\pi^\sharp \alpha}^N \beta-\mathcal{L}_{\pi^\sharp \beta}^N \alpha-d_N\langle \pi^\sharp\alpha,\beta\rangle\label{bracket_N,pi}
\end{align}
for any $\alpha$ and $\beta$ in $\Gamma(A^*)$. Here $\mathcal{L}^N$ and $d_N$ are the Lie derivative and the differential on $A_N$, respectively. Then a 2-section $\pi_N$ defined by $\pi_N^\sharp:=\pi^\sharp \circ N$ is Poisson, and $\pi$ and $\pi_N$ are compatible. Moreover, for any $k=1,2,\dots$, a 2-section $\pi_{N^{k+1}}$ defined by $\pi_{N^{k+1}}^\sharp:=\pi_{N^k}^\sharp \circ N$ is Poisson and $N^k$ is Nijennhuis. Then for any $k,l=0,1,2,\dots$, $(\pi_{N^k},N^l)$ is a Poisson-Nijenhuis structure, where $\pi_{N^0}:=\pi$ and $N^0:=\mathrm{id}_A$, and $\pi_{N^{k}}$ and $\pi_{N^l}$ are compatible. The set of Poisson-Nijenhuis structures $\{(\pi_{N^k},N^l)\}$ is called the {\it hierarchy of Poisson-Nijenhuis structures} of $(\pi,N)$. 
In particular, $(\pi,N)$ is a {\it Poisson-Nijenhuis structure on $M$} if $(\pi,N)$ is a Poisson-Nijenhuis structure on $(TM,[\cdot,\cdot],\mathrm{id}_{TM})$. Then a triple $(M,\pi,N)$ is called a {\it Poisson-Nijenhuis manifold}. 
A pair $(\omega,N)$ is a {\it symplectic-Nijenhuis structure} if $\omega$ is a symplectic structure and $(\pi,N)$ is a Poisson-Nijenhuis structure, where $\pi$ is the corresponding non-degenerate Poisson structure to $\omega$. A triple $(\omega,N,J)$ is a {\it (pseudo-)K\"{a}hler-Nijenhuis structure} \cite{V} if $(\omega,N)$ is a symplectic-Nijenhuis structure and $(\omega,J)$ is a (pseudo-)K\"{a}hler structure.


The following proposition states a relation between a Lie algebroid and a Poisson manifold.

\begin{prop}[\cite{CMM}]\label{Theorem 5.3.2 in CMM}
Let $(A,[\cdot,\cdot]_A,\rho_A)$ be a Lie algebroid over $M$ and $p_{A^*}:A^*\rightarrow M$ the dual bundle of $A$. To each section $X$ in $\Gamma(A)$, we associate a function $\Phi_X$ in $C^\infty(A^*)$ by setting
\begin{align*}
\Phi_X(\xi):=\langle\xi,X_{p_{A^*}(\xi)}\rangle\quad (\xi\in A^*).
\end{align*}
Then there exists a unique Poisson structure $\Lambda$ on the total space $A^*$ such that
\begin{align*}
\Lambda(d\Phi_X,d\Phi_Y)=\Phi_{[X,Y]_A}\quad (X,Y\in \Gamma(A)).
\end{align*}
\end{prop}
The Poisson structure $\Lambda$ on $A^*$ is regarded as a generalization of the Lie-Poisson structure on the dual space $\mathfrak{g}^*$ of a Lie algebra $\mathfrak{g}$.

\subsection{Correspondence between Hessian and K\"{a}hler structures}\label{Correspondence between Hessian and Kahler structures}
A {\it statistical manifold} $(M, g, \nabla)$ is a (pseudo-)Riemannian manifold $(M,g)$ equipped with a torsion-free affine connection $\nabla$ on $M$
such that $\nabla g$ is totally symmetric, i.e., 
for any $X,Y,Z$ in $\mathfrak{X}(M)$,
\begin{equation}\label{Cod}
(\nabla_X g)(Y,Z)=(\nabla_Y g)(X,Z).
\end{equation}
The equation (\ref{Cod}) is called the {\it Codazzi equation}.

Let $(M, g)$ be a (pseudo-)Riemannian manifold and $\nabla$ an affine connection on $M$.  
The {\it dual connection} $\nabla^*$ of $\nabla$ with respect to $g$ is defined by, for $X,Y,Z$ in $\mathfrak{X}(M)$,
\begin{equation*}
X (g(Y,Z))=g(\nabla_X Y,Z)+g(Y,\nabla^*_X Z). 
\end{equation*}
It is known that for a torsion-free connection $\nabla$, 
the dual connection $\nabla^*$ is torsion-free if and only if $\nabla g$ is totally symmetric.  Hence, a statistical manifold is defined also as a quadruple $(M, g, \nabla, \nabla^*)$ such that both $\nabla$ and $\nabla^*$ are torsion-free. 

For a statistical manifold $(M, g, \nabla)$, 
the connection $\nabla$ is flat if and only if the dual connection $\nabla^*$ is flat.  
Therefore, a statistical manifold $(M, g, \nabla)$ with flat connection $\nabla$ is called a {\it dually flat manifold}.  
A dually flat manifold is also called a {\it Hessian manifold}, since it possesses a local coordinate system in which the metric $g$ is described as the Hessian matrix of some local function with respect to the local coordinates. 

An {\it affine manifold} $(M, \nabla)$ is a manifold $M$ with a flat and torsion-free connection $\nabla$ on $M$.  Hence a (pseudo-)Hessian manifold $(M, g, \nabla)$ is an affine manifold (M,$\nabla$) with a (pseudo-)Riemannian metric $g$ satisfying the Codazzi equation (\ref{Cod}).  For more comprehensive study on Hessian manifolds, see \cite{Shi}.

Let $\nabla$ be an affine connection on a manifold $M$.  Then $\nabla$ gives a decomposition of $TTM$ into the vertical bundle $V(TM)$ and the horizontal bundle $H(TM)$:
\begin{align}\label{decomposition of TTM}
TTM=V(TM)\oplus H(TM).
\end{align}
For any vector field $X$ on $M$, 
the vertical lift $X^\vv$ in $\Gamma(V(TM))$ and 
the horizontal lift $X^\hh$ in $\Gamma(H(TM))$ are defined.
The vertical lifts and the horizontal lifts generate $\mathfrak{X}(TM)=\Gamma(TTM)$.
Then we define an almost complex structure $J$ on $TM$ by, for any vector field $X$ on $M$,
\begin{align}\label{Sasaki almost complex structure}
JX^\vv=X^\hh,\quad JX^\hh=-X^\vv.
\end{align}
Dombrowski \cite{Domb} proved that the almost complex structure $J$ is integrable if and only if $\nabla$ is torsion-free and flat.\\
For a pair $(g,\nabla)$ of a Riemannian metric and an affine connection on a manifold $M$, we define a Riemannian metric $\bar{g}$ and a $2$-form $\omega$ on $TM$ by, 
for any vector fields $X$ and $Y$ on $M$,
\begin{align*}
\bar{g}(X^\vv,Y^\vv)&=\bar{g}(X^\hh,Y^\hh)=g(X,Y)\circ p_{TM}, \quad
\bar{g}(X^\vv,Y^\hh)=\bar{g}(Y^\hh,X^\vv)=0,\\
\omega(X^\vv,Y^\vv)&=\omega(X^\hh,Y^\hh)=0, \quad
\omega(X^\vv,Y^\hh)=-\omega(Y^\hh,X^\vv)=g(X,Y)\circ p_{TM}.
\end{align*}
The Riemannian metric $\bar{g}$ on $TM$ was first introduced by Sasaki \cite{Sas} and is called the Sasaki metric induced from $(g,\nabla)$.
Then $(J,\bar{g},\omega)$ is an almost Hermitian structure on $TM$. 
This construction of the almost Hermitian structure on $TM$ from $(g,\nabla)$ is called Dombrowski's construction.
Shima \cite{Shi2} proved the following proposition.
\begin{prop}\label{Shima's theorem}
In Dombrowski's construction, suppose that $\nabla$ is torsion-free and flat.
Then $\nabla g$ is totally symmetric 
if and only if $\omega$ is closed.
\end{prop}
We obtain the following correspondence between Hessian structures and K\"{a}hler structures from this proposition, together with the condition for $J$ being integrable.
\begin{corollary}
In Dombrowski's construction, $(g,\nabla)$ is a Hessian structure on $M$ if and only if 
$(J,\bar{g},\omega)$ is a K\"{a}hler structure on $TM$.
\end{corollary}
In Section \ref{Koszul-Vinberg structures on left-symmetric algebroids and their associated Poisson structures}, we present a generalization of this correspondence between Hessian structures on $M$ and K\"{a}hler structures on $TM$.

We remark that Satoh \cite{Sat} obtained an equivalent condition for $\omega$ being closed in general case, where $\nabla$ is not necessarily torsion-free nor flat.
\begin{prop}{\rm (\cite[Theorem 1.1]{Sat})}
In Dombrowski's construction, 
the dual connection $\nabla^*$ of $\nabla$ with respect to $g$ is torsion-free
if and only if $\omega$ is closed.
\end{prop}

\subsection{Affine connections on Lie algebroids}\label{Affine connections on Lie algebroids}
An {\it affine connection} on a Lie algebroid $(A, [\cdot,\cdot]_{A}, \rho_{A})$ over $M$ is an $\mathbb{R}$-bilinear map 
$\nabla: \Gamma(A)\times \Gamma(A)\rightarrow \Gamma(A)$ satisfying 
for any $f$ in $C^{\infty}(M)$ and $X ,Y$ in $\Gamma(A)$, 
\begin{align*}
\nabla_{fX}Y&=f\nabla_X Y, \\
\nabla_X (fY)&=f\nabla_X Y+(\rho_A(X)f)Y.
\end{align*}
An affine connection on the standard Lie algebroid $(TM,[\cdot,\cdot],\mbox{id}_{TM})$ is just an affine connection on $M$.  An affine connection $\nabla$ on a Lie algebroid $(A, [\cdot,\cdot]_{A}, \rho_{A})$ over $M$
 is {\it torsion-free} if 
\begin{equation*}
\nabla_X Y -\nabla_Y X=[X,Y]_A,
\end{equation*}
and is {\it flat} if 
\begin{equation*}
\mathcal{R}^\nabla(X,Y)Z:=\nabla_X\nabla_Y Z -\nabla_Y\nabla_X Z-\nabla_{[X,Y]_A}Z
\end{equation*}
vanishes for any $X,Y$ and $Z$ in $\Gamma(A)$. $\mathcal{R}^\nabla$ is called the {\it curvature} of $\nabla$.

Let $\nabla$ be an affine connection on a Lie algebroid $(A, [\cdot,\cdot]_{A}, \rho_{A})$ over $M$. Then $\nabla$ decomposes $\mathcal{L}A$ into the {\it vertical bundle} $V(\mathcal{L}A)$ and the {\it horizontal bundle} $H(\mathcal{L}A)$ in the same way as an affine connection on $M$ decomposes $TTM$ into the vertical bundle and the horizontal bundle \cite{GK}:
\begin{align*}
\mathcal{L}A=V(\mathcal{L}A)\oplus H(\mathcal{L}A).
\end{align*}
Let $x^i, e_a, y^a,X_a,V_a$ be the same symbols as in Example \ref{the prolongation of a Lie algebroid}. Then $\{V_a\}_{a=1}^m$ is a local frame on $V(\mathcal{L}A)$ and $\displaystyle \left\{H_a:=X_a-\sum_{b,c=1}^m \Gamma_{ac}^b y^cV_b\right\}_{a=1}^m$ is a local frame on $H(\mathcal{L}A)$, where $\Gamma_{ab}^c$ is a function defined by $\displaystyle \nabla_{e_a}e_b=\sum_{c=1}^m \Gamma_{ab}^c e_c$. For any section $\displaystyle s=\sum_{a=1}^ms^ae_a$ in $\Gamma(A)$, the horizontal lift $s^\hh$ is given by the following:
\begin{align*}
s^\hh=\sum_{a=1}^ms^aH_a\left(=\sum_{a=1}^ms^a\left(X_a-\sum_{b,c=1}^m \Gamma_{ac}^b y^cV_b\right)\right).
\end{align*}
$\Gamma(\mathcal{L}A)$ is also generated by the vertical and the horizontal lifts. In particular,
\begin{align*}
e_a^\hh=H_a\left(=X_a-\sum_{b,c=1}^m \Gamma_{ac}^b y^cV_b\right).
\end{align*}

As with the definition (\ref{Sasaki almost complex structure}) of an almost complex structure on $TM$, we define an almost complex structure $J$ \cite{IP} on the prolongation $\mathcal{L}A$ of a Lie algebroid $A$ equipped with an affine connection as follows:
\begin{align}\label{Sasaki almost complex structure on LA}
JX^\vv=X^\hh,\quad JX^\hh=-X^\vv.
\end{align}
In the same way as an affine connection on $M$, this almost complex structure is integrable if the connection on $A$ is torsion-free and flat.

Similarly to the results \cite{GK} for a torsion-free affine connection on $M$, the following proposition holds:

\begin{prop}\label{v and h lifts bracket}
Let $\nabla$ be a flat and torsion-free connection on a Lie algebroid $(A, [\cdot,\cdot]_{A}, \rho_{A})$ over $M$. Then for any $X,Y$ in $\Gamma(A)$,
\begin{align}
[X^\vv,Y^\vv]_{\mathcal{L}A}=0,\quad [X^\hh,Y^\vv]_{\mathcal{L}A}=(\nabla_XY)^\vv,\quad [X^\hh,Y^\hh]_{\mathcal{L}A}=[X,Y]_A^\hh.
\end{align}
\end{prop}

\subsection{Left-symmetric algebroids and Koszul-Vinberg structures}\label{Left-symmetric algebroids and Koszul-Vinberg structures}
We begin with the definition of Koszul-Vinberg manifolds.
\begin{defn}(\cite[Definition 6.6]{BB2})
A {\it Koszul-Vinberg structure} on an affine manifold $(M, \nabla)$ is a symmetric $(2,0)$-tensor field $h$ in $\Gamma (S^2TM)$ satisfying, for any $\alpha,\beta,\gamma$ in $\Omega^1(M)$,
\begin{equation}\label{hCod}
(\nabla_{h^{\sharp}\alpha} h)(\beta,\gamma)=(\nabla_{h^{\sharp}\beta} h)(\alpha,\gamma). 
\end{equation}
$(M, \nabla,h)$ is called a {\it Koszul-Vinberg manifold}.  The equation (\ref{hCod}) is called the contravariant Codazzi equation.
\end{defn}
\noindent Note that a Koszul-Vinberg structure is called a contravariant pseudo-Hessian structure in \cite{BB2}.  

There exists a one-to-one correspondence between the non-degenerate symmetric $(0,2)$-tensor fields on $M$ and the non-degenerate symmetric $(2,0)$-tensor fields on $M$.  
For a non-degenerate symmetric $(2,0)$-tensor $h$, let $g$ be the corresponding non-degenerate symmetric $(0,2)$-tensor, that is, $g^{\flat}= (h^{\sharp})^{-1}$.  
Then we can easily check that the non-degenerate symmetric $(0,2)$-tensor $h$ satisfies the contravariant Codazzi equation (\ref{hCod}) if and only if $\nabla g$ is totally symmetric.  
Therefore, a non-degenerate Koszul-Vinberg manifold is equivalent to a (pseudo-)Hessian manifold. 

Let $\nabla$ be an affine connection on $M$. Then $TTM$ can be decomposed as shown in (\ref{decomposition of TTM}) by $\nabla$ and for any vector field $X$ on $M$, $X^\vv$ in $\Gamma(V(TM))$ and $X^\hh$ in $\Gamma(H(TM))$ are defined. As for the vector fields, for any $\alpha$ in $\Omega^1(M)$, we define $\alpha^\vv,\alpha^\hh$ in $\Omega^1(TM)$ by
\begin{align*}
    &\langle\alpha^\vv,X^\vv\rangle:=\langle\alpha,X\rangle\circ p_{TM},\quad \langle\alpha^\vv,X^\hh\rangle:=0,\\
    &\langle\alpha^\hh,X^\hh\rangle:=\langle\alpha,X\rangle\circ p_{TM},\quad \langle\alpha^\hh,X^\vv\rangle:=0
\end{align*}
for any $X$ in $\mathfrak{X}(M)$, where $p_{TM}$ is the bundle projection $TM\rightarrow M$. Let $h$ be a symmetric $(2,0)$-tensor field on $M$. Then we define a $2$-vector field $\Pi^h$ on $TM$ by, 
for any 1-forms $\alpha$ and $\beta$ in $\Omega^1(M)$,
\begin{align}
\Pi^h(\alpha^\vv,\beta^\vv)&=\Pi^h(\alpha^\hh,\beta^\hh)=0, \quad
\Pi^h(\alpha^\vv,\beta^\hh)=-\Pi^h(\beta^\hh,\alpha^\vv)=h(\alpha,\beta)\circ p_{TM}.
\end{align}
Then the following proposition holds, where this is a generalization of Proposition \ref{Shima's theorem}.

\begin{prop}[\cite{ABB1}]\label{ABB theorem}
Let $(M,\nabla)$ be an affine manifold and $h$ a symmetric $(2,0)$-tensor field on $M$. Then the following assertions are equivalent:
\begin{enumerate}
\item[(i)] $(M,\nabla,h)$ is a Koszul-Vinberg manifold;
\item[(ii)] $(TM,\Pi^h)$ is a Poisson manifold.
\end{enumerate} 
\end{prop}


An algebra $(A, \cdot)$ is called a {\it left-symmetric algebra} if it satisfies for any $x,y,z$ in $A$,
\begin{equation*}
(x,y,z)=(y,x,z),  
\end{equation*}
where $(x,y,z):=(x\cdot y)\cdot z-x\cdot(y\cdot z)$.  
A left-symmetric algebra is also called a {\it Koszul-Vinberg algebra}.

\begin{example}
An associative algebra is a left-symmetric algebra.
\end{example}
\begin{example}
Let $(M, \nabla)$ be an affine manifold.  
Then $(\mathfrak{X}(M), \cdot)$ is a left-symmetric algebra, where 
$X\cdot Y :=\nabla_X Y$ for $X,Y$ in $\mathfrak{X}(M)$.
\end{example}
A left-symmetric algebra $(A,\cdot)$ is Lie-admissible, i.e., $(A, [\cdot,\cdot])$ is a Lie algebra, where
$[x,y]:=x\cdot y-y\cdot x$ for $x,y$ in $A$.  
Hence a left-symmetric algebra is also called a {\it pre-Lie algebra}.

\begin{defn}(\cite[Definition 2.1]{Boy1})
A {\it left-symmetric algebroid} over a manifold $M$ is a vector bundle
$A\rightarrow M$ equipped with a left-symmetric algebra structure $\cdot_A$ on $\Gamma (A)$ and 
a bundle map $\rho_{A}:A\rightarrow TM$ over $M$, called the anchor, satisfying the following conditions$:$ for any $X,Y$ in $\Gamma (A)$ and $f$ in $C^{\infty }(M)$,
 \begin{align}
\label{left-Leib}
X\cdot_A (fY)&=f(X\cdot_A Y)+(\rho_{A}(X)f)Y, \\
\label{right-lin}
(fX)\cdot_A Y&=f(X\cdot_A Y). 
\end{align}
 \end{defn}
\noindent Note that a left-symmetric algebroid is called a Koszul-Vinberg algebroid in \cite{Boy1}. 

For a left-symmetric algebroid $(A,\cdot_A, \rho_A)$ over a manifold $M$, $A^\sal:=(A, [\cdot,\cdot]_A, \rho_A)$ is a Lie algebroid over $M$, where $[X,Y]_A :=X\cdot_A Y-Y\cdot_A X$ for $X,Y$ in $\Gamma (A)$.  
$A^\sal$ is called the {\it sub-adjacent Lie algebroid} of the left-symmetric algebroid $(A,\cdot_A, \rho_A)$.

Let $(A,\cdot_A,\rho_A)$ be a left-symmetric algebroid over $M$, $(B,\cdot_B,\rho_B)$ a left-symmetric algebroid over $N$ and $f:M\rightarrow N$ a diffeomorphism. A bundle map $F:A\rightarrow B$ over $f:M\rightarrow N$
is a {\it left-symmetric algebroid homomorphism} from $(A,\cdot_A,\rho_A)$ to $(B,\cdot_B,\rho_B)$ if it satisfies
\begin{align*}
F(X\cdot_AY)&=F(X)\cdot_BF(Y)\qquad  (X,Y\in \Gamma(A)),\\
Tf\circ\rho_A&=\rho_B\circ F:A\rightarrow TN.
\end{align*}
A left-symmetric algebroid homomorphism $(F,f)$ is a {\it left-symmetric algebroid isomorphism} if it is also a bundle isomorphism. We say that $(A,\cdot_A,\rho_A)$ and $(B,\cdot_B,\rho_B)$ are {\it left-symmetric algebroid isomorphic} if there exists a left-symmetric algebroid isomorphism between them, denoted by $(A,\cdot_A,\rho_A)\cong(B,\cdot_B,\rho_B)$. If $(F,f)$ is a left-symmetric algebroid homomorphism from $(A,\cdot_A,\rho_A)$ to $(B,\cdot_B,\rho_B)$, then it is also a Lie algebroid homomorphism from $A^\sal$ to $B^\sal$. In particular, if $(A,\cdot_A,\rho_A)\cong(B,\cdot_B,\rho_B)$, then $A^\sal \cong B^\sal$.

\begin{example}\label{connection and left-symmetric algebroid}
Let $(A, [\cdot,\cdot]_A, \rho_A)$ be a Lie algebroid over $M$ and $\nabla$ a torsion-free flat connection on $(A, [\cdot,\cdot]_A, \rho_A)$.  Then $(A,\cdot_A, \rho_A)$ is a left-symmetric algebroid over $M$, where $X\cdot_A Y :=\nabla_X Y$ for $X,Y$ in $\Gamma(A)$.  The sub-adjacent Lie algebroid of $(A,\cdot_A, \rho_A)$ is the given Lie algebroid $(A, [\cdot,\cdot]_A, \rho_A)$.  

In particular, for an affine manifold $(M, \nabla)$, $TM_{\nabla}:=(TM,\nabla,\mbox{id}_{TM})$ is a left-symmetric algebroid over $M$.  The sub-adjacent Lie algebroid of $TM_{\nabla}$ is the standard Lie algebroid $(TM,[\cdot,\cdot],\mbox{id}_{TM})$.

Conversely, for a left-symmetric algebroid $(A,\cdot_A,\rho_A)$, we set
\begin{align*}
\nabla_X^AY:=X\cdot_AY\quad (X,Y\in \Gamma(A)).
\end{align*}
Then $\nabla^A$ is a torsion-free flat connection on the sub-adjacent Lie algebroid $A^\sal$ of $(A,\cdot_A,\rho_A)$.
\end{example}

\begin{example}\label{barnabla}
Let $(A, [\cdot,\cdot]_A, \rho_A)$ be a Lie algebroid over $M$ and $\nabla$ a torsion-free flat connection on $(A, [\cdot,\cdot]_A, \rho_A)$.  Define $\bar{\nabla}:\Gamma(A\oplus \mathbb{R})\times
\Gamma(A\oplus \mathbb{R})\rightarrow \Gamma(A\oplus \mathbb{R})$ by
\begin{equation}\label{bar nabla def}
\bar{\nabla}_{(X,f)}(Y,g):=(\nabla_X Y, \rho_A(X)g)
\end{equation}
for $(X,f),(Y,g)$ in $\Gamma(A\oplus \mathbb{R})\cong \Gamma(A)\times C^\infty(M)$.  Then $\bar{\nabla}$ is a torsion-free flat connection on the Lie algebroid $(A\oplus \mathbb{R},[\cdot,\cdot]_{A\oplus\mathbb{R}},\rho_{A}\circ\mbox{pr}_1)$ in Example \ref{A oplus R}.  Hence $(A\oplus \mathbb{R})_{\bar{\nabla}}:=(A\oplus \mathbb{R},\bar{\nabla},\rho_{A}\circ\mbox{pr}_1)$ is a left-symmetric algebroid over $M$ and its sub-adjacent Lie algebroid is $(A\oplus \mathbb{R},[\cdot,\cdot]_{A\oplus\mathbb{R}},\rho_{A}\circ\mbox{pr}_1)$.

In particular, for an affine manifold $(M, \nabla)$, $(TM\oplus \mathbb{R})_{\bar{\nabla}}=(TM\oplus \mathbb{R},\bar{\nabla},\mbox{pr}_1)$ is a left-symmetric algebroid over $M$.
\end{example}

Let $(A,\cdot_A, \rho_A)$ be a left-symmetric algebroid over a manifold $M$.  
For a symmetric $(2,0)$-tensor $h$ in $\Gamma (S^2A)$, we define $\llbracket h,h \rrbracket_A$ in $\Gamma (\bigwedge^2A\otimes A)$ by, for $\alpha,\beta,\gamma$ in $\Gamma (A^*)$,
 \begin{align}\label{bracket h h}
\llbracket h,h \rrbracket_A (\alpha,\beta, \gamma)=
\rho_{A}&(h^{\sharp}\alpha) h(\beta,\gamma)-\rho_{A}(h^{\sharp}\beta) h(\alpha,\gamma) 
+\langle \alpha, h^{\sharp}\beta \cdot_A h^{\sharp}\gamma \rangle \\
&-\langle \beta, h^{\sharp}\alpha \cdot_A h^{\sharp}\gamma \rangle 
-\langle \gamma, [h^{\sharp}\alpha, h^{\sharp}\beta ]_A \rangle.\nonumber
\end{align}
The bracket $\llbracket \cdot,\cdot \rrbracket_A$ is an analogy to 
the Schouten bracket 
for a Lie algebroid. 
Set $C^{k+1}(A):= \Gamma (\bigwedge ^k A^* \otimes A^*)$ for $k\geq 0$.  
The coboundary operator $\delta_A:C^{k}(A)\rightarrow C^{k+1}(A)$ is defined by, for $\omega$ in $C^{k}(A)$ and $X_0,\dots ,X_k$ in $\Gamma(A)$,
\begin{small}
 \begin{align*}
(\delta_A \omega)(X_0, \dots ,X_k)=&\sum_{i=0}^{k-1}(-1)^i\rho_A (X_i)(\omega(X_0,\dots ,\hat{X_i},\dots ,X_k)) \\
&\,-\sum_{i=0}^{k-1}(-1)^i \omega(X_0,\dots ,\hat{X_i},\dots ,X_{k-1}, X_i \cdot_A X_k) \\
&\,+\sum _{0\leq i<j\leq k-1} (-1)^{i+j}\omega ([X_i,X_j]_A , X_0,\dots ,\hat{X_i},\dots ,\hat{X_j},\dots ,X_k).
\end{align*}
\end{small}

\begin{defn}(\cite{LSB1})
A Koszul-Vinberg structure on a left-symmetric algebroid $(A,\cdot_A,$ $ \rho_A)$ over a manifold $M$ is a symmetric $(2,0)$-tensor field $h $ in $\Gamma (S^{2}A)$ such that
\begin{equation*}
\llbracket h,h \rrbracket_A =0.
\end{equation*} 
\end{defn}  

For the left-symmetric algebroid $TM_{\nabla}$ and $h$ in $\Gamma (S^2TM)$, 
the condition $\llbracket h,h \rrbracket_{TM_{\nabla}} =0$ is equivalent to the contravariant Codazzi equation (\ref{hCod}).  
This means that a Koszul-Vinberg structure on an affine manifold $(M, \nabla)$ is a Koszul-Vinberg structure on the left-symmetric algebroid $TM_{\nabla}$.  
On the other hand, for $g \in \Gamma (S^2 T^*M) \subset C^2(TM_\nabla)=\Gamma (T^*M\otimes T^*M)$, 
the condition $\delta_{TM_{\nabla}} \: g =0$ is equivalent to that $\nabla g$ is totally symmetric.  
Recall that for a non-degenerate $h$ and the corresponding non-degenerate $g$, that is, $g^{\flat}= (h^{\sharp})^{-1}$, $h$ satisfies the contravariant Codazzi equation (\ref{hCod}) if and only if $\nabla g$ is totally symmetric.  
Hence, if $h$ in $\Gamma (S^2TM)$ is non-degenerate, $\llbracket h,h \rrbracket_{TM_{\nabla}} =0$ is equivalent to $\delta_{TM_{\nabla}} \: g =0$, where $g$ in $\Gamma (S^2T^*M)$ is the corresponding symmetric $(0,2)$-tensor field to $h$.  
This equivalence on the left-symmetric algebroid $TM_{\nabla}$ extends to a general left-symmetric algebroid in the following proposition.

\begin{prop}{\rm (\cite[Proposition 4.7]{LSB1})}
Let $(A,\cdot_A, \rho_A)$ be a left-symmetric algebroid over a manifold $M$.  
If $h$ in $\Gamma (S^2A)$ is non-degenerate, then 
$\llbracket h,h \rrbracket_A =0$ is equivalent to $\delta_A \: g =0$, where $g$ in $\Gamma (S^2A^*)$ is the corresponding section to $h$.
\end{prop}
We call $g$ in $\Gamma (S^2A^*)$ such that $\delta_A \: g =0$ a \textit{pseudo-Hessian structure} on $A$. 
This equivalence on left-symmetric algebroids is regarded as a symmetric analogue of the equivalence between non-degenerate Poisson structures and symplectic structures on Lie algebroids mentioned in Subsection \ref{Lie algebroids and Poisson structures}. 

As previously stated in Subsection \ref{Lie algebroids and Poisson structures}, a Poisson structure $\pi$ on a Lie algebroid $(A, [\cdot,\cdot]_A,\rho_A)$ induces a Lie algebroid structure on the dual bundle $A^*$, denoted by $A^*_\pi$.  A similar property holds for a Koszul-Vinberg structure on a left-symmetric algebroid in the following way.

\begin{prop}{\rm (\cite[Theorem 4.10]{LSB1})}\label{Thm4.10 in [7]}
Let $(A,\cdot_A, \rho_A)$ be a left-symmetric algebroid over a manifold $M$ and 
$h$ in $\Gamma (S^2A)$ a Koszul-Vinberg structure on $(A,\cdot_A, \rho_A)$.  
Then $A_h^*:=(A^*, \cdot_h, \rho_{A} \circ h^{\sharp})$ is a left-symmetric algebroid over $M$, 
where $\cdot_h$ is defined by, for $\alpha, \beta$ in $\Gamma(A^*)$,
\begin{equation}\label{K-V product}
\alpha \cdot_{h} \beta :=\mathcal{L}^A_{h^\sharp \alpha}\beta -R_{h^\sharp \beta}^A\alpha -d_A(h (\alpha,\beta)).
\end{equation} 
Here $\mathcal{L}^A_X$ and $d_A$ are the Lie derivative and the differential, respectively, of the sub-adjacent Lie algebroid $A^\sal$ of the left-symmetric algebroid $(A,\cdot_A, \rho_A)$.  
The operator $R_X^A:\Gamma(A^*)\rightarrow \Gamma(A^*)$ is defined by, for $\alpha$ in $\Gamma(A^*)$ and $X,Y$ in $\Gamma(A)$,
\begin{equation}\label{right operator}
\langle R_X^A \alpha, Y\rangle = -\langle \alpha, Y\cdot_A X\rangle. 
\end{equation}
\end{prop}
\noindent
Another operator $L_X^A:\Gamma(A^*)\rightarrow \Gamma(A^*)$ is defined by, for any $\alpha$ in $\Gamma(A^*)$ and $X,Y$ in $\Gamma(A)$,
\begin{align}\label{left operator}
\langle L_X^A \alpha, Y\rangle = \rho_A(X)\langle \alpha, Y\rangle-\langle \alpha, X\cdot_A Y\rangle.
\end{align}
For any $h$ in $\Gamma(S^2A)$, the product $\cdot_h$ is defined by (\ref{K-V product}). The product $\cdot_h$ satisfies the following equations:
\begin{align}
&\llbracket h,h\rrbracket_A(\alpha,\,\cdot\,,\beta)=h^\sharp(\alpha\cdot_h\beta)-h^\sharp\alpha\cdot_Ah^\sharp\beta,\label{h,h A property}\\
&\langle(\alpha\cdot_h\beta)\cdot_h\gamma-\alpha\cdot_h(\beta\cdot_h\gamma)-((\beta\cdot_h\alpha)\cdot_h\gamma-\beta\cdot_h(\alpha\cdot_h\gamma)),X\rangle \label{left-symmetry of cdot h sharp}\\
&\quad \ =\langle\mathcal{L}_{\llbracket h,h\rrbracket_A(\alpha,\,\cdot\,,\beta)-\llbracket h,h\rrbracket_A(\beta,\,\cdot\,,\alpha)}^A\gamma,X\rangle 
+\llbracket h,h\rrbracket_A(\beta,L_X\alpha,\gamma)-\llbracket h,h\rrbracket_A(\alpha,L_X\beta,\gamma) \nonumber 
\end{align}
for any $\alpha,\beta,\gamma$ in $\Gamma(A^*)$ and $X$ in $\Gamma(A)$.

\begin{prop}[\cite{ABB1}]\label{Remark 3.4.1 in ABB1}
Let $(M,\nabla,h)$ be a Koszul-Vinberg manifold. By Proposition \ref{ABB theorem}, $\Pi^h$ is a Poisson structure on the total space of $TM$. On the other hand, by Proposition \ref{Thm4.10 in [7]}, $(T^*M)_h$ is a left-symmetric algebroid over $M$. Applying Proposition \ref{Theorem 5.3.2 in CMM} to the sub-adjacent Lie algebroid $(T^*M)_h^\sal$ yields the Poisson structure $\Lambda^h$ on the total space of $TM$. Then $\Pi^h$ and $\Lambda^h$ coincide.
\end{prop}


We extend the equation (\ref{bracket h h}) to any two elements $h_1,h_2$ in $\Gamma(S^2A^*)$ as follows:
\begin{align*}
\llbracket h_1,h_2 \rrbracket_A (\alpha,\beta, \gamma)=\frac{1}{2}&\left(
\rho_{A}(h_1^{\sharp}\alpha) h_2(\beta,\gamma)+\rho_{A}(h_2^{\sharp}\alpha) h_1(\beta,\gamma)\right.\\
&\quad -\rho_{A}(h_1^{\sharp}\beta) h_2(\alpha,\gamma)-\rho_{A}(h_2^{\sharp}\beta) h_1(\alpha,\gamma) \\
&\quad +\langle \alpha, h_1^{\sharp}\beta \cdot_A h_2^{\sharp}\gamma \rangle+\langle \alpha, h_2^{\sharp}\beta \cdot_A h_1^{\sharp}\gamma \rangle \\
&\quad -\langle \beta, h_1^{\sharp}\alpha \cdot_A h_2^{\sharp}\gamma \rangle-\langle \beta, h_2^{\sharp}\alpha \cdot_A h_1^{\sharp}\gamma \rangle \\ 
&\quad \left.-\langle \gamma, [h_1^{\sharp}\alpha, h_2^{\sharp}\beta ]_A \rangle-\langle \gamma, [h_2^{\sharp}\alpha, h_1^{\sharp}\beta ]_A \rangle\right).
\end{align*}
Two Koszul-Vinberg structures $h_1$ and $h_2$ on a left-symmetric algebroid $(A,\cdot_A,\rho_A)$ are {\it compatible} if $\llbracket h_1,h_2 \rrbracket_A =0$. This condition is equivalent to $h_1+h_2$ is also a Koszul-Vinberg structure on $A$.

A {\it Nijenhuis structure} on a left-symmetric algebroid $(A,\cdot_A,\rho_A)$ over $M$ is a $(1,1)$-section $N$ in $\Gamma(A^*\otimes A)$ satisfying $\mathcal{T}^A_N=0$, where $\mathcal{T}^A_N$ is defined by for any $X$ and $Y$ in $\Gamma(A)$,
\begin{align*}
\mathcal{T}^A_N(X,Y):=(NX)\cdot_A(NY)-N((NX)\cdot_AY+X\cdot_A(NY)-N(X\cdot_AY)).
\end{align*}
If $N$ is Nijenhuis on a left-symmetric algebroid $A$, then $N$ is Nijenhuis on the sub-adjacent Lie algebroid $A^\sal$, i.e., if $\mathcal{T}_N^A=0$, then $\mathcal{T}_N^{A^\sal}=0$.
For any $(1,1)$-section $N$ in $\Gamma (A^*\otimes A)$, we define a skew-symmetric bilinear operator $\cdot_N$ on $\Gamma (A)$ by for any $X$ and $Y$ in $\Gamma (A)$,
\begin{align*}
X\cdot_NY:=(NX)\cdot_AY+X\cdot_A(NY)-N(X\cdot_AY).
\end{align*}
A triple $A_N:=(A,\cdot_N,\rho_N)$, where $\rho_N:=\rho_A\circ N$, is a left-symmetric algebroid if and only if $N$ is Nijenhuis on $(A, \cdot_A,\rho_A)$. For any Nijenhuis structure $N$ on a left-symmetric algebroid $(A,\cdot_A,\rho_A)$, the sub-adjacent Lie algebroid of $A_N$ coincides with the Lie algebroid induced by the Nijenhuis structure $N$ on $A^\sal$. Hence we denote it by $A_N^\sal$.

A {\it Koszul-Vinberg-Nijenhuis structure} on a left-symmetric algebroid $A$ over $M$ is a pair consisting of a Koszul-Vinberg structure $h$ and a Nijenhuis structure $N$ on $A$ satisfying $h^\sharp \circ N^*=N\circ h^\sharp$ and $\cdot_h^{N^*}=\cdot_{N,h}$, where
\begin{align}
\alpha\cdot_h^{N^*}\beta&=(N^*\alpha)\cdot_h\beta+\alpha\cdot_h(N^*\beta)-N^*(\alpha\cdot_h\beta),\label{dot_h^N*}\\
\alpha\cdot_{N,h}\beta&=\mathcal{L}_{h^\sharp \alpha}^N \beta-R_{h^\sharp \beta}^N \alpha-d_N\langle h^\sharp\alpha,\beta\rangle\label{dot_N,h}
\end{align}
for any $\alpha$ and $\beta$ in $\Gamma(A^*)$. Here $\mathcal{L}^N$ and $d_N$ are the Lie derivative and the differential on the sub-adjacent Lie algebroid $A_N^\sal$, respectively, and $R^N$ is defined by $\langle R_X^N \alpha, Y\rangle = -\langle \alpha, Y\cdot_N X\rangle$ for any $\alpha$ in $\Gamma(A^*)$ and $X,Y$ in $\Gamma(A)$. Then an element $h_N$ in $\Gamma(S^2A^*)$ defined by $h_N^\sharp:=h^\sharp \circ N$ is Koszul-Vinberg, and $h$ and $h_N$ are compatible. Moreover, for any $k=1,2,\dots$, a 2-section $h_{N^{k+1}}$ defined by $h_{N^{k+1}}^\sharp:=h_{N^k}^\sharp \circ N$ is Koszul-Vinberg, and $N^k$ is Nijennhuis. Then for any $k,l=0,1,2,\dots$, $(h_{N^k},N^l)$ is a Koszul-Vinberg-Nijenhuis structure, where $h_{N^0}:=h$ and $N^0:=\mathrm{id}_A$, and $h_{N^{k}}$ and $h_{N^l}$ are compatible. The set of Koszul-Vinberg-Nijenhuis structures $\{(h_{N^k},N^l)\}$ is called the {\it hierarchy of Koszul-Vinberg-Nijenhuis structures} of $(h,N)$. 
In particular, $(h,N)$ is a {\it Koszul-Vinberg-Nijenhuis structure on $(M,\nabla)$} if $(h,N)$ is a Koszul-Vinberg-Nijenhuis structure on $(TM,\nabla,\mathrm{id}_{TM})$. Then a quadruple $(M,\nabla,h,N)$ is called a {\it Koszul-Vinberg-Nijenhuis manifold}. A pair $(g,N)$ is a {\it pseudo-Hessian-Nijenhuis structure} if $g$ is a pseudo-Hessian structure and $(h,N)$ is a Koszul-Vinberg-Nijenhuis structure, where $h$ is the corresponding Koszul-Vinberg structure to $g$. 
We shall present an example of Koszul-Vinberg-Nijenhuis manifolds at the end of Subsection \ref{Koszul-Vinberg-Nijenhuis structures and their associated Poisson-Nijenhuis structures}.

\subsection{Jacobi algebroids and Jacobi structures}\label{Jacobi algebroids and Jacobi structures}

In this subsection, we recall the definitions and properties of Jacobi algebroids and Jacobi structures (see \cite{IM} for more details).

A pair $(A,\phi_0)$ is a {\it Jacobi algebroid} over a manifold $M$ if $A=(A,[\cdot ,\cdot ]_A,\rho_A)$ is a Lie algebroid over $M$ and $\phi_0$ in $\Gamma(A^*)$ is $d_A$-closed, that is, $d_A\phi_{0}=0$. 

Let $(A,\phi_A)$ be a Jacobi algebroid over $M$, $(B,\phi_B)$ a Jacobi algebroid over $N$ and $f:M\rightarrow N$ a diffeomorphism. A bundle map $F:A\rightarrow B$ over $f:M\rightarrow N$ is a {\it Jacobi algebroid homomorphism} from $(A,\phi_A)$ to $(B,\phi_B)$ if it satisfies
\begin{align*}
&(F,f): \text{a Lie algebroid homomorphism},\\
&F^*\phi_B=\phi_A.
\end{align*}
A Jacobi algebroid homomorphism $(F,f)$ is a {\it Jacobi algebroid isomorphism} if it is also a bundle isomorphism. We say that $(A,\phi_A)$ and $(B,\phi_B)$ are {\it Jacobi algebroid isomorphic} if there exists a Jacobi algebroid isomorphism between them, denoted by $(A,\phi_A)\cong(B,\phi_B)$.

\begin{example}\label{trivial example}
For any Lie algebroid $A$ over $M$, we set $\phi_0:=0$. Then $(A,\phi_0)$ is a Jacobi algebroid. We call $\phi_0$ the {\it trivial Jacobi algebroid structure} on $A$. Therefore any Lie algebroid is a Jacobi algebroid.
\end{example}

\begin{example}\label{01cocy}
For a Lie algebroid $A\oplus \mathbb{R}$ in Example \ref{A oplus R}, we set $\phi_0:=(0,1)$ in $\Gamma(A^{*}\oplus \mathbb{R})=\Gamma (A^{*})\times C^{\infty}(M)$. Then $(A\oplus \mathbb{R},\phi_0)$ is a Jacobi algebroid.
\end{example}

For a Jacobi algebroid $(A,\phi_{0})$, the {\it $\phi_0$-Schouten bracket} $[\cdot,\cdot]_{A,\phi_0}$ on $\Gamma (\bigwedge^*A)$ is given by
\begin{align}\label{phi-bracket}
[D_1,D_2]_{A,\phi_0}:=[D_1,D_2]_A+(a_1-1)&D_1\wedge \iota _{\phi_0}D_2-(-1)^{a_1+1}(a_2-1)\iota_{\phi_0}D_1\wedge D_2
\end{align}
for any $D_i$ in $\Gamma(\bigwedge ^{a_i}A)$, where $[\cdot,\cdot]_A$ is the Schouten bracket of the Lie algebroid $A$. In particular, for $\pi=D_1=D_2$ in $\Gamma(\bigwedge^2A)$, we have
\begin{align}\label{phi-bracket for pi}
[\pi,\pi]_{A,\phi_{0}}=[\pi,\pi]_{A}+2\pi^\sharp\phi_0\wedge\pi.
\end{align}
The {\it $\phi_0$-differential} $d_{A,\phi_0}$ and the {\it $\phi_0$-Lie derivative} $\mathcal{L}_X^{A,\phi_0}$ are defined by
\begin{equation}\label{phi_0-differential and Lie derivative}
d_{A,\phi_0}\omega :=d_A\omega +\phi_0\wedge \omega,\quad \mathcal{L}_X^{A,\phi_0}:=\iota _X\circ d_{A,\phi_0}+d_{A,\phi_0}\circ \iota_X
\end{equation}
for any $\omega$ in $\Gamma (\bigwedge ^*A^*)$ and $X$ in $\Gamma (A)$, respectively.

A {\it Jacobi structure} on a Jacobi algebroid $(A,\phi_{0})$ is a $2$-section $\pi $ in $\Gamma (\bigwedge^{2}A)$ satisfying the condition
\begin{equation*}\label{Jacobi def equation}
[\pi,\pi]_{A,\phi_{0}}=0.
\end{equation*}

For a Lie algebroid $A$, a Poisson structure $\pi$ on $A$ is a Jacobi structure on the trivial Jacobi algebroid $(A,0)$.

For any $2$-section $\pi $ on $(A,\phi_0)$, we define a skew-symmetric bilinear bracket $[\cdot,\cdot]_{\pi,\phi_{0}} $ on $\Gamma (A^*)$ by, for any $\xi,\eta$ in $\Gamma (A^*)$,
\begin{align*}
[\xi,\eta]_{\pi,\phi_{0}}:=\mathcal{L}_{\pi^\sharp \xi}^{A,\phi_0}\eta -\mathcal{L}_{\pi^\sharp \eta}^{A,\phi_0}\xi -d_{A,\phi_0}\langle \pi^\sharp \xi,\eta \rangle.
\end{align*}
Moreover, it follows that
 \begin{align*}
\frac{1}{2}[\pi ,\pi ]_{A,\phi_0}(\xi,\eta,\cdot)=[\pi^\sharp \xi,\pi^\sharp \eta ]_{A}-\pi^\sharp[\xi,\eta]_{\pi,\phi_{0}}.
\end{align*}
Then a triple $A^*_{\pi,\phi_0} := (A^*, [\cdot,\cdot]_{\pi,\phi_0}, \rho_\pi)$ is a Lie algebroid over $M$ if and only if $\pi$ is Jacobi. Furthermore, in the case that $\pi$ is Jacobi, a pair $(A^*_{\pi,\phi_0}, X_0)$ is a Jacobi algebroid over $M$, where $X_0:=-\pi^{\sharp}\phi_0$ in $\Gamma(A)$. 


\begin{example}\label{Jacobi manifold}
Let $A$ be a Lie algebroid over $M$, $\Lambda $ a $2$-section on $A$ and $E$ a section on $A$ satisfying
\begin{align*}
[\Lambda ,\Lambda ]_{A}=2E\wedge \Lambda ,\quad [E,\Lambda ]_{A}=0.
\end{align*}
Then a pair $(\Lambda ,E)$ in $\Gamma (\bigwedge ^{2}A)\oplus \Gamma (A)\cong \Gamma (\bigwedge ^{2}(A\oplus \mathbb{R}))$ is a Jacobi structure on a Jacobi algebroid $(A\oplus \mathbb{R},(0,1))$, i.e., it satisfies $[(\Lambda ,E),(\Lambda ,E)]_{A\oplus \mathbb{R},(0,1)}=0$. When $(\Lambda ,E)$ is a Jacobi structure on $(TM\oplus \mathbb{R},(0,1))$, we call it a {\it Jacobi structure on $M$} and a triple $(M,\Lambda,E)$ a {\it Jacobi manifold}. If $\pi $ is a Poisson structure on $A$, then $(\pi,0)$ is a Jacobi structure on $(A\oplus \mathbb{R},(0,1))$.
\end{example}

%
Let $(A,\phi_0)$ be a Jacobi algebroid over $M$. We set $\tilde{A}:=A\times \mathbb{R}$. Then $\tilde{A}$ is a vector bundle over $M\times \mathbb{R}$. The sections $\Gamma (\tilde{A})$ can be identified with the set of time-dependent sections of $A$. Here a time-dependent section on $A$ means a section on $A$ with a parameter $t$, where $t$ is a coordinate of $\mathbb{R}$. Under this identification, we can define two Lie algebroid structures $([\cdot,\cdot\hat{]}_A^{\phi_0},\hat{\rho}_A^{\phi_0})$ and $([\cdot,\cdot\bar{]}_A^{\phi_0},\bar{\rho}_A^{\phi_0})$ on $\tilde{A}$, where for any $\tilde{X}$ and $\tilde{Y}$ in $\Gamma(\tilde{A})$,
\begin{align}
 [\tilde{X},\tilde{Y}\hat{]}_A^{\phi_0}&:=e^{-t}\left([\tilde{X},\tilde{Y}]_A+\langle\phi_0,\tilde{X}\rangle\left(\frac{\partial \tilde{Y}}{\partial t}-\tilde{Y}\right)-\langle\phi_0,\tilde{Y}\rangle\left(\frac{\partial \tilde{X}}{\partial t}-\tilde{X}\right)\right), \label{hat kakko}\\ 
 \hat{\rho}_A^{\phi_0}(\tilde{X})&:=e^{-t}\left(\rho_A(\tilde{X})+\langle \phi_0,\tilde{X}\rangle \frac{\partial}{\partial t}\right), \label{hat anchor}\\
 [\tilde{X},\tilde{Y}\bar{]}_A^{\phi_0}&:=[\tilde{X},\tilde{Y}]_A+\langle\phi_0,\tilde{X}\rangle\frac{\partial \tilde{Y}}{\partial t}-\langle\phi_0,\tilde{Y}\rangle\frac{\partial \tilde{X}}{\partial t}, \label{bar kakko}\\ 
 \bar{\rho}_A^{\phi_0}(\tilde{X})&:=\rho_A(\tilde{X})+\langle \phi_0,\tilde{X}\rangle \frac{\partial}{\partial t}. \label{bar anchor}
\end{align}
Conversely, for a Lie algebroid $A$ over $M$ and a section $\phi_0$ on $A$, if the triple $(\tilde{A},[\cdot,\cdot\hat{]}_A^{\phi_0},\hat{\rho}_A^{\phi_0})$ (resp. $(\tilde{A},[\cdot,\cdot\bar{]}_A^{\phi_0},\bar{\rho}_A^{\phi_0})$) defined by (\ref{hat kakko}) and (\ref{hat anchor}) (resp. (\ref{bar kakko}) and (\ref{bar anchor})) is a Lie algebroid over $M\times \mathbb{R}$, then $(A,\phi_0)$ is a Jacobi algebroid over $M$, i.e., $d_{A}\phi_0=0$. A vector bundle $\tilde{A}$ equipped with the Lie algebroid structure $([\cdot,\cdot\hat{]}_A^{\phi_0},\hat{\rho}_A^{\phi_0})$ (resp. $([\cdot,\cdot\bar{]}_A^{\phi_0},\bar{\rho}_A^{\phi_0})$) is denoted by $\tilde{A}_{{\phi}_{0}}^{\wedge}$ (resp. $\tilde{A}_{{\phi}_{0}}^{-}$). 

Let $(A,\phi_0)$ be a Jacobi algebroid over $M$, $\pi$ a 2-section on $A$ and set $\tilde{\pi}:=e^{-t}\pi$ in $\Gamma (\bigwedge ^2\tilde{A})$. Then the following holds:
\begin{align*}
[\tilde{\pi},\tilde{\pi}\bar{]}_A^{\phi_0}=e^{-2t}[\pi,\pi]_{A,\phi_0}.
\end{align*}
Therefore a 2-section $\pi$ on $A$ is a Jacobi structure on a Jacobi algebroid $(A,\phi_0)$ over $M$ if and only if $\tilde{\pi}$ in $\Gamma (\bigwedge ^2\tilde{A})$ is a Poisson structure on a Lie algebroid $\tilde{A}_{{\phi}_{0}}^{-}$ over $M\times \mathbb{R}$. The Poisson structure $\tilde{\pi}$ on $\tilde{A}_{{\phi}_{0}}^{-}$ is called {\it the Poissonization} of $\pi$. 

In the case of $(A,\phi_0)=(TM\oplus \mathbb{R}, (0,1))$, the Lie algebroid $\tilde{A}_{{\phi}_{0}}^{-}
$ is isomorphic to the standard Lie algebroid $T(M\times \mathbb{R})$ over $M\times \mathbb{R}$. Then the Poissonization $\widetilde{(\Lambda ,E)}$ of a Jacobi structure $(\Lambda ,E)$ on $(TM\oplus \mathbb{R},(0,1))$ corresponds to a Poisson structure $\Pi:=e^{-t}\left(\Lambda+\dfrac{\partial}{\partial t}\wedge E\right)$ on $T(M\times \mathbb{R})$. This is just the Poissonizaion of a Jacobi structure on $M$.

We shall present examples of Jacobi structures on $\mathbb{R}^5$ in the last section.

\subsection{Jacobi-left-symmetric algebroids and Jacobi-Koszul-Vinberg structures}\label{Jacobi-left-symmetric algebroids and Jacobi-Koszul-Vinberg structures}
In this subsection, we explain Jacobi-left-symmetric algebroids and Jacobi-Koszul-Vinberg structures on Jacobi-left-symmetric algebroids, which were first introduced in \cite{KN}.

A pair $(A,\phi_0)$ is a {\it Jacobi-left-symmetric algebroid} over a manifold $M$ if $A=(A,\cdot_A,\rho_A)$ is a left-symmetric algebroid over $M$ and $\phi_0$ in $\Gamma(A^*)$ is satisfying that $\delta_A\phi_{0}$ is symmetric. The condition that $\delta_A\phi_{0}$ is symmetric is equivalent with that $d_A\phi_0=0$, where $d_A$ is the differential of the sub-adjacent Lie algebroid $A^\sal$ of $A$. Hence $(A^\sal, \phi_0)$ is a Jacobi algebroid, called the {\it sub-adjacent Jacobi algebroid} of $(A,\phi_0)$.

\begin{example}\label{barnabla saj}
Let $A=(A, [\cdot,\cdot]_A, \rho_A)$ be a Lie algebroid over $M$ and $\nabla$ a torsion-free flat connection on $A$. For the left-symmetric algebroid $(A\oplus \mathbb{R})_{\bar{\nabla}}$ defined in Example \ref{barnabla}, we set $\phi_0:=(0,1)$ in $\Gamma(A^{*}\oplus \mathbb{R})=\Gamma (A^{*})\times C^{\infty}(M)$.
Then $((A\oplus \mathbb{R})_{\bar{\nabla}},\phi_0)$ is a Jacobi-left-symmetric algebroid over $M$. The sub-adjacent Jacobi algebroid of $((A\oplus \mathbb{R})_{\bar{\nabla}},\phi_0)$ is $(A\oplus \mathbb{R},\phi_0)$ in Example \ref{01cocy}.

In particular, for an affine manifold $(M, \nabla)$, $((TM\oplus \mathbb{R})_{\bar{\nabla}},(0,1))$ is a Jacobi-left-symmetric algebroid over $M$.
\end{example}

Let $(A,\phi_0)$ be a Jacobi-left-symmetric algebroid over $M$.
For $h$ in $\Gamma (S^2A)$, we define $\llbracket h,h \rrbracket_A^{\phi_0}$ in $\Gamma (\bigwedge^2A\otimes A)$ by
\begin{align*}
\llbracket h,h \rrbracket_A^{\phi_0} (\alpha,\beta, \gamma):=
\: \llbracket h,h \rrbracket_A (\alpha,\beta, \gamma)+h(\phi_0,\alpha)h(\beta,\gamma) -h(\phi_0,\beta)h(\alpha,\gamma)
\end{align*}
for any $\alpha,\beta$  and $\gamma$ in $\Gamma (A^*)$. 
$\llbracket \cdot,\cdot \rrbracket_A^{\phi_0}$ is an analogy of the $\phi_0$-Schouten bracket 
for a Jacobi algebroid.

\begin{defn}[\cite{KN}]
{\it A Jacobi-Koszul-Vinberg structure} $h$ on a Jacobi-left-symmetric algebroid $(A,\phi_0)$ over $M$ is a section of $S^{2}A$ such that
\begin{equation*}
\llbracket h,h \rrbracket_A ^{\phi_0}=0.
\end{equation*} 
\end{defn}  

\begin{theorem}
Let $((A,\cdot_A, \rho_A), \phi_0)$ be a Jacobi-left-symmetric algebroid over $M$ and $h$ an element in $\Gamma(S^2A)$. Then:
\begin{enumerate}
    \item[(i)] $A^*_{h,\phi_0}:= (A^*, \cdot_{h,\phi_0}, \rho_{A} \circ h^{\sharp})$ satisfies (\ref{left-Leib}) and (\ref{right-lin}), where $\cdot^{h^{\sharp},\phi_0}$ is defined by
\begin{equation*}
\alpha \cdot_{h,\phi_0} \beta :=\mathcal{L}^{A,\phi_0}_{h^\sharp \alpha}\beta -R_{h^\sharp \beta}^A\alpha 
-d_{A}^{\phi_0}(h (\alpha,\beta)). \quad (\alpha, \beta \in \Gamma(A^*))
\end{equation*} 
    \item[(ii)] If $h$ is a Jacobi-Koszul-Vinberg structure on $((A,\cdot_A, \rho_A), \phi_0)$, then $A^*_{h,\phi_0}$ is a left-symmetric algebroid over $M$. Furthermore, $(A^*_{h,\phi_0}, -h^{\sharp}\phi_0)$ is a Jacobi-left-symmetric algebroid over $M$.
\end{enumerate}
\end{theorem}

\begin{prop}\label{Jacobi-lsa to lsa}
Let $(A,\phi_0)$ be a Jacobi-left-symmetric algebroid over $M$.
Then $(\tilde{A},\hat{\cdot}_A^{\phi_0},\hat{\rho}_A^{\phi_0})$ and $(\tilde{A},\bar{\cdot}_A^{\phi_0},\bar{\rho}_A^{\phi_0})$ are left-symmetric algebroids over $M\times \mathbb{R}$, where
$\hat{\cdot}_A^{\phi_0}$ and $\bar{\cdot}_A^{\phi_0}$ are defined by, for any $\tilde{X},\tilde{Y}$ in $\Gamma(\tilde{A})$,
\begin{align}
\label{hat dot} \tilde{X} \:\hat{\cdot}_A^{\phi_0} \:\tilde{Y}&:=e^{-t}\left(\tilde{X}\cdot_A\tilde{Y}+\langle\phi_0,\tilde{X}\rangle\left(\frac{\partial \tilde{Y}}{\partial t}-\tilde{Y}\right)\right),\\ 
\label{bar dot} \tilde{X} \:\bar{\cdot}_A^{\phi_0} \:\tilde{Y} &:=\tilde{X}\cdot_A \tilde{Y}+\phi_0(\tilde{X})\frac{\partial \tilde{Y}}{\partial t},
\end{align}
and $\hat{\rho}_A^{\phi_0}$ and $\bar{\rho}_A^{\phi_0}$ are defined by (\ref{hat anchor}) and (\ref{bar anchor}) respectively. Conversely, for a left-symmetric algebroid $A$ over $M$ and $\phi_0$ in $\Gamma(A^*)$, if the triple $(\tilde{A},\hat{\cdot}_A^{\phi_0},\hat{\rho}_A^{\phi_0})$ (resp. $(\tilde{A},\bar{\cdot}_A^{\phi_0},\bar{\rho}_A^{\phi_0})$) defined by (\ref{hat dot}) and (\ref{hat anchor}) (resp. (\ref{bar dot}) and (\ref{bar anchor})) is a left-symmetric algebroid over $M\times \mathbb{R}$, then $(A,\phi_0)$ is a Jacobi-left-symmetric algebroid over $M$, i.e., $\delta_{A}\phi_0$ is symmetric. Furthermore the sub-adjacent Lie algebroid of $(\tilde{A},\hat{\cdot}_A^{\phi_0},\hat{\rho}_A^{\phi_0})$ (resp. $(\tilde{A},\bar{\cdot}_A^{\phi_0},\bar{\rho}_A^{\phi_0})$) is $\tilde{A}_{{\phi}_{0}}^{\wedge}$ (resp. $\tilde{A}_{{\phi}_{0}}^{-}$) in Subsection \ref{Jacobi algebroids and Jacobi structures}.
\end{prop}


\begin{theorem}[\cite{KN}]\label{Koszul-Vinbergization}
Let $(A,\phi_0)$ be a Jacobi-left-symmetric algebroid over $M$ and $h$ an element in $\Gamma(S^2A)$. Then $h$ in $\Gamma (S^2A)$ is a Jacobi-Koszul-Vinberg structure on $(A,\phi_0)$ if and only if $\tilde{h}:=e^{-t}h$ in $\Gamma (S^2\tilde{A})$ is a Koszul-Vinberg structure on the left-symmetric algebroid $(\tilde{A},\bar{\cdot}_A^{\phi_0},\bar{\rho}_A^{\phi_0})$. 
\end{theorem}

\begin{defn}[\cite{KN}]
$\tilde{h}$ in Theorem \ref{Koszul-Vinbergization} is called the {\it Koszul-Vinbergization} of a Jacobi-Koszul-Vinberg structure $h$ on $(A,\phi_0)$.    
\end{defn}

A Jacobi-Koszul-Vinberg manifold as a symmetric analogue of a Jacobi manifold is defined as follows:
\begin{defn}[\cite{KN}]\label{JKV}
A {\it Jacobi-Koszul-Vinberg structure} on an affine manifold $(M, \nabla)$ is 
a pair $(h ,E)$ in $\Gamma (S^{2}TM)\times \mathfrak{X}(M)$ satisfying, \\
for any $\alpha,\beta,\gamma$ in $\Omega^1(M)$,
\begin{enumerate}
\item[(i)] \; $(\nabla_{h^{\sharp}\alpha} h)(\beta,\gamma)-\langle \alpha, E \rangle h(\beta,\gamma) 
=(\nabla_{h^{\sharp}\beta} h)(\alpha,\gamma)-\langle \beta, E \rangle h(\alpha,\gamma)$,
\item[(ii)] \; $(\nabla_{E} h)(\beta,\gamma)-\langle \gamma, \nabla_{h^{\sharp}\beta} E \rangle
+\langle \beta, E \rangle \langle \gamma, E \rangle=0$,
\item[(iii)] \; $\nabla_E E=0$. 
\end{enumerate}
$(M, \nabla, h ,E)$ is called a {\it Jacobi-Koszul-Vinberg manifold}.
\end{defn}
\noindent
Then the following holds:

\begin{prop}[\cite{KN}]
Let $(M, \nabla)$ be an affine manifold and $((TM\oplus \mathbb{R})_{\bar{\nabla}},(0,1))$ the Jacobi-left-symmetric algebroid over $M$ in Example \ref{barnabla saj}.
Identify $(h ,E)$ in $\Gamma (S^{2}TM)\times \mathfrak{X}(M)$ with $H$ in $\Gamma (S^{2}(TM\oplus \mathbb{R}))$ by 
$\displaystyle H = h + \frac{\partial}{\partial t} \otimes E+ E\otimes \frac{\partial}{\partial t}$. Under this identification, the followings are equivalent; 
\begin{enumerate}
\item[(1)]\; $(h ,E)$ is a Jacobi-Koszul-Vinberg structure on $(M, \nabla)$
\item[(2)]\; $\llbracket H,H \rrbracket_{(TM\oplus \mathbb{R})_{\bar{\nabla}}}^{(0,1)}=0$.
\end{enumerate}
\end{prop}

This means that a Jacobi-Koszul-Vinberg structure on an affine manifold $(M, \nabla)$ is a Jacobi-Koszul-Vinberg structure on the Jacobi-left-symmetric algebroid $((TM\oplus \mathbb{R})_{\bar{\nabla}},(0,1))$.
We shall present examples of Jacobi-Koszul-Vinberg structures on $\mathbb{R}^2$ in the last section.

\section{Koszul-Vinberg structures on left-symmetric algebroids and their associated Poisson structures}\label{Koszul-Vinberg structures on left-symmetric algebroids and their associated Poisson structures}

Let $A=(A,\cdot_A,\rho_A)$ be a left-symmetric algebroid over $M$ and $\nabla^A$ the torsion-free flat connection induced by $\cdot_A$ in Example \ref{connection and left-symmetric algebroid} on the sub-adjacent Lie algebroid $A^\sal$. We denote the prolongation $\mathcal{L}(A^\sal)$ of $A^\sal$ by $\mathcal{L}A$ simply. 

As mentioned in Subsection \ref{Affine connections on Lie algebroids}, the affine connection $\nabla^A$ defines the decomposition $\mathcal{L}A=V(\mathcal{L}A)\oplus H(\mathcal{L}A)$. Since $\nabla^A$ is torsion-free and flat, it follows from Proposition \ref{v and h lifts bracket} that
\begin{align}\label{v and h lifts bracket for LA}
[X^\vv,Y^\vv]_{\mathcal{L}A}=0,\quad [X^\hh,Y^\vv]_{\mathcal{L}A}=(\nabla^A_XY)^\vv=(X\cdot_AY)^\vv,\quad [X^\hh,Y^\hh]_{\mathcal{L}A}=[X,Y]_A^\hh.
\end{align}
Let $h$ in $\Gamma(S^2A)$. Then $\Pi^h$ in $\Gamma(\bigwedge^2\mathcal{L}A)$ is defined by the following: for any $\alpha$ and $\beta$ in $\Gamma(A)$,
\begin{align}
&\Pi^h(\alpha^\vv,\beta^\vv)=\Pi^h(\alpha^\hh,\beta^\hh):=0,\label{Pi h def vv and hh}\\
&\Pi^h(\alpha^\vv,\beta^\hh)=-\Pi^h(\beta^\hh,\alpha^\vv):=h(\alpha,\beta)\circ p_A,\label{Pi h def vh and hv}
\end{align}
where $p_A$ is the projection of the vector bundle $A$. 
Then $\Pi^{h\,\sharp}(\alpha^\vv)=(h^\sharp\alpha)^\hh, \Pi^{h\,\sharp}(\alpha^\hh)=-(h^\sharp\alpha)^\vv$ hold for any $\alpha$ in $\Gamma(A)$. 

\begin{lemma}\label{rho X v and rho X h properties}
For any $f$ in $C^\infty(M)$ and $X$ in $\Gamma(A)$,
\begin{align}
&\rho_{\mathcal{L}A}(X^\vv)(f\circ p_A)=0,\label{rho LA X v properties}\\
&\rho_{\mathcal{L}A}(X^\hh)(f\circ p_A)=(\rho_A(X)f)\circ p_A.\label{rho LA X h properties}
\end{align}
\end{lemma}

\begin{proof}
It is sufficient to prove (\ref{rho LA X v properties}) and (\ref{rho LA X h properties}) for any local frame $\{e_1,\dots,e_m\}$ on $\Gamma(A)$. For any $u$ in $A$ and $a=1,\dots,m$, it follows that
\begin{align*}
(\rho_{\mathcal{L}A}(e_a^\vv)(f\circ p_A))(u)&=\rho_{\mathcal{L}A}(e_a^\vv)_u(f\circ p_A)=\rho_{\mathcal{L}A}\left(\left(0,\frac{\partial}{\partial y^a}\right)\right)_u(f\circ p_A)=\left(\frac{\partial}{\partial y^a}\right)_u(f\circ p_A)\\
 &=0,\\
(\rho_{\mathcal{L}A}(e_a^\hh)(f\circ p_A))(u)&=\rho_{\mathcal{L}A}(e_a^\hh)_u(f\circ p_A)=\rho_{\mathcal{L}A}\left(X_a-\sum_{b,c=1}^m\Gamma_{ac}^by^cV_b\right)_u(f\circ p_A)\\
 &=\rho_{\mathcal{L}A}\left(\left(e_a\circ p_A,\rho_A(e_a)-\sum_{b,c=1}^m\Gamma_{ac}^by^c\frac{\partial}{\partial y^b}\right)\right)_u(f\circ p_A)\\
 &=\left(\rho_A(e_a)-\sum_{b,c=1}^m\Gamma_{ac}^by^c\frac{\partial}{\partial y^b}\right)_u(f\circ p_A)=\rho_A(e_a)_u(f\circ p_A)\\
 &=\rho_A(e_a)_{p_A(u)}f=(\rho_A(e_a)f)(p_A(u))=((\rho_A(e_a)f)\circ p_A)(u),
\end{align*}
where $(x^1,\dots,x^n)$ are local coordinates on $M$, $(x^1,\dots,x^n,y^1,\dots,y^m)$ are local coordinates on $A$ defined by $\{e_1,\dots,e_m\}$, $f\circ p_A$ is a function on $A$ independent of $(y^1,\dots,y^m)$ and $\rho_{A}(e_a)$ that appears before the sixth step in the second equation is regarded as an element of $\mathfrak{X}(A)$.
\end{proof}

\begin{lemma}\label{Lie derivation for LA}
For any $\alpha$ in $\Gamma(A^*)$, $X$ in $\Gamma(A)$,
\begin{align}
\mathcal{L}_{X^\vv}^{\mathcal{L}A}\alpha^\vv=-(R_X^A\alpha)^\hh,\quad \mathcal{L}_{X^\vv}^{\mathcal{L}A}\alpha^\hh=0,\quad \mathcal{L}_{X^\hh}^{\mathcal{L}A}\alpha^\vv=(\nabla_X^A\alpha)^\vv,\quad \mathcal{L}_{X^\hh}^{\mathcal{L}A}\alpha^\hh=(\mathcal{L}_{X}^{A}\alpha)^\hh.
\end{align}
\end{lemma}

\begin{proof}
Using (\ref{v and h lifts bracket for LA}) and Lemma \ref{rho X v and rho X h properties}, for any $Y$ in $\Gamma(A^*)$, we compute
\begin{align*}
\langle \mathcal{L}_{X^\vv}^{\mathcal{L}A}\alpha^\vv,Y^\hh\rangle&=\rho_{\mathcal{L}A}(X^\vv)\langle \alpha^\vv,Y^\hh\rangle-\langle \alpha^\vv,\mathcal{L}_{X^\vv}^{\mathcal{L}A}Y^\hh\rangle=\rho_{\mathcal{L}A}(X^\vv)0-\langle \alpha^\vv,[X^\vv,Y^\hh]_{\mathcal{L}A}\rangle\\
 &=0+\langle \alpha^\vv,(\nabla_{Y}^AX)^\vv\rangle=\langle \alpha,\nabla_{Y}^AX\rangle\circ p_A=\langle \alpha,Y\cdot_AX\rangle\circ p_A=-\langle R_X^A\alpha,Y\rangle\circ p_A\\
 &=\langle-(R_X^A\alpha)^\hh,Y^\hh\rangle,\\
\langle \mathcal{L}_{X^\vv}^{\mathcal{L}A}\alpha^\vv,Y^\vv\rangle&=\rho_{\mathcal{L}A}(X^\vv)\langle \alpha^\vv,Y^\vv\rangle-\langle \alpha^\vv,\mathcal{L}_{X^\vv}^{\mathcal{L}A}Y^\vv\rangle\\
 &=\rho_{\mathcal{L}A}(X^\vv)(\langle \alpha,Y\rangle\circ p_A)-\langle \alpha^\vv,[X^\vv,Y^\vv]_{\mathcal{L}A}\rangle=0-\langle \alpha^\vv,0\rangle=0,\\
\langle \mathcal{L}_{X^\vv}^{\mathcal{L}A}\alpha^\hh,Y^\hh\rangle&=\rho_{\mathcal{L}A}(X^\vv)\langle \alpha^\hh,Y^\hh\rangle-\langle \alpha^\hh,\mathcal{L}_{X^\vv}^{\mathcal{L}A}Y^\hh\rangle\\
 &=\rho_{\mathcal{L}A}(X^\vv)(\langle \alpha,Y\rangle\circ p_A)-\langle \alpha^\hh,[X^\vv,Y^\hh]_{\mathcal{L}A}\rangle=0+\langle \alpha^\hh,(\nabla_Y^AX)^\vv\rangle=0,\\
\langle \mathcal{L}_{X^\vv}^{\mathcal{L}A}\alpha^\hh,Y^\vv\rangle&=\rho_{\mathcal{L}A}(X^\vv)\langle \alpha^\hh,Y^\vv\rangle-\langle \alpha^\hh,\mathcal{L}_{X^\vv}^{\mathcal{L}A}Y^\vv\rangle=\rho_{\mathcal{L}A}(X^\vv)0-\langle \alpha^\hh,[X^\vv,Y^\vv]_{\mathcal{L}A}\rangle\\
 &=0-\langle \alpha^\hh,0\rangle=0,\\
\langle \mathcal{L}_{X^\hh}^{\mathcal{L}A}\alpha^\vv,Y^\hh\rangle&=\rho_{\mathcal{L}A}(X^\hh)\langle \alpha^\vv,Y^\hh\rangle-\langle \alpha^\vv,\mathcal{L}_{X^\hh}^{\mathcal{L}A}Y^\hh\rangle=\rho_{\mathcal{L}A}(X^\hh)0-\langle \alpha^\vv,[X^\hh,Y^\hh]_{\mathcal{L}A}\rangle\\
 &=0+\langle \alpha^\vv,[X,Y]_{A}^\hh\rangle=0,\\
\langle \mathcal{L}_{X^\hh}^{\mathcal{L}A}\alpha^\vv,Y^\vv\rangle&=\rho_{\mathcal{L}A}(X^\hh)\langle \alpha^\vv,Y^\vv\rangle-\langle \alpha^\vv,\mathcal{L}_{X^\hh}^{\mathcal{L}A}Y^\vv\rangle\\
 &=\rho_{\mathcal{L}A}(X^\hh)(\langle \alpha,Y\rangle\circ p_A)-\langle \alpha^\vv,[X^\hh,Y^\vv]_{\mathcal{L}A}\rangle\\
 &=(\rho_{A}(X)\langle \alpha,Y\rangle)\circ p_A-\langle \alpha^\vv,(\nabla_X^AY)^\vv\rangle\\
 &=(\rho_{A}(X)\langle \alpha,Y\rangle)\circ p_A-\langle \alpha,\nabla_X^AY\rangle\circ p_A=\langle \nabla_X^A\alpha,Y\rangle\circ p_A\\
 &=\langle (\nabla_X^A\alpha)^\vv,Y^\vv\rangle\\
\langle \mathcal{L}_{X^\hh}^{\mathcal{L}A}\alpha^\hh,Y^\hh\rangle&=\rho_{\mathcal{L}A}(X^\hh)\langle \alpha^\hh,Y^\hh\rangle-\langle \alpha^\hh,\mathcal{L}_{X^\hh}^{\mathcal{L}A}Y^\hh\rangle\\
 &=\rho_{\mathcal{L}A}(X^\hh)(\langle \alpha,Y\rangle\circ p_A)-\langle \alpha^\hh,[X^\hh,Y^\hh]_{\mathcal{L}A}\rangle\\
 &=(\rho_{A}(X)\langle \alpha,Y\rangle)\circ p_A+\langle \alpha^\hh,[X,Y]_{A}^\hh\rangle\\
 &=(\rho_{A}(X)\langle \alpha,Y\rangle)\circ p_A+\langle \alpha,[X,Y]_{A}\rangle\circ p_A=\langle \mathcal{L}_X^A\alpha,Y\rangle\circ p_A\\
 &=\langle (\mathcal{L}_X^A\alpha)^\hh,Y^\hh\rangle,\\
\langle \mathcal{L}_{X^\hh}^{\mathcal{L}A}\alpha^\hh,Y^\vv\rangle&=\rho_{\mathcal{L}A}(X^\hh)\langle \alpha^\hh,Y^\vv\rangle-\langle \alpha^\hh,\mathcal{L}_{X^\hh}^{\mathcal{L}A}Y^\vv\rangle=\rho_{\mathcal{L}A}(X^\hh)0-\langle \alpha^\hh,[X^\hh,Y^\vv]_{\mathcal{L}A}\rangle\\
 &=0-\langle \alpha^\hh,(\nabla_X^AY)^\vv\rangle=0.
\end{align*}
Therefore the conclusions follow.
\end{proof}

Let $h$ be an element in $\Gamma(S^2A)$. Then the product $\cdot_h$ is defined by (\ref{K-V product}). Since $\Pi^h$ is the element in $\Gamma(\bigwedge^2\mathcal{L}A)$ defined by (\ref{Pi h def vv and hh})  and (\ref{Pi h def vh and hv}), the bracket $[\cdot,\cdot]_{\Pi^h}$ is defined by (\ref{pi bracket}).

\begin{prop}\label{bracket Pi h}
Let $h$ be an element in $\Gamma(S^2A)$. For any $\alpha$ and $\beta$ in $\Gamma(A^*)$,
\begin{align}\label{v and h lifts bracket for LA*Pi h}
[\alpha^\vv,\beta^\vv]_{\Pi^{h}}=(\nabla_{h^\sharp\alpha}^A\beta-\nabla_{h^\sharp\beta}^A\alpha)^\vv
,\quad [\alpha^\hh,\beta^\vv]_{\Pi^{h}}=-(\beta\cdot_h\alpha)^\vv,\quad [\alpha^\hh,\beta^\hh]_{\Pi^{h}}=0.
\end{align}
\end{prop}

\begin{proof}
By Lemma \ref{Lie derivation for LA}
, we calculate
\begin{align*}
[\alpha^\vv,\beta^\vv]_{\Pi^{h}}&=\mathcal{L}_{\Pi^{h\sharp}\alpha^\vv}^{\mathcal{L}A}\beta^\vv-\mathcal{L}_{\Pi^{h\sharp}\beta^\vv}^{\mathcal{L}A}\alpha^\vv-d_{\mathcal{L}A}(\Pi^h(\alpha^\vv,\beta^\vv))=\mathcal{L}_{(h^\sharp\alpha)^\hh}^{\mathcal{L}A}\beta^\vv-\mathcal{L}_{(h^\sharp\beta)^\hh}^{\mathcal{L}A}\alpha^\vv-d_{\mathcal{L}A}0\\
 &=(\nabla_{h^\sharp\alpha}^{A}\beta)^\vv-(\nabla_{h^\sharp\beta}^{A}\alpha)^\vv-0=(\nabla_{h^\sharp\alpha}^A\beta-\nabla_{h^\sharp\beta}^A\alpha)^\vv,\\
[\alpha^\hh,\beta^\vv]_{\Pi^{h}}&=\mathcal{L}_{\Pi^{h\sharp}\alpha^\hh}^{\mathcal{L}A}\beta^\vv-\mathcal{L}_{\Pi^{h\sharp}\beta^\vv}^{\mathcal{L}A}\alpha^\hh-d_{\mathcal{L}A}(\Pi^h(\alpha^\hh,\beta^\vv))\\
 &=-\mathcal{L}_{(h^\sharp\alpha)^\vv}^{\mathcal{L}A}\beta^\vv-\mathcal{L}_{(h^\sharp\beta)^\hh}^{\mathcal{L}A}\alpha^\hh+d_{\mathcal{L}A}(h(\alpha,\beta)\circ p_A)\\
 &=(R_{h^\sharp\alpha}^{A}\beta)^\hh-(\mathcal{L}_{h^\sharp\beta}^{A}\alpha)^\hh+(d_{A}(h(\alpha,\beta)))^\hh=-(\beta\cdot_h\alpha)^\hh,
\end{align*}
where the third step in the second equation follows from the fact that for any $f$ in $C^\infty(M)$, $d_{\mathcal{L}A}(f\circ p_A)=(d_Af)^\hh$ holds. In fact, for any $X$ in $\Gamma(A)$, we have
\begin{align*}
\langle d_{\mathcal{L}A}(f\circ p_A),X^\hh\rangle&=\rho_{\mathcal{L}A}(X^\hh)(f\circ p_A)=(\rho_A(X)f)\circ p_A=\langle d_{A}f,X\rangle\circ p_A=\langle (d_{A}f)^\hh,X^\hh\rangle,\\
\langle d_{\mathcal{L}A}(f\circ p_A),X^\vv\rangle&=\rho_{\mathcal{L}A}(X^\vv)(f\circ p_A)=0
\end{align*}
by Lemma \ref{rho X v and rho X h properties}. Finally, we calculate
\begin{align*}
[\alpha^\hh,\beta^\hh]_{\Pi^{h}}&=\mathcal{L}_{\Pi^{h\sharp}\alpha^\hh}^{\mathcal{L}A}\beta^\hh-\mathcal{L}_{\Pi^{h\sharp}\beta^\hh}^{\mathcal{L}A}\alpha^\hh-d_{\mathcal{L}A}(\Pi^h(\alpha^\hh,\beta^\hh))=-\mathcal{L}_{(h^\sharp\alpha)^\vv}^{\mathcal{L}A}\beta^\hh+\mathcal{L}_{(h^\sharp\beta)^\vv}^{\mathcal{L}A}\alpha^\hh-d_{\mathcal{L}A}0\\
 &=-0+0-0=0
\end{align*}
by Lemma \ref{Lie derivation for LA}.
\end{proof}

We prove the following theorem, where this is a generalization of Proposition \ref{ABB theorem}.

\begin{theorem}\label{generalized ABB}
Let $A=(A,\cdot_A,\rho_A)$ be a left-symmetric algebroid over $M$ and $h$ an element in $\Gamma(S^2A)$. Then the following assertions are equivalent:
\begin{enumerate}
\item[(i)] $h$ is a Koszul-Vinberg structure on $(A,\cdot_A,\rho_A)$;
\item[(ii)] $\Pi^h$ is a Poisson structure on $\mathcal{L}A$.
\end{enumerate}
\end{theorem}
\noindent
Theorem \ref{generalized ABB} is a generalization of Proposition \ref{ABB theorem}.
\begin{proof}
For any $\alpha,\beta$ and $\gamma$ in $\Gamma(A)$, we calculate
\begin{align*}
[\Pi^h,\Pi^h]_{\mathcal{L}A}(\alpha^\vv,\beta^\vv,\gamma^\vv)&=2\langle [\Pi^{h\sharp}\alpha^\vv,\Pi^{h\sharp}\beta^\vv]_{\mathcal{L}A}-\Pi^{h\sharp}[\alpha^\vv,\beta^\vv]_{\Pi^h},\gamma^\vv\rangle\\
 &=2\langle [(h^\sharp\alpha)^\hh,(h^\sharp\beta)^\hh]_{\mathcal{L}A}-\Pi^{h\sharp}(\nabla_{h^\sharp\alpha}^A\beta-\nabla_{h^\sharp\beta}^A\alpha)^\vv,\gamma^\vv\rangle\\
 &=2(\langle [h^\sharp\alpha,h^\sharp\beta]_{A}^\hh,\gamma^\vv\rangle+\Pi^h((\nabla_{h^\sharp\alpha}^A\beta-\nabla_{h^\sharp\beta}^A\alpha)^\vv,\gamma^\vv)\\
 &=2(0+0)=0,\\
[\Pi^h,\Pi^h]_{\mathcal{L}A}(\alpha^\vv,\beta^\vv,\gamma^\hh)&=2\langle [\Pi^{h\sharp}\alpha^\vv,\Pi^{h\sharp}\beta^\vv]_{\mathcal{L}A}-\Pi^{h\sharp}[\alpha^\vv,\beta^\vv]_{\Pi^h},\gamma^\hh\rangle\\
 &=2\langle [(h^\sharp\alpha)^\hh,(h^\sharp\beta)^\hh]_{\mathcal{L}A}-\Pi^{h\sharp}(\nabla_{h^\sharp\alpha}^{A}\beta-\nabla_{h^\sharp\beta}^{A}\alpha)^\vv,\gamma^\hh\rangle\\
 &=2(\langle [h^\sharp\alpha,h^\sharp\beta]_{A}^\hh,\gamma^\hh\rangle+\langle(\nabla_{h^\sharp\alpha}^{A}\beta-\nabla_{h^\sharp\beta}^{A}\alpha)^\vv,\Pi^{h\sharp}\gamma^\hh\rangle)\\
 &=2(\langle [h^\sharp\alpha,h^\sharp\beta]_{A},\gamma\rangle\circ p_A\\
 &\qquad \qquad -\langle(\nabla_{h^\sharp\alpha}^{A}\beta)^\vv,(h^\sharp\gamma)^\vv\rangle+\langle(\nabla_{h^\sharp\beta}^{A}\alpha)^\vv,(h^\sharp\gamma)^\vv\rangle)\\
 &=2(\langle [h^\sharp\alpha,h^\sharp\beta]_{A},\gamma\rangle\circ p_A\\
 &\qquad \qquad -\langle\nabla_{h^\sharp\alpha}^{A}\beta,h^\sharp\gamma\rangle\circ p_A+\langle\nabla_{h^\sharp\beta}^{A}\alpha,h^\sharp\gamma\rangle\circ p_A)\\
 &=2(\langle [h^\sharp\alpha,h^\sharp\beta]_{A},\gamma\rangle-\rho_A(h^\sharp\alpha)\langle\beta,h^\sharp\gamma\rangle+\langle\beta,\nabla_{h^\sharp\alpha}^{A}h^\sharp\gamma\rangle\\
 &\qquad \qquad \qquad \qquad \ \ +\rho_A(h^\sharp\beta)\langle\alpha,h^\sharp\gamma\rangle-\langle\alpha,\nabla_{h^\sharp\beta}^{A}h^\sharp\gamma\rangle)\circ p_A\\
 &=2(\langle\gamma,[h^\sharp\alpha,h^\sharp\beta]_{A}\rangle-\rho_{A}(h^\sharp\alpha)\langle\beta,h^\sharp\gamma\rangle+\langle\beta,h^\sharp\alpha\cdot_Ah^\sharp\gamma\rangle\\
 &\qquad \qquad \qquad \qquad \ \ +\rho_{A}(h^\sharp\beta)\langle\alpha,h^\sharp\gamma\rangle-\langle\alpha,h^\sharp\beta\cdot_Ah^\sharp\gamma\rangle)\circ p_A\\
 &=-2\llbracket h,h \rrbracket_A(\alpha,\beta,\gamma)\circ p_A,\\
[\Pi^h,\Pi^h]_{\mathcal{L}A}(\alpha^\vv,\beta^\hh,\gamma^\hh)&=2\langle [\Pi^{h\sharp}\alpha^\vv,\Pi^{h\sharp}\beta^\hh]_{\mathcal{L}A}-\Pi^{h\sharp}[\alpha^\vv,\beta^\hh]_{\Pi^h},\gamma^\hh\rangle\\
 &=2\langle -[(h^\sharp\alpha)^\vv,(h^\sharp\beta)^\hh]_{\mathcal{L}A}-\Pi^{h\sharp}(\beta\cdot_h\alpha)^\hh,\gamma^\hh\rangle\\
 &=2(-\langle (\nabla_{h^\sharp\alpha}^A(h^\sharp\beta))^\vv,\gamma^\hh\rangle-\Pi^h((\beta\cdot_h\alpha)^\hh,\gamma^\hh)\\
 &=2(-0+0)=0,\\
[\Pi^h,\Pi^h]_{\mathcal{L}A}(\alpha^\hh,\beta^\hh,\gamma^\hh)&=2\langle [\Pi^{h\sharp}\alpha^\hh,\Pi^{h\sharp}\beta^\hh]_{\mathcal{L}A}-\Pi^{h\sharp}[\alpha^\hh,\beta^\hh]_{\Pi^h},\gamma^\hh\rangle\\
 &=2\langle [(h^\sharp\alpha)^\vv,(h^\sharp\beta)^\vv]_{\mathcal{L}A}-\Pi^{h\sharp}0,\gamma^\hh\rangle\\
 &=2\langle 0-0,\gamma^\hh\rangle=0.
\end{align*}
where we use equations (\ref{Schouten bracket of pi pi property}), (\ref{v and h lifts bracket for LA}), Lemma \ref{rho X v and rho X h properties} and Proposition \ref{bracket Pi h}. Hence, we obtain
\begin{align*}
[\Pi^h,\Pi^h]_{\mathcal{L}A}(\alpha^{\mathrm{i}}, \beta^{\mathrm{j}},\gamma^{\mathrm{k}})=
\begin{cases}
-2\llbracket h,h\rrbracket_{A}(\alpha,\beta,\gamma)\circ p_A\quad &(\text{i, j, k are two v's and one h})\\
0.\quad &(\text{otherwise})
\end{cases}
\end{align*}
Since $p_A$ is surjective, $[\Pi^h,\Pi^h]_{\mathcal{L}A}=0$ holds if and only if $\llbracket h,h\rrbracket_{A}=0$ holds.
\end{proof}

By the definitions (\ref{Pi h def vv and hh}) and (\ref{Pi h def vh and hv}) of $\Pi^h$, it follows immediately that $h$ is non-degenerate if and only if $\Pi^h$ is non-degenerate. 
In the case that a Koszul-Vinberg structure $h$ is non-degenerare, the following holds, where this is a generalization of Proposition \ref{Shima's theorem}.

\begin{corollary}\label{pH to K}
Let $A=(A,\cdot_A,\rho_A)$ be a left-symmetric algebroid over $M$ and $g$ a non-degenerate element in $\Gamma(S^2A^*)$. Let $J$ be the integrable almost complex structure defined by (\ref{Sasaki almost complex structure on LA}) from the torsion-free flat connection $\nabla^A$. Denote by $h$ the non-degenerate element in $\Gamma(S^2A)$ corresponding to $g$.  
Let $\Omega^g$ be the non-degenerate element in $\Gamma(\bigwedge^2(\mathcal{L}A)^*)$ corresponding to $\Pi^h$.
Then $g$ is a pseudo-Hessian structure on $A$ if and only if 
$\Omega^g$ is a symplectic structure on $\mathcal{L}A$. 
In this case, $(J,\Omega^g)$ is a pseudo-K\"{a}hler structure on $\mathcal{L}A$.
\end{corollary}

\begin{proof}
 We define an element $G^g$ in $\Gamma(S^2(\mathcal{L}A)^*)$ by
$G^g(X,Y):=\Omega^g(JX,Y)$.
Then it is easy to see that $G^g$ is non-degenerate.
\end{proof}

Let $A=(A,\cdot_A,\rho_A)$ be a left-symmetric algebroid over $M$ and $h$ a Koszul-Vinberg structure on $A$. Then the left-symmetric algebroid structure $(\cdot_h,\rho_A\circ h^\sharp)$ of $A^*$ is defined by Proposition \ref{Thm4.10 in [7]}. By applying Proposition \ref{Theorem 5.3.2 in CMM} to the sub-adjacent Lie algebroid $(A_h^*)^\sal=(A^*,[\cdot,\cdot]_h,\rho_A\circ h^\sharp)$ of $A_h^*$, we obtain the Poisson sturucture $\Lambda^h$ on the total space of $A$. The following theorem is a generalization of Proposition \ref{Remark 3.4.1 in ABB1}.

\begin{theorem}\label{Pi to Lambda}
With the hypothesis and notations above, it follows that
\begin{align*}
(\textstyle\bigwedge^2\displaystyle \rho_{\mathcal{L}A})(\Pi^h)=\Lambda^h,
\end{align*}
where for any $\alpha$ and $\beta$ in $\Omega^1(A)$, 
\begin{align*}
((\textstyle\bigwedge^2\displaystyle \rho_{\mathcal{L}A})(\Pi^h))(\alpha,\beta):=\Pi^h(\rho_{\mathcal{L}A}^*\alpha,\rho_{\mathcal{L}A}^*\beta).
\end{align*}
Here $\rho_{\mathcal{L}A}^*:T^*A\rightarrow (\mathcal{L}A)^*$ is the transpose of $\rho_{\mathcal{L}A}$.
\end{theorem}
\noindent
The following lemma is required to prove Theorem \ref{Pi to Lambda}.

\begin{lemma}\label{dot h no sa equal nabla no sa}
Let $h$ be an element in $\Gamma(S^2A)$. For any $\alpha$ and $\beta$ in $\Gamma(A^*)$,
\begin{align*}
\alpha\cdot_h\beta-\beta\cdot_h\alpha=\nabla_{h^\sharp\alpha}^A\beta-\nabla_{h^\sharp\beta}^A\alpha.
\end{align*}
\end{lemma}

\begin{proof}
For any $X$ in $\Gamma(A)$, we have
\begin{align*}
\langle \alpha\cdot_h\beta&-\beta\cdot_h\alpha,X\rangle\\
 &=\langle \mathcal{L}^A_{h^\sharp \alpha}\beta -R_{h^\sharp \beta}^A\alpha -d_A(h (\alpha,\beta))-(\mathcal{L}^A_{h^\sharp \beta}\alpha -R_{h^\sharp \alpha}^A\beta -d_A(h (\beta,\alpha))),X\rangle\\
 &=\rho_A(h^\sharp\alpha)\langle \beta,X\rangle-\langle \beta,\mathcal{L}^A_{h^\sharp \alpha}X\rangle+\langle \alpha,R_{h^\sharp \beta}^AX\rangle\\
 &\qquad \qquad \qquad \qquad -\rho_A(h^\sharp\beta)\langle \alpha,X\rangle+\langle \alpha,\mathcal{L}^A_{h^\sharp \beta}X\rangle-\langle \beta,R_{h^\sharp \alpha}^AX\rangle\\
 &=\langle \nabla_{h^\sharp\alpha}^A\beta,X\rangle+\langle \beta,\nabla_{h^\sharp\alpha}^AX\rangle-\langle \beta,[h^\sharp \alpha,X]_A\rangle+\langle \alpha,X\cdot_Ah^\sharp \beta\rangle\\
 &\qquad \qquad \qquad \qquad -\langle \nabla_{h^\sharp\beta}^A\alpha,X\rangle-\langle \alpha,\nabla_{h^\sharp\beta}^AX\rangle+\langle \alpha,[h^\sharp \beta,X]_A\rangle-\langle \beta,X\cdot_Ah^\sharp \alpha\rangle\\
 &=\langle \nabla_{h^\sharp\alpha}^A\beta-\nabla_{h^\sharp\beta}^A\alpha,X\rangle+\langle \beta,h^\sharp\alpha\cdot_AX\rangle-\langle \beta,h^\sharp\alpha\cdot_AX-X\cdot_Ah^\sharp \alpha\rangle-\langle \beta,X\cdot_Ah^\sharp \alpha\rangle\\
 &\qquad \qquad \qquad \qquad \qquad -\langle \alpha,h^\sharp\beta\cdot_AX\rangle+\langle \alpha,h^\sharp\beta\cdot_AX-X\cdot_Ah^\sharp \beta\rangle+\langle \alpha,X\cdot_Ah^\sharp \beta\rangle\\
 &=\langle \nabla_{h^\sharp\alpha}^A\beta-\nabla_{h^\sharp\beta}^A\alpha,X\rangle,
\end{align*}
where $[\cdot,\cdot]_A$ is the Lie bracket on the sub-adjacent Lie algebroid $A^\sal$ of $A$.
\end{proof}

\begin{proof}[\sc{Proof of Theorem \ref{Pi to Lambda}}]
Let $(x^1,\dots,x^n)$ be local coordinates on $M$, $\{e_1,\dots,e_m\}$ a local frame on $\Gamma(A)$, $(x^1,\dots,x^n,y^1,\dots,y^m)$ local coordinates on $A$ defined by $\{e_1,\dots,e_m\}$ and $\{\theta^1,\dots,\theta^m\}$ the dual frame on $\Gamma(A^*)$, where $n:=\dim M$ and $m:=\mathrm{rank}\, A$. When we write $\alpha:=\sum_{a=1}^m\alpha_a\theta^a$, for any $p$ in $M$ and $u:=\sum_{a=1}^my^a(e_a)_p$ in $A_p$, we have
\begin{align*}
\Phi_\alpha(u)=\langle u,\alpha_p\rangle=\left\langle \sum_{a=1}^my^a(e_a)_p,\sum_{b=1}^m\alpha_b(p)\theta^b_p\right\rangle=\sum_{a,b=1}^m y^a\alpha_b(p)\delta_a^b=\sum_{a=1}^my^a\alpha_a(x^1,\dots,x^n),
\end{align*}
so that we obtain
\begin{align*}
d\Phi_\alpha=\sum_{a=1}^m\left(\alpha_ady^a+\sum_{i=1}^n y^a\frac{\partial \alpha_a}{\partial x^i}dx^i\right).
\end{align*}
Hence, we calculate
\begin{align*}
\langle \rho_{\mathcal{L}A}^*d\Phi_\alpha,e_a^\vv\rangle&=\langle d\Phi_\alpha,\rho_{\mathcal{L}A}(e_a^\vv)\rangle=\left\langle \sum_{b=1}^m\left(\alpha_b dy^b+\sum_{i=1}^n y^b\frac{\partial \alpha_b}{\partial x^i}dx^i\right), \frac{\partial }{\partial y^a}\right\rangle=\sum_{b=1}^m\alpha_b\delta^b_a=\alpha_a,\\
\langle \rho_{\mathcal{L}A}^*d\Phi_\alpha,e_a^\hh\rangle&=\langle d\Phi_\alpha,\rho_{\mathcal{L}A}(e_a^\hh)\rangle\\
 &=\left\langle \sum_{b=1}^m\left(\alpha_b dy^b+\sum_{i=1}^n y^b\frac{\partial \alpha_b}{\partial x^i}dx^i\right), \sum_{j=1}^n(\rho_A)_a^j\frac{\partial }{\partial x^j}-\sum_{c,d=1}^n\Gamma_{ac}^dy^c\frac{\partial }{\partial y^d}\right\rangle\\
 &=-\sum_{b,c,d=1}^m\alpha_b\Gamma_{ac}^dy^c\delta_d^b+\sum_{i,j=1}^n\sum_{b=1}^my^b\frac{\partial \alpha_b}{\partial x^i}(\rho_A)_a^j\delta^i_j\\
 &=-\sum_{b,c=1}^m\alpha_b\Gamma_{ac}^by^c+\sum_{i=1}^n\sum_{b=1}^my^b\frac{\partial \alpha_b}{\partial x^i}(\rho_A)_a^i\\
 &=-\sum_{b,c=1}^m\alpha_b\Gamma_{ac}^by^c+\sum_{b=1}^my^b\rho_A(e_a)\alpha_b.
\end{align*}
Therefore it follows that
\begin{align*}
\rho_{\mathcal{L}A}^*d\Phi_\alpha=\sum_{a=1}^m\alpha_a(\theta^a)^\vv+\sum_{a=1}^m\left(\sum_{b=1}^my^b\rho_A(e_a)\alpha_b-\sum_{b,c=1}^m\alpha_b\Gamma_{ac}^by^c\right)(\theta^a)^\hh.
\end{align*}

Next, for any $f$ in $C^\infty(M)$, $p$ in $M$ and $u$ in $A_p$, we have
\begin{align*}
(f\circ p_A)(u)=f(p_A(u))=f(p)=f(x^1,\dots,x^n),
\end{align*}
so that we obtain $d(f\circ p_A)=\sum_{i=1}^n\frac{\partial f}{\partial x^i}dx^i$. Hence, we calculate
\begin{align*}
\langle \rho_{\mathcal{L}A}^*(f\circ p_A),e_a^\vv\rangle&=\langle d(f\circ p_A),\rho_{\mathcal{L}A}(e_a^\vv)\rangle=\left\langle \sum_{i=1}^n\frac{\partial f}{\partial x^i}dx^i, \frac{\partial }{\partial y^a}\right\rangle=0,\\
\langle \rho_{\mathcal{L}A}^*(f\circ p_A),e_a^\hh\rangle&=\langle d(f\circ p_A),\rho_{\mathcal{L}A}(e_a^\hh)\rangle=\left\langle \sum_{i=1}^n\frac{\partial f}{\partial x^i}dx^i, \sum_{j=1}^n(\rho_A)_a^j\frac{\partial }{\partial x^j}-\sum_{c,d=1}^n\Gamma_{ac}^dy^c\frac{\partial }{\partial y^d}\right\rangle\\
 &=\sum_{i,j=1}^n(\rho_A)_a^j\frac{\partial f}{\partial x^i}\delta^i_j=\sum_{i=1}^n(\rho_A)_a^i\frac{\partial f}{\partial x^i}=\rho_A(e_a)f.
\end{align*}
Therefore it follows that $\rho_{\mathcal{L}A}^*(f\circ p_A)=\sum_{a=1}^m(\rho_A(e_a)f)(\theta^a)^\hh$.

The Poisson structure $\Lambda^h$ defined by Proposition \ref{Theorem 5.3.2 in CMM} can be characterized by 
\begin{align*}
&\Lambda^h(d\Phi_\alpha,d\Phi_\beta)=\Phi_{[\alpha,\beta]_h},\\
&\Lambda^h(d\Phi_\alpha,d(f\circ p_A))=-(\rho_A(h^\sharp\alpha)f)\circ p_A,\\
&\Lambda^h(d(f\circ p_A),d(g\circ p_A))=0
\end{align*}
for any $\alpha,\beta$ in $\Gamma(A^*)$, $f$ and $g$ in $C^\infty(M)$ (See \cite{CMM}). Hence, it is sufficient to prove
\begin{align}
&((\textstyle\bigwedge^2\displaystyle \rho_{\mathcal{L}A})(\Pi^h))(d\Phi_\alpha,d\Phi_\beta)=\Phi_{[\alpha,\beta]_h},\label{d Phi d Phi}\\
&((\textstyle\bigwedge^2\displaystyle \rho_{\mathcal{L}A})(\Pi^h))(d\Phi_\alpha,d(f\circ p_A))=(\rho_A(h^\sharp\alpha)f)\circ p_A,\label{d Phi d f pA}\\
&((\textstyle\bigwedge^2\displaystyle \rho_{\mathcal{L}A})(\Pi^h))(d(f\circ p_A),d(g\circ p_A))=0\label{d f pA d g pA}
\end{align}
for any $\alpha,\beta$ in $\Gamma(A^*)$, $f$ and $g$ in $C^\infty(M)$. First, we prove (\ref{d Phi d Phi}). When we write $h:=\sum_{a,b=1}h^{ab}e_ae_b$, we calculate
\begin{align*}
((\textstyle\bigwedge^2\displaystyle \rho_{\mathcal{L}A})&(\Pi^h))(d\Phi_\alpha,d\Phi_\beta)\\
 &=\Pi^h(\rho_{\mathcal{L}A}^*d\Phi_\alpha,\rho_{\mathcal{L}A}^*d\Phi_\beta)\\
 &=\Pi^h\left(\sum_{a=1}^m\alpha_a(\theta^a)^\vv+\sum_{a=1}^m\left(\sum_{b=1}^my^b\rho_A(e_a)\alpha_b-\sum_{b,c=1}^m\alpha_b\Gamma_{ac}^by^c\right)(\theta^a)^\hh\right.,\\
 &\qquad \qquad \qquad \left.\sum_{d=1}^m\beta_d(\theta^d)^\vv+\sum_{d=1}^m\left(\sum_{b=1}^my^b\rho_A(e_d)\beta_b-\sum_{b,c=1}^m\beta_b\Gamma_{dc}^by^c\right)(\theta^d)^\hh\right)\\
 &=0+\sum_{a,d=1}^m\alpha_a\left(\sum_{b=1}^my^b\rho_A(e_d)\beta_b-\sum_{b,c=1}^m\beta_b\Gamma_{dc}^by^c\right)(h(\theta^a,\theta^d)\circ p_A)\\
 &\qquad \qquad \qquad -\sum_{a,d=1}^m\beta_d\left(\sum_{b=1}^my^b\rho_A(e_a)\alpha_b-\sum_{b,c=1}^m\alpha_b\Gamma_{ac}^by^c\right)(h(\theta^a,\theta^d)\circ p_A)+0\\
 &=\sum_{a,b,c=1}^m\alpha_ay^b\rho_A(e_c)\beta_bh^{ac}-\sum_{a,b,c,d=1}^m\alpha_a\beta_c\Gamma_{db}^cy^bh^{ad}\\
 &\qquad \qquad \qquad -\sum_{a,b,c=1}^m\beta_cy^b(\rho_A(e_a)\alpha_b)h^{ac}+\sum_{a,b,c,d=1}^m\alpha_c\beta_d\Gamma_{ab}^cy^bh^{ad},
\end{align*}
where the last step follows from rearranging the letters. On the other hand, for any $p$ in $M$ and $u=\sum_{a=1}^my^a(e_a)_p$ in $A_p$, by Lemma \ref{dot h no sa equal nabla no sa}, we have
\begin{align*}
\Phi_{[\alpha,\beta]_h}(u)&=\langle[\alpha,\beta]_{h,p},u\rangle=\left\langle[\alpha,\beta]_{h,p},\sum_{a=1}^my^a(e_a)_p\right\rangle=\left\langle \nabla_{h^\sharp\alpha}^A\beta-\nabla_{h^\sharp\beta}^A\alpha,\sum_{a=1}^my^ae_a\right\rangle_p\\
 &=\sum_{a=1}^my^a(\rho_A(h^\sharp\alpha)\langle\beta,e_a\rangle-\langle\beta,\nabla_{h^\sharp\alpha}^Ae_a\rangle-\rho_A(h^\sharp\beta)\langle\alpha,e_a\rangle+\langle\alpha,\nabla_{h^\sharp\beta}^Ae_a\rangle)(p_A(u)).
\end{align*}
We calculate
\begin{align*}
\rho_A(h^\sharp\alpha)\langle\beta,e_a\rangle&=\rho_A\left(\sum_{b,c=1}^mh^{bc}\left\langle\sum_{d=1}^m\alpha_d\theta^d,e_b\right\rangle e_c\right)\left\langle\sum_{f=1}^m\beta_f\theta^f,e_a\right\rangle\\
 &=\sum_{b,c,d,f=1}^mh^{bc}\alpha_d\delta^d_b\rho_A(e_c)(\beta_f\delta^f_a)
 =\sum_{b,c=1}^mh^{bc}\alpha_b\rho_A(e_c)\beta_a,\\
\left\langle\beta,\nabla_{h^\sharp\alpha}^Ae_a\right\rangle&=\left\langle\sum_{b=1}^m\beta_b\theta^b,\nabla_{\sum_{c,d=1}^mh^{cd}\alpha_ce_d}^Ae_a\right\rangle
 =\sum_{b,c,d=1}^m\beta_bh^{cd}\alpha_c\langle\theta^b,\nabla_{e_d}^Ae_a\rangle\\
 &=\sum_{b,c,d=1}^m\beta_bh^{cd}\alpha_c\left\langle\theta^b,\sum_{f=1}^m\Gamma_{da}^fe_f\right\rangle
 =\sum_{b,c,d,f=1}^m\beta_bh^{cd}\alpha_c\Gamma_{da}^f\delta^b_f\\
 &=\sum_{b,c,d=1}^m\beta_bh^{cd}\alpha_c\Gamma_{da}^b.
\end{align*}
Therefore we obtain
\begin{align*}
\Phi_{[\alpha,\beta]_h}&=\sum_{a=1}^my^a(\rho_A(h^\sharp\alpha)\langle\beta,e_a\rangle-\langle\beta,\nabla_{h^\sharp\alpha}^Ae_a\rangle-\rho_A(h^\sharp\beta)\langle\alpha,e_a\rangle+\langle\alpha,\nabla_{h^\sharp\beta}^Ae_a\rangle)\circ p_A\\
 &=\sum_{a=1}^my^a\left(\sum_{b,c=1}^mh^{bc}\alpha_b\rho_A(e_c)\beta_a-\sum_{b,c,d=1}^m\beta_bh^{cd}\alpha_c\Gamma_{da}^b\right.\\
 &\qquad \qquad \qquad \left.-\sum_{b,c=1}^mh^{bc}\beta_b\rho_A(e_c)\alpha_a+\sum_{b,c,d=1}^m\alpha_bh^{cd}\beta_c\Gamma_{da}^b\right)\\
 &=\sum_{a,b,c=1}^m\alpha_ay^b\rho_A(e_c)\beta_bh^{ac}-\sum_{a,b,c,d=1}^m\alpha_a\beta_c\Gamma_{db}^cy^bh^{ad}\\
 &\qquad \qquad \qquad -\sum_{a,b,c=1}^m\beta_cy^b(\rho_A(e_a)\alpha_b)h^{ac}+\sum_{a,b,c,d=1}^m\alpha_c\beta_d\Gamma_{ab}^cy^bh^{ad}\\
 &=((\textstyle\bigwedge^2\displaystyle \rho_{\mathcal{L}A})(\Pi^h))(d\Phi_\alpha,d\Phi_\beta),
\end{align*}
where the third step follows from rearranging the letters. Next we prove (\ref{d Phi d f pA}). We calculate
\begin{align*}
(&(\textstyle\bigwedge^2\displaystyle \rho_{\mathcal{L}A})(\Pi^h))(d\Phi_\alpha,d(f\circ p_A))\\
 &\quad =\Pi^h(\rho_{\mathcal{L}A}^*d\Phi_\alpha,\rho_{\mathcal{L}A}^*d(f\circ p_A))\\
 &\quad =\Pi^h\left(\sum_{a=1}^m\alpha_a(\theta^a)^\vv+\sum_{a=1}^m\left(\sum_{b=1}^my^b\rho_A(e_a)\alpha_b-\sum_{b,c=1}^m\alpha_b\Gamma_{ac}^by^c\right)(\theta^a)^\hh,\sum_{b=1}^m(\rho_A(e_b)f)(\theta^b)^\hh\right)\\
 &\quad =\left(\sum_{a,b=1}^m\alpha_a(\rho_A(e_b)f)h^{ab}\right)\circ p_A+0=\left(\rho_A\left(\sum_{a,b=1}^mh^{ab}\alpha_ae_b\right)f\right)\circ p_A\\
 &\quad =(\rho_A(h^\sharp\alpha)f)\circ p_A.
\end{align*}

 Finally, we have
 \begin{align*}
((\textstyle\bigwedge^2\displaystyle \rho_{\mathcal{L}A})(\Pi^h))(d(f\circ p_A),d(g\circ p_A))=\Pi^h\left(\sum_{a=1}^m(\rho_A(e_a)f)(\theta^a)^\hh,\sum_{b=1}^m(\rho_A(e_b)f)(\theta^b)^\hh\right)=0,
 \end{align*}
 so that (\ref{d f pA d g pA}) holds. therefore, $(\textstyle\bigwedge^2\displaystyle \rho_{\mathcal{L}A})(\Pi^h)=\Lambda^h$ holds.
\end{proof}

\begin{example}
In the case of $A=TM_\nabla$, since $\mathcal{L}(TM_\nabla)\cong TTM$, 
Theorem \ref{Pi to Lambda} recovers 
Proposition \ref{Remark 3.4.1 in ABB1}.
\end{example}

\section{Koszul-Vinberg structures with compatible structures and their associated Poisson structures with compatible structures}\label{Koszul-Vinberg structures with compatible structures on left-symmetric algebroids and their associated Poisson structures with compatible structures}


In this section, we prove that Theorem \ref{generalized ABB} can be extended to structures of which the part is Koszul-Vinberg structures, that is, compatible Koszul-Vinberg structures and Koszul-Vinberg-Nijenhuis structures.

Let $A=(A,\cdot_A,\rho_A)$ be a left-symmetric algebroid over $M$ and $\mathcal{L}A$ the plolongation of the sub-adjacent Lie algebroid $A^\sal$.

\subsection{Compatible Koszul-Vinberg structures 
and their associated compatible Poisson structures}\label{Compatible Koszul-Vinberg structures and their associated compatible Poisson structures}

First, we prove that compatible Poisson structures can be constructed from compatible Koszul-Vinberg structures.

\begin{prop}\label{CKV to CP}
Let $A=(A,\cdot_A,\rho_A)$ be a left-symmetric algebroid over $M$, $h_1$ and $h_2$ two elements in $\Gamma(S^2A)$. Then the following assertions are equivalent:
\begin{enumerate}
\item[(i)] $h_1$ and $h_2$ are compatible Koszul-Vinberg structures on $(A,\cdot_A,\rho_A)$;
\item[(ii)] $\Pi^{h_1}$ and $\Pi^{h_2}$ are compatible Poisson structures on $\mathcal{L}A$.
\end{enumerate}
\end{prop}

\begin{proof}
By Theorem \ref{generalized ABB}, $h_1,h_2$ and $h_1+h_2$ are Koszul-Vinberg structures if and only if $\Pi^{h_1},\Pi^{h_2}$ and $\Pi^{h_1+h_2}$ are Poisson structures. It follows immediately that $\Pi^{h_1+h_2}=\Pi^{h_1}+\Pi^{h_2}$, so that $\Pi^{h_1}$ and $\Pi^{h_2}$ are compatible.
\end{proof}

\begin{rem}
By straightforward calculations, for any $\alpha,\beta$ and $\gamma$ in $\Gamma(A)$, it follows that 
\begin{align*}
[\Pi^{h_1},\Pi^{h_2}]_{\mathcal{L}A}(\alpha^{\mathrm{i}}, \beta^{\mathrm{j}},\gamma^{\mathrm{k}})=
\begin{cases}
-2\llbracket h_1,h_2\rrbracket_{A}(\alpha,\beta,\gamma)\circ p_A\quad &(\text{i, j, k are two v's and one h})\\
0.\quad &(\text{otherwise})
\end{cases}
\end{align*}
We also prove Proposition \ref{CKV to CP} from this equality.
\end{rem}

In the case that both $h_1$ and $h_2$ are non-degenerate, it is obvious that the following corollary holds.

\begin{corollary}
Let $A=(A,\cdot_A,\rho_A)$ be a left-symmetric algebroid over $M$, $h_1$ and $h_2$ two non-degenerate elements in $\Gamma(S^2A)$. Denote by $\Omega^{h_1}$ and $\Omega^{h_2}$ be the non-degenerate elements in $\Gamma(\bigwedge^2(\mathcal{L}A)^*)$ corresponding to $\Pi^{h_1}$ and $\Pi^{h_2}$, respectively. 
Let $J$ be the integrable almost complex structure defined by (\ref{Sasaki almost complex structure on LA}) from the torsion-free flat connection $\nabla^A$. 
Then $h_1$ and $h_2$ are compatible non-degenerate Koszul-Vinberg structures on a left-symmetric algebroid $A$ if and only if $\Pi^{h_1}$ and $\Pi^{h_2}$ are compatible non-degenerate Poisson structures.  
In this case, both $(J,\Omega^{h_1})$ and $(J,\Omega^{h_2})$ are pseudo-K\"{a}hler structures on $\mathcal{L}A$.
\end{corollary}

\subsection{Koszul-Vinberg-Nijenhuis structures 
and their associated Poisson-Nijenhuis structures}\label{Koszul-Vinberg-Nijenhuis structures and their associated Poisson-Nijenhuis structures}

Next, we prove that Poisson-Nijenhuis structures can be constructed from Koszul-Vinberg-Nijenhuis structures. Therefore, we first prove that Nijenhuis structures on the Lie algebroid $\mathcal{L}A$ can be constructed from Nijenhuis structures on a left-symmetric algebroid $A$.

\begin{prop}\label{N on A to N tilde on LA}
Let $A=(A,\cdot_A,\rho_A)$ be a left-symmetric algebroid over $M$ and $N$ an element in $\Gamma(A^*\otimes A)$. We define $\tilde{N}$ in $\Gamma((\mathcal{L}A)^*\otimes \mathcal{L}A)$ by
\begin{align*}
\tilde{N}X^\vv:=(NX)^\vv,\quad \tilde{N}X^\hh:=(NX)^\hh
\end{align*}
for any $X$ in $\Gamma(A)$. Then $N$ is a Nijenhuis structure on $A$ if and only if $\tilde{N}$ is a Nijenhuis structure on $\mathcal{L}A$.
\end{prop}

\begin{proof}
Using (\ref{v and h lifts bracket for LA}), for any $X$ and $Y$ in $\Gamma(A)$, we calculate
\begin{align*}
\mathcal{T}^{\mathcal{L}A}_{\tilde{N}}(X^\hh,Y^\hh)&=[\tilde{N}X^\hh,\tilde{N}Y^\hh]_{\mathcal{L}A}-\tilde{N}([\tilde{N}X^\hh,Y^\hh]_{\mathcal{L}A}+[X^\hh,\tilde{N}Y^\hh]_{\mathcal{L}A}-\tilde{N}[X^\hh,Y^\hh]_{\mathcal{L}A})\\
 &=[(NX)^\hh,(NY)^\hh]_{\mathcal{L}A}\\
 &\qquad \qquad -\tilde{N}([(NX)^\hh,Y^\hh]_{\mathcal{L}A}+[X^\hh,(NY)^\hh]_{\mathcal{L}A}-\tilde{N}[X^\hh,Y^\hh]_{\mathcal{L}A})\\
 &=[NX,NY]_{A}^\hh-\tilde{N}([NX,Y]_{A}^\hh+[X,NY]_{A}^\hh-\tilde{N}[X,Y]_{A}^\hh)\\
 &=[NX,NY]_{A}^\hh-\tilde{N}([NX,Y]_{A}^\hh+[X,NY]_{A}^\hh-(N[X,Y]_{A})^\hh)\\
 &=[NX,NY]_{A}^\hh-(N([NX,Y]_{A}+[X,NY]_{A}-N[X,Y]_{A}))^\hh\\
 &=\mathcal{T}^{A^\sal}_{N}(X,Y)^\hh,\\
\mathcal{T}^{\mathcal{L}A}_{\tilde{N}}(X^\hh,Y^\vv)&=[\tilde{N}X^\hh,\tilde{N}Y^\vv]_{\mathcal{L}A}-\tilde{N}([\tilde{N}X^\hh,Y^\vv]_{\mathcal{L}A}+[X^\hh,\tilde{N}Y^\vv]_{\mathcal{L}A}-\tilde{N}[X^\hh,Y^\vv]_{\mathcal{L}A})\\
 &=[(NX)^\hh,(NY)^\vv]_{\mathcal{L}A}\\
 &\qquad \qquad -\tilde{N}([(NX)^\hh,Y^\vv]_{\mathcal{L}A}+[X^\hh,(NY)^\vv]_{\mathcal{L}A}-\tilde{N}[X^\hh,Y^\vv]_{\mathcal{L}A})\\
 &=((NX)\cdot_A(NY))^\vv-\tilde{N}(((NX)\cdot_AY)^\vv+(X\cdot_A(NY))^\vv-\tilde{N}(X\cdot_AY)^\vv)\\
 &=((NX)\cdot_A(NY))^\vv-\tilde{N}(((NX)\cdot_AY)^\vv+(X\cdot_A(NY))^\vv-(N(X\cdot_AY))^\vv)\\
 &=((NX)\cdot_A(NY))^\vv-(N((NX)\cdot_AY+X\cdot_A(NY)-N(X\cdot_AY)))^\vv\\
 &=\mathcal{T}^{A}_{N}(X,Y)^\vv,\\
\mathcal{T}^{\mathcal{L}A}_{\tilde{N}}(X^\vv,Y^\vv)&=[\tilde{N}X^\vv,\tilde{N}Y^\vv]_{\mathcal{L}A}-\tilde{N}([\tilde{N}X^\vv,Y^\vv]_{\mathcal{L}A}+[X^\vv,\tilde{N}Y^\vv]_{\mathcal{L}A}-\tilde{N}[X^\vv,Y^\vv]_{\mathcal{L}A})\\
 &=[(NX)^\vv,(NY)^\vv]_{\mathcal{L}A}\\
 &\qquad \qquad -\tilde{N}([(NX)^\vv,Y^\vv]_{\mathcal{L}A}+[X^\vv,(NY)^\vv]_{\mathcal{L}A}-\tilde{N}[X^\vv,Y^\vv]_{\mathcal{L}A})\\
 &=0-\tilde{N}(0+0-0)=0.
\end{align*}
By the injectivity of the maps that take the vertical and horizontal lifts and the fact that $\mathcal{T}_N^{A^\sal}=0$ if $\mathcal{T}_N^A=0$, the conclusion follows.
\end{proof}

There are the following relations between $N$ in $\Gamma(A^*\otimes A)$ and $\tilde{N}$ in $\Gamma((\mathcal{L}A)^*\otimes \mathcal{L}A)$.

\begin{lemma}
Let $N$ be an element in $\Gamma(A^*\otimes A)$. For any $\alpha $ in $\Gamma(A^*)$, it follows that 
\begin{align*}
\tilde{N}^*\alpha^\vv=(N^*\alpha)^\vv,\qquad \tilde{N}^*\alpha^\hh=(N^*\alpha)^\hh.
\end{align*}
\end{lemma}

\begin{proof}
For any $\mathrm{i}, \mathrm{j}$ such that $\{\mathrm{i},\mathrm{j}\}=\{\vv,\hh\}$ and $X$ in $\Gamma(A)$, we have
\begin{align*}
\langle\tilde{N}^*\alpha^\mathrm{i},X^\mathrm{i}\rangle&=\langle\alpha^\mathrm{i},\tilde{N}X^\mathrm{i}\rangle=\langle\alpha^\mathrm{i},(NX)^\mathrm{i}\rangle=\langle\alpha,NX\rangle\circ p_A=\langle N^*\alpha,X\rangle\circ p_A=\langle (N^*\alpha)^\mathrm{i},X^\mathrm{i}\rangle,\\
\langle\tilde{N}^*\alpha^\mathrm{i},X^\mathrm{j}\rangle&=\langle\alpha^\mathrm{i},\tilde{N}X^\mathrm{j}\rangle=\langle\alpha^\mathrm{i},(NX)^\mathrm{j}\rangle=0.
\end{align*}
Hence, the conclusions follow immediately.
\end{proof}

Let $N$ be a Nijenhuis structure on $A$. Then a triple $A_N=(A,\cdot_N,\rho_N)$ is a left-symmetric algebroid over $M$. Since $\tilde{N}$ is Nijenhuis on $\mathcal{L}A$ by Proposition \ref{N on A to N tilde on LA}, a triple $(\mathcal{L}A)_{\tilde{N}}=(\mathcal{L}A,[\cdot,\cdot]_{\tilde{N}},\rho_{\tilde{N}})$, where $\rho_{\tilde{N}}:=\rho_{\mathcal{L}A}\circ \tilde{N}$, is a Lie algebroid over $A$. 

\begin{prop}\label{bracket tilde N}
For the Lie algebroid $(\mathcal{L}A)_{\tilde{N}}$, for any $X$ and $Y$ in $\Gamma(A)$,
\begin{align}\label{v and h lifts bracket for LA N}
[X^\vv,Y^\vv]_{\tilde{N}}=0,\quad [X^\hh,Y^\vv]_{\tilde{N}}=(X\cdot_NY)^\vv,\quad [X^\hh,Y^\hh]_{\tilde{N}}=[X,Y]_N^\hh.
\end{align}
\end{prop}

\begin{proof}
Using (\ref{v and h lifts bracket for LA}), we calculate
\begin{align*}
[X^\vv,Y^\vv]_{\tilde{N}}&=[\tilde{N}X^\vv,Y^\vv]_{\mathcal{L}A}+[X^\vv,\tilde{N}Y^\vv]_{\mathcal{L}A}-\tilde{N}[X^\vv,Y^\vv]_{\mathcal{L}A}\\
 &=[(NX)^\vv,Y^\vv]_{\mathcal{L}A}+[X^\vv,(NY)^\vv]_{\mathcal{L}A}-\tilde{N}0=0+0-0=0,\\
[X^\hh,Y^\vv]_{\tilde{N}}&=[\tilde{N}X^\hh,Y^\vv]_{\mathcal{L}A}+[X^\hh,\tilde{N}Y^\vv]_{\mathcal{L}A}-\tilde{N}[X^\hh,Y^\vv]_{\mathcal{L}A}\\
 &=[(NX)^\hh,Y^\vv]_{\mathcal{L}A}+[X^\hh,(NY)^\vv]_{\mathcal{L}A}-\tilde{N}(X\cdot_AY)^\vv\\
 &=((NX)\cdot_AY)^\vv+(X\cdot_A(NY))^\vv-(N(X\cdot_AY))^\vv\\
 &=(X\cdot_NY)^\vv,\\
[X^\hh,Y^\hh]_{\tilde{N}}&=[\tilde{N}X^\hh,Y^\hh]_{\mathcal{L}A}+[X^\hh,\tilde{N}Y^\hh]_{\mathcal{L}A}-\tilde{N}[X^\hh,Y^\hh]_{\mathcal{L}A}\\
 &=[(NX)^\hh,Y^\hh]_{\mathcal{L}A}+[X^\hh,(NY)^\hh]_{\mathcal{L}A}-\tilde{N}[X,Y]_{A}^\hh\\
 &=[NX,Y]_{A}^\hh+[X,NY]_{A}^\hh-(N[X,Y]_A)^\hh\\
 &=[X,Y]_N^\hh.
\end{align*}
\end{proof}

\begin{lemma}\label{Lie tilde N}
Let $N$ be a Nijenhuis structure on $A$. For any $\alpha$ in $\Gamma(A^*)$ and $X$ in $\Gamma(A)$,
\begin{align*}
\mathcal{L}^{\tilde{N}}_{X^\vv}\alpha^\vv=-(R_X^N\alpha)^\hh,\quad  \mathcal{L}^{\tilde{N}}_{X^\vv}\alpha^\hh=0,\quad \mathcal{L}^{\tilde{N}}_{X^\hh}\alpha^\vv=(L_X^N\alpha)^\vv,\quad  \mathcal{L}^{\tilde{N}}_{X^\hh}\alpha^\hh=(\mathcal{L}_X^N\alpha)^\hh,
\end{align*}
where $L^N$ 
is the operator defined by (\ref {left operator})
, induced by $\cdot_N$.
\end{lemma}

\begin{proof}
Using (\ref{v and h lifts bracket for LA N}) and Lemma \ref{rho X v and rho X h properties}, for any $Y$ in $\Gamma(A^*)$, we compute
\begin{align*}
\langle\mathcal{L}^{\tilde{N}}_{X^\vv}\alpha^\vv,Y^\hh\rangle&=\rho_{\mathcal{L}A}(\tilde{N}X^\vv)\langle\alpha^\vv,Y^\hh\rangle-\langle\alpha^\vv,\mathcal{L}^{\tilde{N}}_{X^\vv}Y^\hh\rangle=\rho_{\mathcal{L}A}((NX)^\vv)0-\langle\alpha^\vv,[X^\vv,Y^\hh]_{\tilde{N}}\rangle\\
 &=0+\langle\alpha^\vv,(Y\cdot_NX)^\vv\rangle=\langle\alpha,Y\cdot_NX\rangle\circ p_A=-\langle R_X^N\alpha,Y\rangle\circ p_A\\
 &=\langle -(R_X^N\alpha)^\hh,Y^\hh\rangle,\\
\langle\mathcal{L}^{\tilde{N}}_{X^\vv}\alpha^\vv,Y^\vv\rangle&=\rho_{\mathcal{L}A}(\tilde{N}X^\vv)\langle\alpha^\vv,Y^\vv\rangle-\langle\alpha^\vv,\mathcal{L}^{\tilde{N}}_{X^\vv}Y^\vv\rangle\\
 &=\rho_{\mathcal{L}A}((NX)^\vv)(\langle\alpha,Y\rangle\circ p_A)-\langle\alpha^\vv,[X^\vv,Y^\vv]_{\tilde{N}}\rangle=0-\langle\alpha^\vv,0\rangle=0,\\
\langle\mathcal{L}^{\tilde{N}}_{X^\vv}\alpha^\hh,Y^\hh\rangle&=\rho_{\mathcal{L}A}(\tilde{N}X^\vv)\langle\alpha^\hh,Y^\hh\rangle-\langle\alpha^\hh,\mathcal{L}^{\tilde{N}}_{X^\vv}Y^\hh\rangle\\
 &=\rho_{\mathcal{L}A}((NX)^\vv)(\langle\alpha,Y\rangle\circ p_A)-\langle\alpha^\hh,[X^\vv,Y^\hh]_{\tilde{N}}\rangle\\
 &=0+\langle\alpha^\hh,(Y\cdot_NX)^\vv\rangle=0,\\
\langle\mathcal{L}^{\tilde{N}}_{X^\vv}\alpha^\hh,Y^\vv\rangle&=\rho_{\mathcal{L}A}(\tilde{N}X^\vv)\langle\alpha^\hh,Y^\vv\rangle-\langle\alpha^\hh,\mathcal{L}^{\tilde{N}}_{X^\vv}Y^\vv\rangle=\rho_{\mathcal{L}A}((NX)^\vv)0-\langle\alpha^\hh,[X^\vv,Y^\vv]_{\tilde{N}}\rangle\\
 &=0-\langle\alpha^\hh,0\rangle=0,\\
\langle\mathcal{L}^{\tilde{N}}_{X^\hh}\alpha^\vv,Y^\hh\rangle&=\rho_{\mathcal{L}A}(\tilde{N}X^\hh)\langle\alpha^\vv,Y^\hh\rangle-\langle\alpha^\vv,\mathcal{L}^{\tilde{N}}_{X^\hh}Y^\hh\rangle\\
 &=\rho_{\mathcal{L}A}((NX)^\hh)0-\langle\alpha^\vv,[X^\hh,Y^\hh]_{\tilde{N}}\rangle=0-\langle\alpha^\vv,[X,Y]_{N}^\hh\rangle=0,\\
\langle\mathcal{L}^{\tilde{N}}_{X^\hh}\alpha^\vv,Y^\vv\rangle&=\rho_{\mathcal{L}A}(\tilde{N}X^\hh)\langle\alpha^\vv,Y^\vv\rangle-\langle\alpha^\vv,\mathcal{L}^{\tilde{N}}_{X^\hh}Y^\vv\rangle\\
 &=\rho_{\mathcal{L}A}((NX)^\hh)(\langle\alpha,Y\rangle\circ p_A)-\langle\alpha^\vv,[X^\hh,Y^\vv]_{\tilde{N}}\rangle\\
 &=(\rho_{A}(NX)\langle\alpha,Y\rangle)\circ p_A-\langle\alpha^\vv,(X\cdot_NY)^\vv\rangle\\
 &=(\rho_{A}(NX)\langle\alpha,Y\rangle)\circ p_A-\langle\alpha,X\cdot_NY\rangle\circ p_A=\langle L_X^N\alpha,Y\rangle\circ p_A\\
 &=\langle (L_X^N\alpha)^\vv,Y^\vv\rangle,\\
\langle\mathcal{L}^{\tilde{N}}_{X^\hh}\alpha^\hh,Y^\hh\rangle&=\rho_{\mathcal{L}A}(\tilde{N}X^\hh)\langle\alpha^\hh,Y^\hh\rangle-\langle\alpha^\hh,\mathcal{L}^{\tilde{N}}_{X^\hh}Y^\hh\rangle\\
 &=\rho_{\mathcal{L}A}((NX)^\hh)(\langle\alpha,Y\rangle\circ p_A)-\langle\alpha^\hh,[X^\hh,Y^\hh]_{\tilde{N}}\rangle\\
 &=(\rho_{A}(NX)\langle\alpha,Y\rangle)\circ p_A-\langle\alpha^\hh,[X,Y]_{N}^\hh\rangle\\
 &=(\rho_{A}(NX)\langle\alpha,Y\rangle)\circ p_A-\langle\alpha,\mathcal{L}_X^NY\rangle\circ p_A=\langle\mathcal{L}_X^N\alpha,Y\rangle\circ p_A\\
 &=\langle(\mathcal{L}_X^N\alpha)^\hh,Y^\hh\rangle,\\
\langle\mathcal{L}^{\tilde{N}}_{X^\hh}\alpha^\hh,Y^\vv\rangle&=\rho_{\mathcal{L}A}(\tilde{N}X^\hh)\langle\alpha^\hh,Y^\vv\rangle-\langle\alpha^\hh,\mathcal{L}^{\tilde{N}}_{X^\hh}Y^\vv\rangle=\rho_{\mathcal{L}A}((NX)^\hh)0-\langle\alpha^\hh,[X^\hh,Y^\vv]_{\tilde{N}}\rangle\\
 &=0-\langle\alpha^\hh,(X\cdot_NY)^\vv\rangle=0.
\end{align*}
Hence, the conclusions follow immediately.
\end{proof}


\begin{theorem}\label{KVN to PN}
Let $A=(A,\cdot_A,\rho_A)$ be a left-symmetric algebroid over $M$, $N$ an element in $\Gamma(A^*\otimes A)$ and $h$ an element in $\Gamma(S^2A)$. Then the following assertions are equivalent:
\begin{enumerate}
\item[(i)] $(h,N)$ is a Koszul-Vinberg-Nijenhuis structure on $(A,\cdot_A,\rho_A)$;
\item[(ii)] $(\Pi^h,\tilde{N})$ is a Poisson-Nijenhuis structure on $\mathcal{L}A$.
\end{enumerate}
\end{theorem}

\begin{proof}
First, for any $\alpha$ in $\Gamma(A^*)$, we have
\begin{align*}
(\Pi^{h\sharp}\circ \tilde{N}^*)(\alpha^\hh)&=\Pi^{h\sharp}(\tilde{N}^*\alpha^\hh)=\Pi^{h\sharp}(N^*\alpha)^\hh=-(h^\sharp N^*\alpha)^\vv=-((h^\sharp\circ N^*)(\alpha))^\vv,\\
(\tilde{N}\circ \Pi^{h\sharp})(\alpha^\hh)&=\tilde{N}(\Pi^{h\sharp}\alpha^\hh)=-\tilde{N}(h^\sharp\alpha)^\vv=-(N(h^\sharp\alpha))^\vv=-((N\circ h^\sharp)(\alpha))^\vv,\\
(\Pi^{h\sharp}\circ \tilde{N}^*)(\alpha^\vv)&=\Pi^{h\sharp}(\tilde{N}^*\alpha^\vv)=\Pi^{h\sharp}(N^*\alpha)^\vv=(h^\sharp N^*\alpha)^\hh=((h^\sharp\circ N^*)(\alpha))^\hh,\\
(\tilde{N}\circ \Pi^{h\sharp})(\alpha^\vv)&=\tilde{N}(\Pi^{h\sharp}\alpha^\vv)=\tilde{N}(h^\sharp\alpha)^\hh=(N(h^\sharp\alpha))^\hh=((N\circ h^\sharp)(\alpha))^\hh.
\end{align*}
Therefore, $\Pi^{h\sharp}\circ \tilde{N}^*=\tilde{N}\circ \Pi^{h\sharp}$ holds if and only if $h^\sharp\circ N^*=N\circ h^\sharp$ holds.

Next, we prove that $[\cdot,\cdot]_{\Pi^h}^{\tilde{N}^*}=[\cdot,\cdot]_{\tilde{N},\Pi^h}$ holds if and only if $\cdot_h^{N^*}=\cdot_{N.h}$ holds. For any $\alpha$ and $\beta$ in $\Gamma(A^*)$, we compute
\begin{align*}
[\alpha^\hh,\beta^\hh]_{\Pi^h}^{\tilde{N}^*}&=[\tilde{N}^*\alpha^\hh,\beta^\hh]_{\Pi^h}+[\alpha^\hh,\tilde{N}^*\beta^\hh]_{\Pi^h}-\tilde{N}^*[\alpha^\hh,\beta^\hh]_{\Pi^h}\\
 &=[(N^*\alpha)^\hh,\beta^\hh]_{\Pi^h}+[\alpha^\hh,(N^*\beta)^\hh]_{\Pi^h}-\tilde{N}^*0=0+0+0=0,\\
[\alpha^\hh,\beta^\vv]_{\Pi^h}^{\tilde{N}^*}&=[\tilde{N}^*\alpha^\hh,\beta^\vv]_{\Pi^h}+[\alpha^\hh,\tilde{N}^*\beta^\vv]_{\Pi^h}-\tilde{N}^*[\alpha^\hh,\beta^\vv]_{\Pi^h}\\
 &=[(N^*\alpha)^\hh,\beta^\vv]_{\Pi^h}+[\alpha^\hh,(N^*\beta)^\vv]_{\Pi^h}+\tilde{N}^*(\beta\cdot_h\alpha)^\vv\\
 &=-(\beta\cdot_h(N^*\alpha))^\vv-((N^*\beta)\cdot_h\alpha)^\vv+(N^*(\beta\cdot_h\alpha))^\vv
 =-(\beta\cdot_h^{N^*}\alpha)^\vv,\\
[\alpha^\vv,\beta^\vv]_{\Pi^h}^{\tilde{N}^*}&=[\tilde{N}^*\alpha^\vv,\beta^\vv]_{\Pi^h}+[\alpha^\vv,\tilde{N}^*\beta^\vv]_{\Pi^h}-\tilde{N}^*[\alpha^\vv,\beta^\vv]_{\Pi^h}\\
 &=[(N^*\alpha)^\vv,\beta^\vv]_{\Pi^h}+[\alpha^\vv,(N^*\beta)^\vv]_{\Pi^h}-\tilde{N}^*(\nabla_{h^\sharp\alpha}^A\beta-\nabla_{h^\sharp\beta}^A\alpha)^\vv\\
 &=(\nabla_{h^\sharp N^*\alpha}^A\beta-\nabla_{h^\sharp\beta}^A(N^*\alpha))^\vv+(\nabla_{h^\sharp\alpha}^A(N^*\beta)-\nabla_{h^\sharp N^*\beta}^A\alpha)^\vv\\
 &\qquad \qquad \qquad \qquad \qquad \qquad \qquad \qquad \qquad -(N^*(\alpha\cdot_h\beta-\beta\cdot_h\alpha))^\vv\\
 &=((N^*\alpha)\cdot_h\beta-\beta\cdot_h(N^*\alpha))^\vv+(\alpha\cdot_h(N^*\beta)-(N^*\beta)\cdot_h\alpha)^\vv\\
 &\qquad \qquad \qquad \qquad \qquad \qquad \qquad \qquad \qquad -(N^*(\alpha\cdot_h\beta)-N^*(\beta\cdot_h\alpha))^\vv\\
 &=((N^*\alpha)\cdot_h\beta+\alpha\cdot_h(N^*\beta)-N^*(\alpha\cdot_h\beta)\\
 &\qquad \qquad \qquad \qquad \qquad \qquad -(\beta\cdot_h(N^*\alpha)+(N^*\beta)\cdot_h\alpha-N^*(\beta\cdot_h\alpha)))^\vv\\
 &=(\alpha\cdot_h^{N^*}\beta-\beta\cdot_h^{N^*}\beta)^\vv,
\end{align*}
where we use the definition (\ref{bracket_pi^N*}) of $[\cdot,\cdot]_{\Pi^h}^{\tilde{N}^*}$, the definition (\ref{dot_h^N*}) of $\cdot_h^{N^*}$, Lemma \ref{bracket Pi h} and Lemma \ref{dot h no sa equal nabla no sa}.

On the other hand, for any $\alpha$ and $\beta$ in $\Gamma(A^*)$, we compute
\begin{align*}
[\alpha^\hh,\beta^\hh]_{\tilde{N},\Pi^h}&=\mathcal{L}_{\Pi^{h\sharp}\alpha^\hh}^{\tilde{N}}\beta^\hh-\mathcal{L}_{\Pi^{h\sharp}\beta^\hh}^{\tilde{N}}\alpha^\hh-d_{\tilde{N}}(\Pi^h(\alpha^\hh,\beta^\hh))\\
 &=-\mathcal{L}_{(h^\sharp\alpha)^\vv}^{\tilde{N}}\beta^\hh+\mathcal{L}_{(h^\sharp\beta)^\vv}^{\tilde{N}}\alpha^\hh-\tilde{N}^*d_{\mathcal{L}A}0
 =-0+0-0
 =0,\\
[\alpha^\hh,\beta^\vv]_{\tilde{N},\Pi^h}&=\mathcal{L}_{\Pi^{h\sharp}\alpha^\hh}^{\tilde{N}}\beta^\vv-\mathcal{L}_{\Pi^{h\sharp}\beta^\vv}^{\tilde{N}}\alpha^\hh-d_{\tilde{N}}(\Pi^h(\alpha^\hh,\beta^\vv))\\
 &=-\mathcal{L}_{(h^\sharp\alpha)^\vv}^{\tilde{N}}\beta^\vv-\mathcal{L}_{(h^\sharp\beta)^\hh}^{\tilde{N}}\alpha^\hh+\tilde{N}^*d_{\mathcal{L}A}(h(\alpha,\beta)\circ p_A)\\
 &=(R_{h^\sharp\alpha}^N\beta)^\hh-(\mathcal{L}_{h^\sharp\beta}^N\alpha)^\hh+\tilde{N}^*(d_A(h(\alpha,\beta)))^\hh\\
 &=-(\mathcal{L}_{h^\sharp\beta}^N\alpha+R_{h^\sharp\alpha}^N\beta-N^*d_A(h(\alpha,\beta)))^\hh\\
 &=-(\mathcal{L}_{h^\sharp\beta}^N\alpha+R_{h^\sharp\alpha}^N\beta-d_N(h(\alpha,\beta)))^\hh
 =-(\beta\cdot_{N,h}\alpha)^\hh,\\
[\alpha^\vv,\beta^\vv]_{\tilde{N},\Pi^h}&=\mathcal{L}_{\Pi^{h\sharp}\alpha^\vv}^{\tilde{N}}\beta^\vv-\mathcal{L}_{\Pi^{h\sharp}\beta^\vv}^{\tilde{N}}\alpha^\vv-d_{\tilde{N}}(\Pi^h(\alpha^\vv,\beta^\vv))\\
 &=\mathcal{L}_{(h^\sharp\alpha)^\hh}^{\tilde{N}}\beta^\vv-\mathcal{L}_{(h^\sharp\beta)^\hh}^{\tilde{N}}\alpha^\vv+\tilde{N}^*d_{\mathcal{L}A}0\\
 &=(L_{h^\sharp\alpha}^N\beta)^\vv-(L_{h^\sharp\beta}^N\alpha)^\vv+0
 =(L_{h^\sharp\alpha}^N\beta-L_{h^\sharp\beta}^N\alpha)^\vv,
\end{align*}
where we use the definition (\ref{bracket_N,pi}) of $[\cdot,\cdot]_{\tilde{N},\Pi^h}$, the definition (\ref{dot_N,h}) of $\cdot_{N,h}$ and Lemma \ref{Lie tilde N}. We obtain
\begin{align}
L_{h^\sharp\alpha}^N\beta-L_{h^\sharp\beta}^N\alpha=\alpha\cdot_{N,h}\beta-\beta\cdot_{N,h}\alpha
\end{align}
in the same way as Lemma \ref{dot h no sa equal nabla no sa}. Hence, we have 
\begin{align*}
[\alpha^\vv,\beta^\vv]_{\tilde{N},\Pi^h}=(\alpha\cdot_{N,h}\beta-\beta\cdot_{N,h}\alpha)^\vv.
\end{align*}
Therefore, it follows immediately that $[\cdot,\cdot]_{\Pi^h}^{\tilde{N}^*}=[\cdot,\cdot]_{\tilde{N},\Pi^h}$ and $\cdot_h^{N^*}=\cdot_{N.h}$ are equivalent.
\end{proof}

Let $A=(A,\cdot_A,\rho_A)$ be a left-symmetric algebroid over $M$ and $(h,N)$ a Koszul-Vinberg-Nijenhuis structure on $A$. Then  an element $h_N$ in $\Gamma(S^2A)$ defined by $h_N^\sharp:=h^\sharp\circ N^*$ is a Koszul-Vinberg structure on $A$ \cite{WLS}. By Theorem \ref{generalized ABB}, $\Pi^{h_N}$ is a Poisson structure on $\mathcal{L}A$.

\begin{corollary}\label{hierarchy preserve}
With the hypothesis and notations above, it follows that
\begin{align*}
\Pi_{\tilde{N}}^h=\Pi^{h_N},
\end{align*}
where $\Pi_{\tilde{N}}^h$ in $\Gamma(\bigwedge^2\mathcal{L}A)$ is defined by $\Pi_{\tilde{N}}^{h\,\sharp}:=\Pi^{h\,\sharp}\circ \tilde{N}^*$.
\end{corollary}

\begin{proof}
For any $\alpha$ and $\beta$ in $\Gamma(A^*)$, by the definition, we have
\begin{align*}
\Pi^{h_N}(\alpha^\vv,\beta^\vv)=\Pi^{h_N}(\alpha^\hh,\beta^\hh)=0,\quad \Pi^{h_N}(\alpha^\vv,\beta^\hh)=h_N(\alpha,\beta)\circ p_A.
\end{align*}
On the other hand,
\begin{align*}
\Pi_{\tilde{N}}^h(\alpha^\vv,\beta^\vv)&=\Pi^h(\tilde{N}^*\alpha^\vv,\beta^\vv)
 =\Pi^h((N^*\alpha)^\vv,\beta^\vv)
 =0,\\
 \Pi_{\tilde{N}}^h(\alpha^\hh,\beta^\hh)&=\Pi^h(\tilde{N}^*\alpha^\hh,\beta^\hh)
 =\Pi^h((N^*\alpha)^\hh,\beta^\hh)=0,\\ \Pi_{\tilde{N}}^h(\alpha^\vv,\beta^\hh)&=\Pi^h(\tilde{N}^*\alpha^\vv,\beta^\hh)
 =\Pi^h((N^*\alpha)^\vv,\beta^\hh)
 =h(N^*\alpha,\beta)\circ p_A
 =h_N(\alpha,\beta)\circ p_A
\end{align*}
hold.
\end{proof}
\noindent
By Corollary \ref{hierarchy preserve}, we see that the correspondence in Theorem \ref{KVN to PN} preserves the hierarchy structures. 

The following two corollaries mean that the compatibility with a Nijenhuis structure is preserved for Corollary \ref{pH to K} and Proposition \ref{ABB theorem}. 

\begin{corollary}\label{pHN to KN}
Let $A=(A,\cdot_A,\rho_A)$ be a left-symmetric algebroid over $M$, $N$ an element in $\Gamma(A^*\otimes A)$ and $g$ a non-degenerate element in $\Gamma(S^2A^*)$. Let $J$ be the integrable almost complex structure defined by (\ref{Sasaki almost complex structure on LA}) from the torsion-free flat connection $\nabla^A$. Denote by $h$ the non-degenerate element in $\Gamma(S^2A)$ corresponding to $g$.  
Let $\Omega^g$ be the non-degenerate element in $\Gamma(\bigwedge^2(\mathcal{L}A)^*)$ corresponding to $\Pi^h$.
Then the following assertions are equivalent:
\begin{enumerate}
\item[(i)] $(g,N)$ is a pseudo-Hessian-Nijenhuis structure on a left-symmetric algebroid $A$;
\item[(ii)] $(\Omega^g,\tilde{N})$ is a symplectic-Nijenhuis structure on $\mathcal{L}A$.
\end{enumerate}
In this case, $(\Omega^g,\tilde{N},J)$ is a K\"{a}hler-Nijenhuis structure on $\mathcal{L}A$.
\end{corollary}

\begin{proof}
This follows immediately from Corollary \ref{pH to K} and Theorem \ref{KVN to PN}.
\end{proof}

\begin{corollary}\label{KVN to PN mfd}
The following assertions are equivalent:
\begin{enumerate}
\item[(i)] $(M,\nabla,h,N)$ is a Koszul-Vinberg-Nijenhuis manifold;
\item[(ii)] $(TM,\Pi^h,\tilde{N})$ is a Poisson-Nijenhuis manifold.
\end{enumerate}
Moreover, if $h$ is non-degenerate, 
$(TM,\Omega^h,\tilde{N},J)$ is a pseudo-K\"{a}hler-Nijenhuis manifold, where $\Omega^h$ is the symplectic structure on $TM$ corresponding to $\Pi^h$ and $J$ is the complex structure defined by (\ref{Sasaki almost complex structure}).
\end{corollary}

\begin{proof}
This follows immediately from Proposition \ref{ABB theorem} and Theorem \ref{KVN to PN}.
\end{proof}


\begin{example}
Let $\nabla$ be the standard flat connection on $\mathbb{R}^2$ and ($x,y$) the global affine coordinate on $\mathbb{R}^2$ with respect to $\nabla$.  This means that 
\begin{align*}
\nabla_{\frac{\partial}{\partial x}} \frac{\partial}{\partial x}=\nabla_{\frac{\partial}{\partial x}} \frac{\partial}{\partial y}=\nabla_{\frac{\partial}{\partial y}} \frac{\partial}{\partial x}=\nabla_{\frac{\partial}{\partial y}} \frac{\partial}{\partial y}=0. 
\end{align*}
Define $h,h_1$ in $\Gamma(S^2T\mathbb{R}^2)$ and $N$ in $\Gamma(T^*\mathbb{R}^2\otimes T\mathbb{R}^2)$ as follows:
\begin{align*}
h&=\frac{\partial}{\partial x}\otimes\frac{\partial}{\partial x}+\frac{\partial}{\partial y}\otimes\frac{\partial}{\partial y},\\
h_1&=\frac{1}{2}(x^2+y^2)\left(\frac{\partial}{\partial x}\otimes\frac{\partial}{\partial x}+\frac{\partial}{\partial y}\otimes\frac{\partial}{\partial y}\right)+xy\left(\frac{\partial}{\partial x}\otimes\frac{\partial}{\partial y}+\frac{\partial}{\partial y}\otimes\frac{\partial}{\partial x}\right),\\
N&= \begin{pmatrix}
  \frac{1}{2}(x^2+y^2) & xy \\
  xy & \frac{1}{2}(x^2+y^2)  
  \end{pmatrix}.
\end{align*}
Then $(h,N)$ is a Koszul-Vinberg-Nijenhuis structure on $(\mathbb{R}^2,\nabla)$ and $h_1^\sharp=h^\sharp \circ N$ holds.
Hence $h$ and $h_1$ are compatible Koszul-Vinberg structures on $(\mathbb{R}^2,\nabla)$. This example is already found in 
\cite[Example 4.7]{WLS}. 

Poisson structures $\Pi^h,\Pi^{h_1}$ and a Nijenhuis structure $\tilde{N}$ on $\mathbb{R}^4$, which are obtained from the Koszul-Vinberg structures $h,h_1$ and the Nijenhuis structure $N$ on $(\mathbb{R}^2,\nabla)$, are as follows:
\begin{align*}
\Pi^h&=-\frac{\partial}{\partial x}\wedge\frac{\partial}{\partial x'}-\frac{\partial}{\partial y}\wedge\frac{\partial}{\partial y'},\\
\Pi^{h_1}&=-\frac{1}{2}(x^2+y^2)\left(\frac{\partial}{\partial x}\wedge\frac{\partial}{\partial x'}+\frac{\partial}{\partial y}\wedge\frac{\partial}{\partial y'}\right)-xy\left(\frac{\partial}{\partial x}\wedge\frac{\partial}{\partial y'}+\frac{\partial}{\partial y}\wedge\frac{\partial}{\partial x'}\right),\\
\tilde{N}&=  \begin{pmatrix}
  N & 0 \\
  0 & N  
  \end{pmatrix}
  =
\begin{pmatrix}
  \frac{1}{2}(x^2+y^2) & xy & 0 & 0 \\
  xy & \frac{1}{2}(x^2+y^2) & 0 & 0 \\
  0 & 0 & \frac{1}{2}(x^2+y^2) & xy \\
  0 & 0 & xy & \frac{1}{2}(x^2+y^2) \\
  \end{pmatrix}.
\end{align*}
Here $(x',y')$ are the fiber coordinates under the identification $\mathbb{R}^4\cong T\mathbb{R}^2$.
From Corollary \ref{KVN to PN mfd}, $(\Pi^h,\tilde{N})$ is a Poisson-Nijenhuis structure on $\mathbb{R}^4$ and ${\Pi^{h_1}}^\sharp={\Pi^h}^\sharp \circ \tilde{N}$ holds.
Hence $\Pi^h$ and $\Pi^{h_1}$ are compatible Poisson structures on $\mathbb{R}^4$.
\end{example}

\section{Isomorphisms between several algebroids}\label{Isomorphisms between several algebroids}

In this section, we prove several algebroid isomorphisms. These isomorphisms are used in Section \ref{Jacobi-Koszul-Vinberg structures on Jacobi-left-symmetric algebroids and their associated Jacobi structures}.

\begin{prop}\label{L(TM oplus R) to T(TM oplus R)oplus R}
Let $M$ be an $n$-dimensional $C^\infty$-manifold. Then the following is a Lie algebroid isomorphism over $TM\oplus \mathbb{R}$:
\begin{align*}
\mathcal{L}(TM\oplus\mathbb{R})\cong T(TM\oplus\mathbb{R})\oplus\mathbb{R}.
\end{align*}
\end{prop}

\begin{proof}
We define a bundle map $\phi:\mathcal{L}(TM\oplus\mathbb{R})\rightarrow  T(TM\oplus\mathbb{R})\oplus\mathbb{R}$ over $TM\oplus\mathbb{R}$ by
\begin{align*}
&\phi((X,f)^\vv):=\left(X^\vv+\left(f\circ p_{TM\oplus \mathbb{R}}\right)\frac{\partial}{\partial y^{n+1}},0\right),\\
&\phi((X,f)^\cc):=\left(X^\cc+\sum_{b=1}^n\frac{\partial f}{\partial x^{b}}y^{b}\frac{\partial}{\partial y^{n+1}},f\circ p_{TM\oplus \mathbb{R}}\right)
\end{align*}
for any $X$ in $\mathfrak{X}(M)$ and $f$ in $C^\infty(M)$, where $(x^1,\dots,x^n)$ is local coordinates on $M$, $(x^1,\dots,x^n,y_1,\dots,y^{n+1})$ are local coordinates on $TM\oplus\mathbb{R}$ defined by a local frame $\left(\left(\frac{\partial}{\partial x^1},0\right),\right.$ $\left.\dots,\left(\frac{\partial}{\partial x^n},0\right),(0,1)\right)$ on $\Gamma(TM\oplus\mathbb{R})$ and $X^\vv, X^\cc$ in $\Gamma(\mathcal{L}(TM))\cong \mathfrak{X}(TM)$ are the vertical and the complete lift of $X$, respectively. 
It is easy to see that this map is a Lie isomorphism between $\mathcal{L}(TM\oplus\mathbb{R})$ and $T(TM\oplus\mathbb{R})\oplus\mathbb{R}$.
\end{proof}

We consider applying this result to Jacobi-Koszul-Vinberg structures on Affine manifolds. Let $(M,\nabla)$ be an Affine manifold.

\begin{lemma}\label{tilde TM oplus R cong T(M times R)}
As a left-symmetric algebroid over $M\times \mathbb{R}$,
\begin{align*}
\widetilde{(TM\oplus\mathbb{R})}_{(0,1)}^-\cong (T(M\times\mathbb{R}))_{\tilde{\nabla}}:=(T(M\times\mathbb{R}),\tilde{\nabla},\mathrm{id}_{T(M\times\mathbb{R})}),
\end{align*}
where for any $\tilde{X},\tilde{Y}$ in $\Gamma(\widetilde{TM})$, $\tilde{f}$ and $\tilde{g}$ in $C^\infty(M\times\mathbb{R})$,
\begin{align*}
\tilde{\nabla}_{\tilde{X}+\tilde{f}\frac{\partial}{\partial t}}\left(\tilde{Y}+\tilde{g}\frac{\partial}{\partial t}\right):=\left(\nabla_{\tilde{X}}\tilde{Y}++\tilde{f}\frac{\partial\tilde{Y}}{\partial t}\right)+\left(\tilde{X}\tilde{g}+\tilde{f}\frac{\partial\tilde{g}}{\partial t}\right)\frac{\partial}{\partial t}.
\end{align*}
\end{lemma}

\begin{proof}
A bundle map $\varphi:\widetilde{(TM\oplus\mathbb{R})}\rightarrow T(M\times\mathbb{R})$ defined by for any $\tilde{X}$ in $\Gamma(\widetilde{TM})$ and $\tilde{f}$ in $C^\infty(M\times\mathbb{R})$, $\displaystyle (\tilde{X},\tilde{f})\mapsto \tilde{X}+\tilde{f}\frac{\partial}{\partial t}$, gives a left-symmetric isomorphism from $\widetilde{(TM\oplus\mathbb{R})}_{(0,1)}^-$ into $ (T(M\times\mathbb{R}))_{\tilde{\nabla}}$.
\end{proof}

\begin{defn}
Let $A, B$ be a Lie algebroid over $M$ and $f:A\rightarrow B$ a Lie algebroid homomorphism over $M$. We define a bundle map $\mathcal{L}f:\mathcal{L}A\rightarrow \mathcal{L}B$ over $f$ by 
\begin{align*}
(\mathcal{L}f)((b,v)):=(f(b),(Tf)(v))
\end{align*}
for any $(b,v)$ in $\mathcal{L}A$ and call it the {\it prolongation map} of $f$.
\end{defn}

\begin{prop}\label{left-symmetric iso to Lie iso}
Let $A,B$ be a left-symmetric algebroid over $M$ and $f:A\rightarrow B$ a left-symmetric algebroid isomorphism. Then for any $X$ in $\Gamma(A)$,
\begin{align*}
(\mathcal{L}f)(X^\vv)=(f(X))^\vv,\quad (\mathcal{L}f)(X^\hh)=(f(X))^\hh.
\end{align*}
In particular, the prolongation map $\mathcal{L}f:\mathcal{L}A\rightarrow \mathcal{L}B$ of $f$ is a Lie algebroid isomorphism over $f$.
\end{prop}

\begin{proof}
Let $(x^1,\dots,x^n)$ be local coordinates in $M$, $\{e_1^A,\dots,e_m^A\}$ and $\{e_1^B,\dots,e_m^B\}$ local frames on $A$ and $B$, respectively, satisfying $f(e_a^A)=e_a^B$ for $a=1,\dots,m$. Since arbitrary points in $A$ and $B$ can be written as $\sum_{a=1}^my_A^a(e_a^A)_p$ and $\sum_{a=1}^my_B^a(e_a^B)_p$ for $p=(x^1,\dots,x^n)$ in $M$, $(x^1,\dots,x^n,y_A^1,\dots,y_A^m)$ and $(x^1,\dots,x^n,y_B^1,\dots,y_B^m)$ are local coordinates in $A$ and $B$, respectively. Then it follows that 
\begin{align*}
(\mathcal{L}f)((e_a^A)^\vv)&=(\mathcal{L}f)\left(\left(0,\frac{\partial}{\partial y_A^a}\right)\right)=\left(f(0),(Tf)\left(\frac{\partial}{\partial y_A^a}\right)\right)\\
 &=\left(0,(Tf)\left(\frac{d}{dt}\left(\sum_{b\neq a}y^be_b^A+(y^a+t)e_a^A\right)\right)\right)\\
 &=\left(0,\frac{d}{dt}f\left(\sum_{b\neq a}y^be_b^A+(y^a+t)e_a^A\right)\right)=\left(0,\frac{d}{dt}\left(\sum_{b\neq a}y^be_b^B+(y^a+t)e_a^B\right)\right)\\
 &=\left(0,\frac{\partial}{\partial y_B^a}\right)=(e_a^B)^\vv=(f(e_a^A))^\vv,
\end{align*}
where the third step follows from the fact that $\frac{\partial}{\partial y_A^a}$ is the differential of a curve $\sum_{b\neq a}y^be_b^A+(y^a+t)e_a^A$ through a point $(x^1,\dots,x^n,y^1,\dots,y^m)$ in $A$, and the last step follows from the fact that $\frac{\partial}{\partial y_B^a}$ is the differential of a curve $\sum_{b\neq a}y^be_b^B+(y^a+t)e_a^B$ through a point $(x^1,\dots,x^n,y^1,\dots,y^m)$ in $B$. For any $g$ in $C^\infty(M)$, we calculate that
\begin{align*}
(\mathcal{L}f)((ge_a^A)^\vv)&=(\mathcal{L}f)((g\circ p_A\circ p_{\mathcal{L}A})(e_a^A)^\vv)=(g\circ p_A\circ p_{\mathcal{L}A}\circ (\mathcal{L}f)^{-1})(\mathcal{L}f)((e_a^A)^\vv)\\
 &=(g\circ p_A\circ f^{-1}\circ p_{\mathcal{L}B})(f(e_a^A))^\vv=(g\circ p_B\circ p_{\mathcal{L}B})(f(e_a^A))^\vv=(gf(e_a^A))^\vv\\
 &=(f(ge_a^A))^\vv,
\end{align*}
so that $(\mathcal{L}f)(X^\vv)=(f(X))^\vv$ holds for any $X$ in $\Gamma(A)$. 
Next, it follows that 
\begin{align*}
(\mathcal{L}f)((e_a^A)^\hh)&=(\mathcal{L}f)\left((e_a^A\circ p_A,\rho_A(e_a^A))
-\sum_{b,c=1}^m(\Gamma_A)_{ac}^b y_A^c\left(0,\frac{\partial}{\partial y_A^b}\right)\right)\\
 &=(f(e_a^A)\circ p_B,(Tf)(\rho_A(e_a^A)))\\
 &\qquad \qquad -\sum_{b,c=1}^m((\Gamma_A)_{ac}^b\circ f^{-1})( y_A^c\circ f^{-1})\left(f(0),(Tf)\left(\frac{\partial}{\partial y_A^b}\right)\right)\\
 &=(e_a^B\circ p_B,\rho_B(f(e_a^A)))-\sum_{b,c=1}^m(\Gamma_B)_{ac}^by_B^c\left(0,\frac{\partial}{\partial y_B^b}\right)\\
 &=(e_a^B\circ p_B,\rho_B(e_a^B))-\sum_{b,c=1}^m(\Gamma_B)_{ac}^by_B^c\left(0,\frac{\partial}{\partial y_B^b}\right)=(e_a^B)^\hh,
\end{align*}
where $(\Gamma_A)_{ab}^c$ and $(\Gamma_B)_{ab}^c$ are functions defined by $e_a\cdot_Ae_b=\sum_{c=1}^m (\Gamma_A)_{ab}^c e_c$ and $e_a\cdot_Be_b=\sum_{c=1}^m (\Gamma_B)_{ab}^c e_c$, respectively, and the third step uses the facts that $(\Gamma_B)_{ab}^c=(\Gamma_A)_{ab}^c\circ f^{-1}$ and $y_B^a=y_A^a\circ f^{-1}$. Similarly to the case of the vertical lift of $e_a^A$, since $(\mathcal{L}f)((ge_a^A)^\hh)=(f(ge_a^A))^\hh$ holds for any $g$ in $C^\infty(M)$, we obtain $(\mathcal{L}f)(X^\hh)=(f(X))^\hh$ for any $X$ in $\Gamma(A)$.

Finally, it follows that for any $X$ and $Y$ in $\Gamma(A)$,
\begin{align*}
(\mathcal{L}f)([X^\vv,Y^\vv]_{\mathcal{L}A})&=(\mathcal{L}f)(0)=0=[(f(X))^\vv,(f(Y))^\vv]_{\mathcal{L}B}=[(\mathcal{L}f)(X^\vv),(\mathcal{L}f)(Y^\vv)]_{\mathcal{L}B},\\
(\mathcal{L}f)([X^\hh,Y^\vv]_{\mathcal{L}A})&=(\mathcal{L}f)((X\cdot_AY)^\vv)=(f(X\cdot_AY))^\vv=(f(X)\cdot_Bf(Y))^\vv\\
 &=[(f(X))^\hh,(f(Y))^\vv]_{\mathcal{L}B}=[(\mathcal{L}f)(X^\hh),(\mathcal{L}f)(Y^\vv)]_{\mathcal{L}B},\\
(\mathcal{L}f)([X^\hh,Y^\hh]_{\mathcal{L}A})&=(\mathcal{L}f)([X,Y]_{A}^\hh)=(f([X,Y]_{A}))^\hh=([f(X),f(Y)]_{B}^\hh\\
 &=[(f(X))^\hh,(f(Y))^\hh]_{\mathcal{L}B}=[(\mathcal{L}f)(X^\hh),(\mathcal{L}f)(Y^\hh)]_{\mathcal{L}B},
\end{align*}
where we use Proposition \ref{v and h lifts bracket} and the assumption that $f$ is a left-symmetric algebroid isomorphism, and for any $X=\sum_{a=1}^m X^ae_a^A$ in $\Gamma(A)$,
\begin{align*}
(\rho_{\mathcal{L}B}\circ \mathcal{L}f)(X^\vv)&=\rho_{\mathcal{L}B}((f(X))^\vv)=\rho_{\mathcal{L}B}\left(\left(0,\sum_{a=1}^m(X^a\circ p_B)\frac{\partial}{\partial y_B^a}\right)\right)\\
 &=\sum_{a=1}^m(X^a\circ p_B)\frac{\partial}{\partial y_B^a}\\
(Tf\circ \rho_{\mathcal{L}A})(X^\vv)&=(Tf)(\rho_{\mathcal{L}A}(X^\vv))=(Tf)\left(\rho_{\mathcal{L}A}\left(\left(0,\sum_{a=1}(X^a\circ p_A)\frac{\partial}{\partial y_A^a}\right)\right)\right)\\
 &=(Tf)\left(\sum_{a=1}(X^a\circ p_A)\frac{\partial}{\partial y_A^a}\right)=\sum_{a=1}^m(X^a\circ p_A\circ f^{-1})\frac{\partial}{\partial y_B^a}\\
 &=\sum_{a=1}^m(X^a\circ p_B)\frac{\partial}{\partial y_B^a},\\
(\rho_{\mathcal{L}B}\circ \mathcal{L}f)(X^\hh)&=\rho_{\mathcal{L}B}((f(X))^\hh)\\
 &=\rho_{\mathcal{L}B}\left(\left(\left(\sum_{a=1}^mX^ae_a^B\right)\circ p_B,\right.\right.\\
 &\qquad \qquad \qquad \qquad \left.\left.\sum_{a=1}^m(X^a\circ p_B)\left(\rho_B(e_a^B)-\sum_{b,c=1}^m(\Gamma_B)_{ac}^by_B^c\frac{\partial}{\partial y_B^b}\right)\right)\right)\\
 &=\sum_{a=1}^m(X^a\circ p_B)\left(\rho_B(e_a^B)-\sum_{b,c=1}^m(\Gamma_B)_{ac}^by_B^c\frac{\partial}{\partial y_B^b}\right),\\
(Tf\circ \rho_{\mathcal{L}A})(X^\hh)&=(Tf)\left(\rho_{\mathcal{L}A}\left(\left(\left(\sum_{a=1}^mX^ae_a^A\right)\circ p_A,\right.\right.\right.\\
&\qquad \qquad \qquad \qquad \left.\left.\left.\sum_{a=1}^m(X^a\circ p_A)\left(\rho_A(e_a^A)-\sum_{b,c=1}^m(\Gamma_A)_{ac}^by_A^c\frac{\partial}{\partial y_A^b}\right)\right)\right)\right)\\
 &=(Tf)\left(\sum_{a=1}^m(X^a\circ p_A)\left(\rho_A(e_a^A)-\sum_{b,c=1}^m(\Gamma_A)_{ac}^by_A^c\frac{\partial}{\partial y_A^b}\right)\right)\\
 &=\sum_{a=1}^m(X^a\circ p_B)\left(\rho_B(e_a^B)-\sum_{b,c=1}^m(\Gamma_B)_{ac}^by_B^c\frac{\partial}{\partial y_B^b}\right).
\end{align*}
Therefore, $\mathcal{L}f$ is a Lie algebroid isomorphism.
\end{proof}

\begin{lemma}\label{L(TM oplus R) TT(M times R) Lie algebroid isomorphism}
As a Lie algebroid over $\widetilde{TM\oplus\mathbb{R}}\cong T(M\times\mathbb{R})$,
\begin{align*}
\mathcal{L}(\widetilde{(TM\oplus\mathbb{R})}_{(0,1)}^{-})\cong TT(M\times\mathbb{R}).
\end{align*}
\end{lemma}

\begin{proof}
Applying Proposition \ref{left-symmetric iso to Lie iso} to the left-symmetric algebroid isomorphism $\varphi$ in Lemma \ref{tilde TM oplus R cong T(M times R)} and considering the composition map
\begin{align*}
\xymatrix@C=50pt{
\mathcal{L}(\widetilde{(TM\oplus\mathbb{R})}_{(0,1)}^{-}) \ar[r]^-{\mathcal{L}\varphi}_-{\cong} \ar[d]_-{} \ar@{}[rd] & \mathcal{L}(T(M\times\mathbb{R})) \ar[r]^-{\rho_{\mathcal{L}(T(M\times\mathbb{R}))}}_-{\cong} \ar[d]^-{} \ar@{}[rd] & TT(M\times\mathbb{R}) \ar[d]_-{}\\
\widetilde{(TM\oplus\mathbb{R})}_{(0,1)}^{-} \ar[r]^-{\varphi}_-{\cong} & (T(M\times\mathbb{R}))_{\tilde{\nabla}} \ar[r]^-{\mathrm{id}_{T(M\times\mathbb{R} )}}_-{\cong} & (T(M\times\mathbb{R}))_{\tilde{\nabla}}
,}
\end{align*}
this gives a Lie algebroid isomorphism from $\mathcal{L}(\widetilde{(TM\oplus\mathbb{R})}_{(0,1)}^{-})$ into $TT(M\times\mathbb{R}).$
\end{proof}

\begin{rem}\label{2tsu-composition lift to lift}
For any $\tilde{X}$ in $\Gamma(\widetilde{TM})$, $\tilde{f}$ in $C^\infty(M\times\mathbb{R})$, it follows that
\begin{align*}
(\rho_{\mathcal{L}(T(M\times\mathbb{R}))}\circ \mathcal{L}\varphi)((\tilde{X},\tilde{f})^\vv)=\left(\tilde{X}+\tilde{f}\frac{\partial}{\partial t}\right)^\vv,\ (\rho_{\mathcal{L}(T(M\times\mathbb{R}))}\circ \mathcal{L}\varphi)((\tilde{X},\tilde{f})^\hh)=\left(\tilde{X}+\tilde{f}\frac{\partial}{\partial t}\right)^\hh.
\end{align*}
\end{rem}

\begin{prop}\label{Jacobi iso to Lie iso}
Let
\begin{align*}
\xymatrix{
(A,\phi_A) \ar[r]^-{F}\ar[d]_-{p_A} \ar@{}[rd] & (B,\phi_B) \ar[d]^-{p_B}\\
M \ar[r]^-{f} & N
}
\end{align*}
be a Jacobi algebroid isomorphism over a diffeomorphism $f:M\rightarrow N$ and set $\tilde{f}:=f\times \mathrm{id}_{\mathbb{R}}$ and $\tilde{F}:=F\times \mathrm{id}_{\mathbb{R}}$. Then
\begin{align*}
\xymatrix{
\tilde{A}_{{\phi}_{A}}^{-} \ar[r]^-{\tilde{F}}\ar[d]_-{p_{\tilde{A}}} \ar@{}[rd] & \tilde{B}_{{\phi}_{B}}^{-} \ar[d]^-{p_{\tilde{B}}}\\
M\times \mathbb{R} \ar[r]^-{\tilde{f}} & N\times \mathbb{R}
}
\end{align*}
is a Lie algebroid isomorphism over a diffeomorphism $\tilde{f}$.
\end{prop}

\begin{proof}
It is easy to see that $\tilde{f}$ is a diffeomorphism and $\tilde{F}$ is a bundle isomorphism. Using the fact that the set of all time-dependent sections on $A$ (resp. $B$) can be identified with $\Gamma(\tilde{A})$ (resp. $\Gamma(\tilde{B})$), we obtain
\begin{align}
\tilde{F}(\tilde{X})&=F(\tilde{X}),\label{tilde F property}\\
\tilde{F}\left(\frac{\partial\tilde{X}}{\partial t}\right)&=\frac{\partial \tilde{F}(\tilde{X})}{\partial t}\label{tilde F differential}
\end{align}
for any $\tilde{X}$ in $\Gamma(\tilde{A})$. Then, for any $\tilde{X}$ and $\tilde{Y}$ in $\Gamma(\tilde{A})$, we have
\begin{align*}
\tilde{F}( [\tilde{X},\tilde{Y}\bar{]}_A^{\phi_A})&=\tilde{F}\left([\tilde{X},\tilde{Y}]_A+\langle\phi_A,\tilde{X}\rangle\frac{\partial\tilde{Y}}{\partial t}-\langle\phi_A,\tilde{Y}\rangle\frac{\partial\tilde{X}}{\partial t}\right)\\
 &=\tilde{F}\left([\tilde{X},\tilde{Y}]_A\right)+(\langle\phi_A,\tilde{X}\rangle\circ \tilde{f}^{-1})\tilde{F}\left(\frac{\partial\tilde{Y}}{\partial t}\right)-(\langle\phi_A,\tilde{Y}\rangle\circ \tilde{f}^{-1})\tilde{F}\left(\frac{\partial\tilde{X}}{\partial t}\right)\\
 &=F\left([\tilde{X},\tilde{Y}]_A\right)+(\langle F^*\phi_B,\tilde{X}\rangle\circ \tilde{f}^{-1})\frac{\partial\tilde{F}(\tilde{Y})}{\partial t}-(\langle F^*\phi_B,\tilde{Y}\rangle\circ \tilde{f}^{-1})\frac{\partial\tilde{F}(\tilde{X})}{\partial t}\\
 &=[F(\tilde{X}),F(\tilde{Y})]_B+(\langle \tilde{F}^*\phi_B,\tilde{X}\rangle\circ \tilde{f}^{-1})\frac{\partial\tilde{F}(\tilde{Y})}{\partial t}-(\langle \tilde{F}^*\phi_B,\tilde{Y}\rangle\circ \tilde{f}^{-1})\frac{\partial\tilde{F}(\tilde{X})}{\partial t}\\
 &=[\tilde{F}(\tilde{X}),\tilde{F}(\tilde{Y})]_B+\langle \phi_B,\tilde{F}(\tilde{X})\rangle\frac{\partial\tilde{F}(\tilde{Y})}{\partial t}-\langle \phi_B,\tilde{F}(\tilde{Y})\rangle\frac{\partial\tilde{F}(\tilde{X})}{\partial t}\\
 &=[\tilde{F}(\tilde{X}),\tilde{F}(\tilde{Y})\bar{]}_B^{\phi_B},
\end{align*}
where we use the definitions (\ref{bar kakko}) of $[\cdot,\cdot\bar{]}_A^{\phi_A}$ and $[\cdot,\cdot\bar{]}_B^{\phi_B}$ and the fact that $F$ is a Jacobi isomorphism. 

Finally, we show $T\tilde{f}\circ \bar{\rho}_A^{\phi_A}=\bar{\rho}_B^{\phi_B}\circ \tilde{F}$. For any $\tilde{X}$ in $\Gamma(\tilde{A})$, $\rho_A(\tilde{X})$ is a time-dependent vector field on $M$. Hence, for any $(p,\tau)$ in $M\times\mathbb{R}$, there exists a curve $c_\tau(s)$ in $M$ such that $c_\tau(0)=p$ and $\frac{d}{ds}c_\tau(s)|_{s=0}=\rho_A(\tilde{X}_\tau)_p$, where we denote the value of $\tilde{X}$ at time $t=\tau$ by $\tilde{X}_\tau$. Therefore a curve $c(s):=(c_\tau(s),\tau)$ in $M\times \mathbb{R}$ satisfies $c(0)=(p,\tau)$ and $\frac{d}{ds}c(s)|_{s=0}=(\rho_A(\tilde{X}_\tau)_p,\tau)=\rho_A(\tilde{X})_{(p,\tau)}$, where in the last equality we use the identification of the set of all time-dependent vector fields on $M$ and $\Gamma(\widetilde{TM})$. Then, for any $\tilde{X}$ in $\Gamma(\tilde{A})$ and $(p,\tau)$ in $M\times\mathbb{R}$, we calculate
\begin{align*}
(T\tilde{f})(\rho_A(\tilde{X}))_{\tilde{f}(p,\tau)}&=(T\tilde{f})_{(p,\tau)}(\rho_A(\tilde{X})_{(p,\tau)})
 =(T\tilde{f})_{(p,\tau)}\left(\left.\frac{d}{ds}c(s)\right|_{s=0}\right)
 =\left.\frac{d}{ds}\tilde{f}(c(s))\right|_{s=0}\\
 &=\left.\frac{d}{ds}(f(c_\tau(s)),\tau)\right|_{s=0}
 =\left(\left.\frac{d}{ds}f(c_\tau(s))\right|_{s=0},\tau\right)\\
 &=\left((Tf)_p\left(\left.\frac{d}{ds}c_\tau(s)\right|_{s=0}\right),\tau\right)
 =((Tf)_p(\rho_A(\tilde{X}_\tau)_p),\tau)\\
 &=((Tf)(\rho_A(\tilde{X}_\tau))_{f(p)},\tau)
 =(Tf)(\rho_A(\tilde{X}))_{(f(p),\tau)}
 =(Tf)(\rho_A(\tilde{X}))_{\tilde{f}(p,\tau)},
\end{align*}
where the second from the last step follows from the identification of the set of all time-dependent vector fields on $N$ and $\Gamma(\widetilde{TN})$, so that $(T\tilde{f})(\rho_A(\tilde{X}))=(Tf)(\rho_A(\tilde{X}))$ holds. Moreover, since $\left(\frac{\partial }{\partial t}\right)_{(p,\tau)}=\frac{d}{ds}(p,\tau+s)|_{s=0}$, we have
\begin{align*}
(T\tilde{f})\left(\frac{\partial }{\partial t}\right)_{\tilde{f}(p,\tau)}&=(T\tilde{f})_{(p,\tau)}\left(\left(\frac{\partial }{\partial t}\right)_{(p,\tau)}\right)
 =(T\tilde{f})_{(p,\tau)}\left(\left.\frac{d}{ds}
(p,\tau+s)\right|_{s=0}\right)\\
 &=\left.\frac{d}{ds}
\tilde{f}(p,\tau+s)\right|_{s=0}=\left.\frac{d}{ds}
(f(p),\tau+s)\right|_{s=0}=\left(\frac{\partial }{\partial t}\right)_{(f(p),\tau)}=\left(\frac{\partial }{\partial t}\right)_{\tilde{f}(p,\tau)},
\end{align*}
so that $(T\tilde{f})\left(\frac{\partial }{\partial t}\right)=\frac{\partial }{\partial t}$. Therefore, for any $\tilde{X}$ in $\Gamma(\tilde{A})$, we obtain
\begin{align*}
(T\tilde{f})(\bar{\rho}_A^{\phi_A}(\tilde{X}))&=(T\tilde{f})\left(\rho_A(\tilde{X})+\langle\phi_A,\tilde{X}\rangle\frac{\partial}{\partial t}\right)\\
 &=(T\tilde{f})(\rho_A(\tilde{X}))+(\langle\phi_A,\tilde{X}\rangle\circ \tilde{f}^{-1})(T\tilde{f})\left(\frac{\partial}{\partial t}\right)\\
 &=(Tf)(\rho_A(\tilde{X}))+(\langle F^*\phi_B,\tilde{X}\rangle\circ \tilde{f}^{-1})\frac{\partial}{\partial t}\\
 &=\rho_B(F(\tilde{X}))+(\langle \tilde{F}^*\phi_B,\tilde{X}\rangle\circ \tilde{f}^{-1})\frac{\partial}{\partial t}\\
 &=\rho_B(\tilde{F}(\tilde{X}))+\langle\phi_B,\tilde{F}(\tilde{X})\rangle\frac{\partial}{\partial t}
 =\bar{\rho}_B^{\phi_B}(\tilde{F}(\tilde{X})),
\end{align*}
where we use the fact that $F$ is a Jacobi isomorphism, so that $T\tilde{f}\circ \bar{\rho}_A^{\phi_A}=\bar{\rho}_B^{\phi_B}\circ \tilde{F}$ holds.
\end{proof}

\begin{prop}\label{KV equation to Poisson equation}
Let $A$ be a left-symmetric algebroid over $M$, $B$ a left-symmetric algebroid over $N$, $h_A$ a Koszul-Vinberg structure on $A$, $h_B$ a Koszul-Vinberg structure on $B$ and $F:A\rightarrow B$ a left-symmetric algebroid isomorphism over a diffeomorphism $f:M\rightarrow N$ such that $(S^2F)(h_A)=h_B$. Then 
\begin{align*}
(\textstyle\bigwedge^2\displaystyle\mathcal{L}F)(\Pi^{h_A})=\Pi^{h_B}
\end{align*}
holds, where for any $\xi$ and $\eta$ in $\Gamma((\mathcal{L}B)^*)$,
\begin{align*}
((S^2F)(h_A))(\xi,\eta):=h_A((\mathcal{L}F)^*\xi,(\mathcal{L}F)^*\eta)\circ F^{-1}.
\end{align*}
\end{prop}

\begin{proof}
First, for any $\alpha$ in $\Gamma(B)$, we prove that
\begin{align}\label{LF*vh to F*vh}
(\mathcal{L}F)^*\alpha^\vv=(F^*\alpha)^\vv,\quad (\mathcal{L}F)^*\alpha^\hh=(F^*\alpha)^\hh.
\end{align}
For any $X$ in $\Gamma(A)$, we compute
\begin{align*}
\langle (\mathcal{L}F)^*\alpha^\vv,X^\vv\rangle&=\langle \alpha^\vv,(\mathcal{L}F)(X^\vv)\rangle\circ F=\langle \alpha^\vv,(F(X))^\vv\rangle\circ F=(\langle \alpha,F(X)\rangle\circ p_B)\circ F\\
 &=\langle \alpha,F(X)\rangle\circ f\circ p_A=\langle F^*\alpha,X\rangle\circ p_A=\langle (F^*\alpha)^\vv,X^\vv\rangle,\\
\langle (\mathcal{L}F)^*\alpha^\vv,X^\hh\rangle&=\langle \alpha^\vv,(\mathcal{L}F)(X^\hh)\rangle\circ F=\langle \alpha^\vv,(F(X))^\hh\rangle\circ F=0=\langle (F^*\alpha)^\vv,X^\hh\rangle,\\
\langle (\mathcal{L}F)^*\alpha^\hh,X^\vv\rangle&=\langle \alpha^\hh,(\mathcal{L}F)(X^\vv)\rangle\circ F=\langle \alpha^\hh,(F(X))^\vv\rangle\circ F=0=\langle (F^*\alpha)^\hh,X^\vv\rangle,\\
\langle (\mathcal{L}F)^*\alpha^\hh,X^\hh\rangle&=\langle \alpha^\hh,(\mathcal{L}F)(X^\hh)\rangle\circ F=\langle \alpha^\hh,(F(X))^\hh\rangle\circ F=(\langle \alpha,F(X)\rangle\circ p_B)\circ F\\
 &=\langle \alpha,F(X)\rangle\circ f\circ p_A=\langle F^*\alpha,X\rangle\circ p_A=\langle (F^*\alpha)^\hh,X^\hh\rangle,
\end{align*}
so that equations (\ref{LF*vh to F*vh}) hold. Hence, for any $\alpha$ and $\beta$ in $\Gamma(B)$, it follows that
\begin{align*}
((\textstyle\bigwedge^2\displaystyle\mathcal{L}F)(\Pi^{h_A}))(\alpha^\vv,\beta^\vv)&=\Pi^{h_A}((\mathcal{L}F)^*\alpha^\vv,(\mathcal{L}F)^*\beta^\vv)\circ F^{-1}\\
 &=\Pi^{h_A}((F^*\alpha)^\vv,(F^*\beta)^\vv)\circ F^{-1}=0=\Pi^{h_B}(\alpha^\vv,\beta^\vv),\\
((\textstyle\bigwedge^2\displaystyle\mathcal{L}F)(\Pi^{h_A}))(\alpha^\vv,\beta^\hh)&=\Pi^{h_A}((\mathcal{L}F)^*\alpha^\vv,(\mathcal{L}F)^*\beta^\hh)\circ F^{-1}\\
 &=\Pi^{h_A}((F^*\alpha)^\vv,(F^*\beta)^\hh)\circ F^{-1}=(h_A(F^*\alpha,F^*\beta)\circ p_A)\circ F^{-1}\\
 &=(((S^2F)(h_A))(\alpha,\beta)\circ f)\circ p_A\circ F^{-1}\\
 &=((S^2F)(h_A))(\alpha,\beta)\circ p_B\circ F\circ F^{-1}=((S^2F)(h_A))(\alpha,\beta)\circ p_B\\
 &=h_B(\alpha,\beta)\circ p_B=\Pi^{h_B}(\alpha^\vv,\beta^\hh),\\
((\textstyle\bigwedge^2\displaystyle\mathcal{L}F)(\Pi^{h_A}))(\alpha^\hh,\beta^\hh)&=\Pi^{h_A}((\mathcal{L}F)^*\alpha^\hh,(\mathcal{L}F)^*\beta^\hh)\circ F^{-1}\\
 &=\Pi^{h_A}((F^*\alpha)^\hh,(F^*\beta)^\hh)\circ F^{-1}=0=\Pi^{h_B}(\alpha^\hh,\beta^\hh).
\end{align*}
Therefore $(\textstyle\bigwedge^2\displaystyle\mathcal{L}F)(\Pi^{h_A})=\Pi^{h_B}$ holds.
\end{proof}

\begin{prop}\label{Jacobi equation to Poisson equation}
Let $(A,\phi_A)$ be a Jacobi algebroid over $M$, $(B,\phi_B)$ a Jacobi algebroid over $N$, $\pi_A$ a Jacobi structure on $(A,\phi_A)$, $\pi_B$ a Jacobi structure on $(B,\phi_B)$ and $F:A\rightarrow B$ a Jacobi algebroid isomorphism over a diffeomorphism $f:M\rightarrow N$ such that $(\bigwedge^2F)(\pi_A)=\pi_B$. Then it follows that
\begin{align*}
(\textstyle\bigwedge^2\displaystyle\tilde{F})(\tilde{\pi}_A)=\tilde{\pi}_B.
\end{align*}
\end{prop}

\begin{proof}
For any $\tilde{\alpha}$ in $\Gamma(\tilde{B}^*)$, $X$ in $\Gamma(\tilde{A})$ and $(p,\tau)$ in $M\times\mathbb{R}$, it follows that
\begin{align*}
\langle\tilde{F}^*\tilde{\alpha},\tilde{X}\rangle_{(p,\tau)}&=\langle(\tilde{F}^*\tilde{\alpha})_{(p,\tau)},\tilde{X}_{(p,\tau)}\rangle=\langle\tilde{\alpha}_{\tilde{f}(p,\tau)},\tilde{F}_{(p,\tau)}(\tilde{X}_{(p,\tau)})\rangle=\langle\tilde{\alpha}_{(f(p),\tau)},\tilde{F}_{(p,\tau)}(\tilde{X}_{(p,\tau)})\rangle\\
 &=\langle(\tilde{\alpha}_{\tau})_{f(p)},F_{p}((\tilde{X}_{\tau})_p)\rangle=\langle(F^*\tilde{\alpha}_{\tau})_{p},(\tilde{X}_{\tau})_p\rangle=\langle(F^*\tilde{\alpha})_{(p,\tau)},\tilde{X}_{(p,\tau)}\rangle\\
 &=\langle F^*\tilde{\alpha},\tilde{X}\rangle_{(p,\tau)},
\end{align*}
where $\tilde{\alpha}_{\tau}$ in $\Gamma(B^*)$ and $\tilde{X}_{\tau}$ in $\Gamma(A)$ are the values of $\tilde{\alpha}$ and $\tilde{X}$ at time $\tau$, respectively. Hence $\tilde{F}^*\tilde{\alpha}=F^*\tilde{\alpha}$ holds. Then we calculate for any $\tilde{\alpha}, \tilde{\beta}$ in $\Gamma(\tilde{B}^*)$ and $(p,\tau)$ in $M\times\mathbb{R}$,
\begin{align*}
((\textstyle\bigwedge^2\displaystyle\tilde{F})(\tilde{\pi}_A))(\tilde{\alpha}, \tilde{\beta})_{\tilde{f}(p,\tau)}&=\tilde{\pi}_A(\tilde{F}^*\tilde{\alpha},\tilde{F}^*\tilde{\beta})_{(p,\tau)}=e^\tau\pi_A(F^*\tilde{\alpha}_\tau,F^*\tilde{\beta}_\tau)_{p}\\
 &=e^\tau((\textstyle\bigwedge^2\displaystyle F)(\pi_A))(\tilde{\alpha}_\tau,\tilde{\beta}_\tau)_{f(p)}=e^\tau\pi_B(\tilde{\alpha}_\tau,\tilde{\beta}_\tau)_{f(p)}=\tilde{\pi}_B(\tilde{\alpha},\tilde{\beta})_{(f(p),\tau)}\\
 &=\tilde{\pi}_B(\tilde{\alpha},\tilde{\beta})_{\tilde{f}(p,\tau)}.
\end{align*}
Therefore $(\textstyle\bigwedge^2\displaystyle\tilde{F})(\tilde{\pi}_A)=\tilde{\pi}_B$ holds.
\end{proof}

\section{Jacobi-Koszul-Vinberg structures and their associated Jacobi structures}\label{Jacobi-Koszul-Vinberg structures on Jacobi-left-symmetric algebroids and their associated Jacobi structures}

\begin{prop}\label{JLSA to JA}
Let $A=(A,\cdot_A,\rho_A)$ be a left-symmetric algebroid over $M$ and $\phi_0$ an element in $\Gamma(A^*)$. Then the following assertions are equivalent:
\begin{enumerate}
\item[(i)] $(A,\phi_0)$ is a Jacobi-left-symmetric algebroid over $M$;
\item[(ii)] $(\mathcal{L}A,\phi_0^\hh)$ is a Jacobi algebroid over $A$.
\end{enumerate}
\end{prop}

\begin{proof}
For any $X$ and $Y$ in $\Gamma(A)$,
\begin{align*}
(d_{\mathcal{L}A}\phi_0^\hh)(X^\vv,Y^\vv)&=\rho_{\mathcal{L}A}(X^\vv)\langle\phi_0^\hh,Y^\vv\rangle-\rho_{\mathcal{L}A}(Y^\vv)\langle\phi_0^\hh,X^\vv\rangle-\langle\phi_0^\hh,[X^\vv,Y^\vv]_{\mathcal{L}A}\rangle\\
     &=\rho_{\mathcal{L}A}(X^\vv)0-\rho_{\mathcal{L}A}(Y^\vv)0-\langle\phi_0^\hh,0\rangle\\
     &=0,\\
(d_{\mathcal{L}A}\phi_0^\hh)(X^\hh,Y^\vv)&=\rho_{\mathcal{L}A}(X^\hh)\langle\phi_0^\hh,Y^\vv\rangle-\rho_{\mathcal{L}A}(Y^\vv)\langle\phi_0^\hh,X^\hh\rangle-\langle\phi_0^\hh,[X^\hh,Y^\vv]_{\mathcal{L}A}\rangle\\
     &=\rho_{\mathcal{L}A}(X^\vv)0-\rho_{\mathcal{L}A}(Y^\vv)(\langle\phi_0,X\rangle\circ p_A)-\langle\phi_0^\hh,(\nabla_X^AY)^\vv\rangle\\
     &=0,\\
(d_{\mathcal{L}A}\phi_0^\hh)(X^\hh,Y^\hh)&=\rho_{\mathcal{L}A}(X^\hh)\langle\phi_0^\hh,Y^\hh\rangle-\rho_{\mathcal{L}A}(Y^\hh)\langle\phi_0^\hh,X^\hh\rangle-\langle\phi_0^\hh,[X^\hh,Y^\hh]_{\mathcal{L}A}\rangle\\
     &=\rho_{\mathcal{L}A}(X^\hh)(\langle\phi_0,Y\rangle\circ p_A)-\rho_{\mathcal{L}A}(Y^\hh)(\langle\phi_0,X\rangle\circ p_A)-\langle\phi_0^\hh,[X,Y]_A^\hh\rangle\\
     &=(\rho_{A}(X)\langle\phi_0,Y\rangle)\circ p_A-(\rho_{A}(Y)\langle\phi_0,X\rangle)\circ p_A-\langle\phi_0,[X,Y]_A\rangle\circ p_A,\\
     &=(\rho_{A}(X)\langle\phi_0,Y\rangle-\rho_{A}(Y)\langle\phi_0,X\rangle-\langle\phi_0,[X,Y]_A\rangle)\circ p_A,\\
     &=((d_A\phi_0)(X,Y))\circ p_A.
\end{align*}
Therefore $d_{\mathcal{L}A}\phi_0^\hh=0$ if and only if $d_{A}\phi_0=0$. This condition is equivalent with that $\delta_A\phi_0$ is symmetric.
\end{proof}

\begin{theorem}\label{generalized ABB Jacobi}
Let $(A,\phi_0)$ be a Jacobi-left-symmetric algebroid over $M$ and $h$ an element in $\Gamma(S^2A)$. Then the following assertions are equivalent:
\begin{enumerate}
\item[(i)] $h$ is a Jacobi-Koszul-Vinberg structure on $(A,\phi_0)$;
\item[(ii)] $\Pi^h$ is a Jacobi structure on $(\mathcal{L}A,\phi_0^\hh)$.
\end{enumerate}
\end{theorem}

\begin{proof}
By (\ref{phi-bracket for pi}), it follows that
\begin{align*}
[\Pi^h,\Pi^h]_{\mathcal{L}A,\phi_{0}^\hh}=[\Pi^h,\Pi^h]_{\mathcal{L}A}+2\Pi^{h\sharp}\phi_0^\hh\wedge\Pi^h.
\end{align*}
By the proof of Theorem \ref{generalized ABB}, for any $\alpha, \beta$ and $\gamma$ in $\Gamma(A)$, we have
\begin{align*}
[\Pi^h,\Pi^h]_{\mathcal{L}A}(\alpha^{\mathrm{i}}, \beta^{\mathrm{j}},\gamma^{\mathrm{k}})=
\begin{cases}
-2\llbracket h,h\rrbracket_A(\alpha,\beta,\gamma)\circ p_A\quad &(\text{i, j, k are two v's and one h})\\
0.\quad &(\text{otherwise})
\end{cases}
\end{align*}
In addition, for any $\alpha, \beta$ and $\gamma$ in $\Gamma(A)$, we calculate
\begin{align*}
(\Pi^{h\sharp}\phi_0^\hh\wedge\Pi^h)&(\alpha^{\mathrm{v}}, \beta^{\mathrm{v}},\gamma^{\mathrm{v}})\\
 &=\langle \Pi^{h\sharp}\phi_0^\hh,\alpha^\vv\rangle\Pi^h(\beta^{\mathrm{v}},\gamma^{\mathrm{v}})-\langle \Pi^{h\sharp}\phi_0^\hh,\beta^\vv\rangle\Pi^h(\alpha^{\mathrm{v}},\gamma^{\mathrm{v}})+\langle \Pi^{h\sharp}\phi_0^\hh,\gamma^\vv\rangle\Pi^h(\alpha^{\mathrm{v}},\beta^{\mathrm{v}})\\
 &=\langle(h^{\sharp}\phi_0)^\vv,\alpha^\vv\rangle\cdot 0-\langle(h^{\sharp}\phi_0)^\vv,\beta^\vv\rangle\cdot 0+\langle(h^{\sharp}\phi_0)^\vv,\gamma^\vv\rangle\cdot 0\\
 &=0,\\
 (\Pi^{h\sharp}\phi_0^\hh\wedge\Pi^h)&(\alpha^{\mathrm{v}}, \beta^{\mathrm{v}},\gamma^{\mathrm{h}})\\
  &=\langle \Pi^{h\sharp}\phi_0^\hh,\alpha^\vv\rangle\Pi^h(\beta^{\mathrm{v}},\gamma^{\mathrm{h}})-\langle \Pi^{h\sharp}\phi_0^\hh,\beta^\vv\rangle\Pi^h(\alpha^{\mathrm{v}},\gamma^{\mathrm{h}})+\langle \Pi^{h\sharp}\phi_0^\hh,\gamma^\hh\rangle\Pi^h(\alpha^{\mathrm{v}},\beta^{\mathrm{v}})\\
 &=\langle -(h^{\sharp}\phi_0)^\vv,\alpha^\vv\rangle(h(\beta,\gamma)\circ p_A)-\langle -(h^{\sharp}\phi_0)^\vv,\beta^\vv\rangle(h(\alpha,\gamma)\circ p_A)\\
 &\qquad \qquad \qquad \qquad \qquad \qquad \qquad \qquad \qquad \qquad \qquad \quad +\langle -(h^{\sharp}\phi_0)^\vv,\gamma^\hh\rangle\cdot 0\\
 &=-(\langle h^{\sharp}\phi_0,\alpha\rangle\circ p_A)(h(\beta,\gamma)\circ p_A)+(\langle h^{\sharp}\phi_0,\beta\rangle\circ p_A)(h(\alpha,\gamma)\circ p_A)+0\\
 &=-(h(\phi_0,\alpha)h(\beta,\gamma)- h(\phi_0,\beta)h(\alpha,\gamma))\circ p_A,\\
(\Pi^{h\sharp}\phi_0^\hh\wedge\Pi^h)&(\alpha^{\mathrm{v}}, \beta^{\mathrm{h}},\gamma^{\mathrm{h}})\\
  &=\langle \Pi^{h\sharp}\phi_0^\hh,\alpha^\vv\rangle\Pi^h(\beta^{\mathrm{h}},\gamma^{\mathrm{h}})-\langle \Pi^{h\sharp}\phi_0^\hh,\beta^\hh\rangle\Pi^h(\alpha^{\mathrm{v}},\gamma^{\mathrm{h}})+\langle \Pi^{h\sharp}\phi_0^\hh,\gamma^\hh\rangle\Pi^h(\alpha^{\mathrm{v}},\beta^{\mathrm{h}})\\
  &=\langle -(h^{\sharp}\phi_0)^\vv,\alpha^\vv\rangle\cdot0-\langle -(h^{\sharp}\phi_0)^\vv,\beta^\hh\rangle(h(\alpha,\gamma)\circ p_A)\\
  &\qquad \qquad \qquad \qquad \qquad \qquad \qquad \qquad \qquad \quad +\langle -(h^{\sharp}\phi_0)^\vv,\gamma^\hh\rangle(h(\alpha,\beta)\circ p_A)\\
  &=0-0\cdot(h(\alpha,\gamma)\circ p_A)+0\cdot(h(\alpha,\beta)\circ p_A)\\
  &=0,\\
(\Pi^{h\sharp}\phi_0^\hh\wedge\Pi^h)&(\alpha^{\mathrm{h}}, \beta^{\mathrm{h}},\gamma^{\mathrm{h}})\\
 &=\langle \Pi^{h\sharp}\phi_0^\hh,\alpha^\hh\rangle\Pi^h(\beta^{\mathrm{hh}},\gamma^{\mathrm{hh}})-\langle \Pi^{h\sharp}\phi_0^\hh,\beta^\hh\rangle\Pi^h(\alpha^{\mathrm{h}},\gamma^{\mathrm{h}})+\langle \Pi^{h\sharp}\phi_0^\hh,\gamma^\hh\rangle\Pi^h(\alpha^{\mathrm{h}},\beta^{\mathrm{h}})\\
 &=\langle(h^{\sharp}\phi_0)^\vv,\alpha^\hh\rangle\cdot 0-\langle(h^{\sharp}\phi_0)^\vv,\beta^\hh\rangle\cdot 0+\langle(h^{\sharp}\phi_0)^\vv,\gamma^\hh\rangle\cdot 0\\
 &=0.
\end{align*}
Since 
\begin{align*}
[\Pi^h,\Pi^h]_{\mathcal{L}A,\phi_{0}^\hh}(\alpha^\vv,\beta^\vv,\gamma^\hh)&=([\Pi^h,\Pi^h]_{\mathcal{L}A}+2\Pi^{h\sharp}\phi_0^\hh\wedge\Pi^h)(\alpha^\vv,\beta^\vv,\gamma^\hh)\\
 &=-2(\llbracket h,h\rrbracket_A(\alpha,\beta,\gamma)+h(\phi_0,\alpha)h(\beta,\gamma)- h(\phi_0,\beta)h(\alpha,\gamma))\circ p_A\\
 &=-2\llbracket h,h\rrbracket_{A,\phi_0}(\alpha,\beta,\gamma)\circ p_A
\end{align*}
holds for any $\alpha, \beta$ and $\gamma$ in $\Gamma(A)$, we obtain
\begin{align*}
[\Pi^h,\Pi^h]_{\mathcal{L}A,\phi_0^\hh}(\alpha^{\mathrm{i}}, \beta^{\mathrm{j}},\gamma^{\mathrm{k}})=
\begin{cases}
-2\llbracket h,h\rrbracket_{A,\phi_0}(\alpha,\beta,\gamma)\circ p_A\quad &(\text{i, j, k are two v's and one h})\\
0.\quad &(\text{otherwise})
\end{cases}
\end{align*}
Since $p_A$ is surjective, $[\Pi^h,\Pi^h]_{\mathcal{L}A,\phi_0^\hh}=0$ holds if and only if $\llbracket h,h\rrbracket_{A,\phi_0}=0$ holds.
\end{proof}

\begin{rem}
By using $\phi_0^\vv$ instead of $\phi_0^\hh$ in Proposition \ref{JLSA to JA}, it follows that $\phi_0^\vv$ is a $d_{\mathcal{L}A}$-closed if and only if $\phi_0$ is a $\delta_A$-closed. In particular, $\delta_A\phi_0(=0)$ is symmetric. Therefore if $(\mathcal{L}A,\phi_0^\vv)$ is a Jacobi algebroid, then $(A,\phi_0)$ is a Jacobi-left-symmetric algebroid. In addition, 
for any $\alpha, \beta$ and $\gamma$ in $\Gamma(A)$, it follows that
\begin{align*}
[\Pi^h,\Pi^h]_{\mathcal{L}A,\phi_0^\vv}(\alpha^{\mathrm{i}}, \beta^{\mathrm{j}},\gamma^{\mathrm{k}})=
\begin{cases}
-2\llbracket h,h\rrbracket_{A}(\alpha,\beta,\gamma)\circ p_A\ &(\text{i, j, k are two v's and one h})\\
-2(h(\phi_0,\beta)h(\alpha,\gamma)-\\
\qquad \quad h(\phi_0,\gamma)h(\alpha,\beta))\circ p_A\ &(\text{i, j, k are one v and two h's})\\
0.\quad &(\text{otherwise})
\end{cases}
\end{align*}
Since $p_A$ is surjective, 
if $[\Pi^h,\Pi^h]_{\mathcal{L}A,\phi_0^\hh}$ is a Jacobi structure on $(\mathcal{L}A,\phi_0^\vv)$, then $\llbracket h,h\rrbracket_{A,\phi_0}$ is a Jacobi-Koszul-Vinberg structure on $(A,\phi_0)$. 
\end{rem}

%

\begin{theorem}\label{JKV to Jacobi}
The following assertions are equivalent:
\begin{enumerate}
\item[(i)] $(M,\nabla,h,E)$ is a Jacobi-Koszul-Vinberg manifold;
\item[(ii)] $(TM\oplus\mathbb{R}, \tilde{\Lambda}, \tilde{E})$ is a Jacobi manifold,
\end{enumerate}
where $(\tilde{\Lambda},\tilde{E}):=(\bigwedge^2\phi)(\Pi^{(h,E)})$ and $\Pi^{(h,E)}$ is a Jacobi structure on a Jacobi algebroid $(\mathcal{L}(TM\oplus\mathbb{R}),(0,1)^\hh)$ corresponding with a Jacobi-Koszul-Vinberg structure $(h,E)$ on $((TM\oplus \mathbb{R})_{\bar{\nabla}},(0,1))$ by Theorem \ref{generalized ABB Jacobi}.
\end{theorem}

\begin{proof}
$(M,\nabla,h,E)$ is a Jacobi-Koszul-Vinberg manifold if and only if $(h,E)$ is a Jacobi-Koszul-Vinberg structure on a Jacobi-left-symmetric algebroid $((TM\oplus\mathbb{R})_{\bar{\nabla}},(0,1))$ over $M$. By Theorem \ref{generalized ABB Jacobi}, this condition is equivalent with $\Pi^{(h,E)}$ being a Jacobi structure on $(\mathcal{L}(TM\oplus\mathbb{R}),(0,1)^\hh)$. Then we have for any $X$ in $\mathfrak{X}(M)$ and $f$ in $C^\infty(M)$,
\begin{align*}
&\langle (0,1)^\hh,(X,f)^\vv\rangle=0,\\
&\langle (0,1)^\hh,(X,0)^\hh\rangle=\langle (0,1),(X,0)\rangle=0,\\
&\langle (0,1)^\hh,(0,1)^\hh\rangle=\langle (0,1),(0,1)\rangle=1.
\end{align*}
For a Lie algebroid isomorphism $\phi:(\mathcal{L}(TM\oplus\mathbb{R}),[\cdot,\cdot]_{\mathcal{L}(TM\oplus\mathbb{R})},\rho_{\mathcal{L}(TM\oplus\mathbb{R})})\cong  (T(TM\oplus\mathbb{R})\oplus\mathbb{R},[\cdot,\cdot]_{T(TM\oplus\mathbb{R})\oplus\mathbb{R}},\rho_{T(TM\oplus\mathbb{R})\oplus\mathbb{R}})$ over $TM\oplus\mathbb{R}$ in Proposition \ref{L(TM oplus R) to T(TM oplus R)oplus R}, $\phi^*(0,1)=(0,1)^\hh$ holds, where $(0,1)$ on the left-hand side consists of $0$ in $\Omega^1(TM\oplus\mathbb{R})$ and $1$ in $C^\infty(TM\oplus\mathbb{R})$. 
Therefore $\phi$ is also a Jacobi algebroid isomorphism between $(\mathcal{L}(TM\oplus\mathbb{R}),(0,1)^\hh)$ and $  (T(TM\oplus\mathbb{R})\oplus\mathbb{R},(0,1))$ over $TM\oplus\mathbb{R}$. We denote the element in $\Gamma(\bigwedge^2(T(TM\oplus\mathbb{R})\oplus\mathbb{R}))$ corresponding with $\Pi^{(h,E)}$ by $\phi$, by $(\tilde{\Lambda}, \tilde{E})$. Then $(\tilde{\Lambda}, \tilde{E})$ is a Jacobi structure on $(T(TM\oplus\mathbb{R})\oplus\mathbb{R},(0,1))$. This condition is equivalent with $(TM\oplus\mathbb{R}, \tilde{\Lambda}, \tilde{E})$ being a Jacobi manifold.
\end{proof}

Let $(A,\phi_0)$ be a Jacobi-left-symmetric algebroid over $M$. By Proposition \ref{Jacobi-lsa to lsa}, $(\tilde{A},\bar{\cdot}_A^{\phi_0},\bar{\rho}_A^{\phi_0})$ is a left-symmetric algebroid over $M\times\mathbb{R}$ and its sub-adjacent Lie algebroid is $\tilde{A}_{{\phi}_{0}}^{-}$. The prolongation $\mathcal{L}(\tilde{A}_{{\phi}_{0}}^{-})=(\mathcal{L}\tilde{A},[\cdot,\cdot]_{\mathcal{L}\tilde{A}},\rho_{\mathcal{L}\tilde{A}})$ of $\tilde{A}_{{\phi}_{0}}^{-}$ is a Lie algebroid over $\tilde{A}$. On the other hand, $(\mathcal{L}A,\phi_0^\hh)$ is a Jacobi algebroid over $A$. Then $\widetilde{(\mathcal{L}A)}_{{\phi}_{0}^\hh}^{-}=(\widetilde{\mathcal{L}A},[\cdot,\cdot\bar{]}_{\mathcal{L}A}^{\phi_0^\hh},\bar{\rho}_{\mathcal{L}A}^{\phi_0^\hh})$ is a Lie algebroid over $A\times\mathbb{R}(=\tilde{A})$ by the general theory of Jacobi algebroids.

\begin{lemma}\label{LA Lie algebroid isomorphism}
As a Lie algebroid over $\tilde{A}=A\times \mathbb{R}$,
\begin{align*}
\mathcal{L}(\tilde{A}_{{\phi}_{0}}^{-})\cong \widetilde{(\mathcal{L}A)}_{{\phi}_{0}^\hh}^{-}.
\end{align*}
\end{lemma}

\begin{proof}
Let $\left\{H_a, V_a\right\}_{a=1}^m$ and $\left\{H_a', V_a'\right\}_{a=1}^m$ be local frames on $\Gamma(\mathcal{L}A)$ and $\Gamma(\mathcal{L}(\tilde{A}_{{\phi}_{0}}^{-}))$ consisting of the horizontal and the vertical lifts in Subsection \ref{Lie algebroids and Poisson structures}, respectively. By regarding $\Gamma(\widetilde{\mathcal{L}A})$ as the time-dependent sections of $\mathcal{L}A$, it follows that $\left\{H_a, V_a\right\}_{a=1}^m$ is also a local frame on $\Gamma(\widetilde{\mathcal{L}A})$. We define a bundle map $\psi:\mathcal{L}(\tilde{A}_{{\phi}_{0}}^{-})\rightarrow \widetilde{(\mathcal{L}A)}_{{\phi}_{0}^\hh}^{-}$ over $\tilde{A}$ by
\begin{align*}
\psi(H_{a,(u,t)}'):=H_{a,(u,t)},\quad \psi(V_{a,(u,t)}'):=V_{a,(u,t)}
\end{align*}
for any $(u,t)$ in $\tilde{A}$ and by extended linearly to a general element in a fiber $\mathcal{L}(\tilde{A}_{{\phi}_{0}}^{-})_{(u,t)}$. It is easy to see that this map is a Lie isomorphism between $\mathcal{L}(\tilde{A}_{{\phi}_{0}}^{-})$ and $\widetilde{(\mathcal{L}A)}_{{\phi}_{0}^\hh}^{-}$ over $\tilde{A}$.
\end{proof}

\begin{rem}
The map induced by $\psi$ between the sections, denoted by the same symbol $\psi$, is given by for any $\tilde{X}$ in $\Gamma(\tilde{A})$,
\begin{align*}
\psi\left(\tilde{X}_{\mathcal{L}\tilde{A}}^\vv\right)=\tilde{X}_{\widetilde{\mathcal{L}A}}^\vv,\qquad \psi\left(\tilde{X}_{\mathcal{L}\tilde{A}}^\hh\right)=\tilde{X}_{\widetilde{\mathcal{L}A}}^\hh, 
\end{align*}
where we denote the vertical and the horizontal lifts in $\Gamma(\mathcal{L}\tilde{A})$ of $\tilde{X}$ by $\tilde{X}_{\mathcal{L}\tilde{A}}^\vv,\tilde{X}_{\mathcal{L}\tilde{A}}^\hh$, and in $\Gamma(\widetilde{\mathcal{L}A})$ of $\tilde{X}$ by $\tilde{X}_{\widetilde{\mathcal{L}A}}^\vv,\tilde{X}_{\widetilde{\mathcal{L}A}}^\hh$.
\end{rem}

\begin{lemma}
For any $\tilde{\alpha}$ in $\Gamma(\tilde{A}^*)$, We denote the vertical and the horizontal lifts in $\Gamma((\mathcal{L}\tilde{A})^*)$ of $\tilde{\alpha}$ by $\tilde{\alpha}_{\mathcal{L}\tilde{A}}^\vv,\tilde{\alpha}_{\mathcal{L}\tilde{A}}^\hh$, and in $\Gamma\left(\widetilde{(\mathcal{L}A)}^*\right)$ by $\tilde{\alpha}_{\widetilde{\mathcal{L}A}}^\vv,\tilde{\alpha}_{\widetilde{\mathcal{L}A}}^\hh$, respectively. 
Let $\psi$ be the Lie algebroid isomorphism in the proof of Lemma \ref{LA Lie algebroid isomorphism}. Then for any $\tilde{\alpha}$ in $\Gamma(\tilde{A}^*)$,
\begin{align*}
\psi^*\tilde{\alpha}_{\widetilde{\mathcal{L}A}}^\vv=\tilde{\alpha}_{\mathcal{L}\tilde{A}}^\vv,\qquad \psi^*\tilde{\alpha}_{\widetilde{\mathcal{L}A}}^\hh=\tilde{\alpha}_{\mathcal{L}\tilde{A}}^\hh.
\end{align*}
\end{lemma}

\begin{proof}
 For any $\tilde{X}$ in $\Gamma(\tilde{A})$, We calculate
\begin{align*}
\left\langle \psi^*\tilde{\alpha}_{\widetilde{\mathcal{L}A}}^\vv,\tilde{X}_{\mathcal{L}\tilde{A}}^\vv\right\rangle&=\left\langle \tilde{\alpha}_{\widetilde{\mathcal{L}A}}^\vv,\psi\left(\tilde{X}_{\mathcal{L}\tilde{A}}^\vv\right)\right\rangle\circ\psi
 =\left\langle \tilde{\alpha}_{\widetilde{\mathcal{L}A}}^\vv,\tilde{X}_{\widetilde{\mathcal{L}A}}^\vv\right\rangle\circ\psi
 =\langle \tilde{\alpha},\tilde{X}\rangle\circ p_{\widetilde{\mathcal{L}A}}\circ\psi\\
 &=\langle \tilde{\alpha},\tilde{X}\rangle\circ p_{\mathcal{L}\tilde{A}}
 =\left\langle \tilde{\alpha}_{\mathcal{L}\tilde{A}}^\vv,\tilde{X}_{\mathcal{L}\tilde{A}}^\vv\right\rangle,\\
\left\langle \psi^*\tilde{\alpha}_{\widetilde{\mathcal{L}A}}^\vv,\tilde{X}_{\mathcal{L}\tilde{A}}^\hh\right\rangle&=\left\langle \tilde{\alpha}_{\widetilde{\mathcal{L}A}}^\vv,\psi\left(\tilde{X}_{\mathcal{L}\tilde{A}}^\hh\right)\right\rangle\circ\psi
 =\left\langle \tilde{\alpha}_{\widetilde{\mathcal{L}A}}^\vv,\tilde{X}_{\widetilde{\mathcal{L}A}}^\hh\right\rangle\circ\psi=0.
\end{align*}
Therefore $\psi^*\tilde{\alpha}_{\widetilde{\mathcal{L}A}}^\vv=\tilde{\alpha}_{\mathcal{L}\tilde{A}}^\vv$. Similarly, it is easy to see that $\psi^*\tilde{\alpha}_{\widetilde{\mathcal{L}A}}^\hh=\tilde{\alpha}_{\mathcal{L}\tilde{A}}^\hh$ holds.
\end{proof}

Let $h$ be a Jacobi-Koszul-Vinberg structure on $(A,\phi_0)$ and $\tilde{h}$ the Koszul-Vinbergization of $h$. By Theorem \ref{generalized ABB}, $\Pi^{\tilde{h}}$ is a Poisson structure on $\mathcal{L}(\tilde{A}_{{\phi}_{0}}^{-})$. On the other hand, $\Pi^{h}$ is a Jacobi structure on $(\mathcal{L}A,\phi_0^\hh)$ by Theorem \ref{generalized ABB Jacobi}. Let $\widetilde{\Pi^h}$ be the Poissonization of $\Pi^{h}$. Then:

\begin{theorem}\label{psi Poisson isomorphism}
Let $\psi$ be the Lie algebroid isomorphism in the proof of Theorem \ref{LA Lie algebroid isomorphism}. Then
\begin{align}\label{Poisson corresponding with the Koszul-Vinbergization, the Poissonization equation}
(\textstyle\bigwedge^2\displaystyle \psi)(\Pi^{\tilde{h}})=\widetilde{\Pi^h}.
\end{align}
\end{theorem}

\begin{proof}
For any $\tilde{\alpha},\tilde{\beta}$ in $\Gamma(\tilde{A}^*)$, we calculate
\begin{align*}
((\textstyle\bigwedge^2\displaystyle \psi)(\Pi^{\tilde{h}}))\left(\tilde{\alpha}_{\widetilde{\mathcal{L}A}}^\vv,\tilde{\beta}_{\widetilde{\mathcal{L}A}}^\vv\right)&=\Pi^{\tilde{h}}\left(\psi^*\tilde{\alpha}_{\widetilde{\mathcal{L}A}}^\vv,\psi^*\tilde{\beta}_{\widetilde{\mathcal{L}A}}^\vv\right)=\Pi^{\tilde{h}}\left(\tilde{\alpha}_{\mathcal{L}\tilde{A}}^\vv,\tilde{\beta}_{\mathcal{L}\tilde{A}}^\vv\right)=0,\\
\widetilde{\Pi^h}\left(\tilde{\alpha}_{\widetilde{\mathcal{L}A}}^\vv,\tilde{\beta}_{\widetilde{\mathcal{L}A}}^\vv\right)&=e^{-t}\Pi^h\left(\tilde{\alpha}_{\widetilde{\mathcal{L}A}}^\vv,\tilde{\beta}_{\widetilde{\mathcal{L}A}}^\vv\right)=0,\\
((\textstyle\bigwedge^2\displaystyle \psi)(\Pi^{\tilde{h}}))\left(\tilde{\alpha}_{\widetilde{\mathcal{L}A}}^\vv,\tilde{\beta}_{\widetilde{\mathcal{L}A}}^\hh\right)&=\Pi^{\tilde{h}}\left(\psi^*\tilde{\alpha}_{\widetilde{\mathcal{L}A}}^\vv,\psi^*\tilde{\beta}_{\widetilde{\mathcal{L}A}}^\hh\right)=\Pi^{\tilde{h}}\left(\tilde{\alpha}_{\mathcal{L}\tilde{A}}^\vv,\tilde{\beta}_{\mathcal{L}\tilde{A}}^\hh\right)=\tilde{h}(\tilde{\alpha},\tilde{\beta})\circ p_{\tilde{A}},\\
\widetilde{\Pi^h}\left(\tilde{\alpha}_{\widetilde{\mathcal{L}A}}^\vv,\tilde{\beta}_{\widetilde{\mathcal{L}A}}^\hh\right)&=e^{-t}\Pi^h\left(\tilde{\alpha}_{\widetilde{\mathcal{L}A}}^\vv,\tilde{\beta}_{\widetilde{\mathcal{L}A}}^\hh\right)=e^{-t}(\tilde{h}(\tilde{\alpha},\tilde{\beta})\circ p_{A})=\tilde{h}(\tilde{\alpha},\tilde{\beta})\circ p_{\tilde{A}},\\
((\textstyle\bigwedge^2\displaystyle \psi)(\Pi^{\tilde{h}}))\left(\tilde{\alpha}_{\widetilde{\mathcal{L}A}}^\hh,\tilde{\beta}_{\widetilde{\mathcal{L}A}}^\hh\right)&=\Pi^{\tilde{h}}\left(\psi^*\tilde{\alpha}_{\widetilde{\mathcal{L}A}}^\hh,\psi^*\tilde{\beta}_{\widetilde{\mathcal{L}A}}^\hh\right)=\Pi^{\tilde{h}}\left(\tilde{\alpha}_{\mathcal{L}\tilde{A}}^\hh,\tilde{\beta}_{\mathcal{L}\tilde{A}}^\hh\right)=0,\\
\widetilde{\Pi^h}\left(\tilde{\alpha}_{\widetilde{\mathcal{L}A}}^\hh,\tilde{\beta}_{\widetilde{\mathcal{L}A}}^\hh\right)&=e^{-t}\Pi^h\left(\tilde{\alpha}_{\widetilde{\mathcal{L}A}}^\hh,\tilde{\beta}_{\widetilde{\mathcal{L}A}}^\hh\right)=0.
\end{align*}
Therefore (\ref{Poisson corresponding with the Koszul-Vinbergization, the Poissonization equation}) holds.
\end{proof}

\begin{lemma}\label{L(TM oplus R)~ TT(M times R) Lie algebroid isomorphism}
As a Lie algebroid over $(TM\oplus\mathbb{R})\times \mathbb{R}\cong T(M\times\mathbb{R})$,
\begin{align*}
\widetilde{(\mathcal{L}(TM\oplus\mathbb{R}))}_{(0,1)^\hh}^{-}\cong TT(M\times\mathbb{R}).
\end{align*}
\end{lemma}

\begin{proof}
Let $\Phi$ be the left-symmetric algebroid isomorphism over a manifold $(TM\oplus\mathbb{R})\times\mathbb{R}$ in Lemma \ref{tilde TM oplus R cong T(M times R)} and $\varphi$ the left-symmetric algebroid isomorphism over $M\times\mathbb{R}$ in Lemma \ref{tilde TM oplus R cong T(M times R)}. Applying Proposition \ref{Jacobi iso to Lie iso} to the Lie algebroid isomorphism $\phi$ in Proposition \ref{L(TM oplus R) to T(TM oplus R)oplus R} and considering the composition map
\begin{align*}
\xymatrix{
\widetilde{(\mathcal{L}(TM\oplus\mathbb{R}))}_{(0,1)^\hh}^{-} \ar[r]^-{\tilde{\phi}}_-{\cong} \ar[d]_-{} \ar@{}[rd] & \widetilde{(T(TM\oplus\mathbb{R})\oplus\mathbb{R})}_{(0,1)}^{-} \ar[r]^-{\Phi}_-{\cong} \ar[d]^-{} \ar@{}[rd] & T(\widetilde{TM\oplus\mathbb{R}}) \ar[r]^-{T\varphi}_-{\cong} \ar[d]_-{} & TT(M\times\mathbb{R}) \ar[d]_-{}\\
\widetilde{(TM\oplus\mathbb{R})}_{(0,1)}^{-} \ar[r]^-{\mathrm{id}_{\widetilde{TM\oplus\mathbb{R}}}}_-{=} & \widetilde{(TM\oplus\mathbb{R})}_{(0,1)}^{-} \ar[r]^-{\mathrm{id}_{\widetilde{TM\oplus\mathbb{R}}}}_-{=} & \widetilde{(TM\oplus\mathbb{R})}_{(0,1)}^{-} \ar[r]^-{\varphi}_-{\cong} & (T(M\times\mathbb{R}))_{\tilde{\nabla}}
,}
\end{align*}
this gives a Lie algebroid isomorphism from $\widetilde{(\mathcal{L}(TM\oplus\mathbb{R}))}_{(0,1)^\hh}^{-}$ into $TT(M\times\mathbb{R}).$ In fact, by Proposition \ref{Jacobi iso to Lie iso}, $\tilde{\phi}$ is a Lie algebroid isomorphism. Since a left-symmetric algebroid isomorphism is a Lie algebroid isomorphism, $\Phi$ and $\varphi$ are Lie algebroid isomorphisms. it follows immediately that $T\varphi$ is a Lie algebroid isomorphism.
\end{proof}

\begin{rem}\label{3tsu-composition lift to lift}
For any $\tilde{X}$ in $\Gamma(\widetilde{TM})$, $\tilde{f}$ in $C^\infty(M\times\mathbb{R})$, it follows that
\begin{align*}
(T\varphi\circ \Phi\circ \tilde{\phi})((\tilde{X},\tilde{f})^\vv)=\left(\tilde{X}+\tilde{f}\frac{\partial}{\partial t}\right)^\vv,\ (T\varphi\circ \Phi\circ \tilde{\phi})((\tilde{X},\tilde{f})^\hh)=\left(\tilde{X}+\tilde{f}\frac{\partial}{\partial t}\right)^\hh.
\end{align*}
\end{rem}

Under the identifications in Lemma \ref{L(TM oplus R) TT(M times R) Lie algebroid isomorphism} and Lemma \ref{L(TM oplus R)~ TT(M times R) Lie algebroid isomorphism}, a Lie algebroid isomorphism $\psi: \widetilde{(\mathcal{L}(TM\oplus\mathbb{R}))}_{(0,1)^\hh}^{-}\rightarrow \mathcal{L}(\widetilde{(TM\oplus\mathbb{R})}_{(0,1)}^{-})$ coincides with $\mathrm{id}_{TT(M\times\mathbb{R})}:TT(M\times\mathbb{R})\rightarrow TT(M\times\mathbb{R})$, That is,
\begin{align}\label{sugoi composition is id}
(\rho_{\mathcal{L}(T(M\times\mathbb{R}))}\circ \mathcal{L}\varphi)\circ\psi\circ(T\varphi\circ\Phi\circ \tilde{\phi})^{-1}=\mathrm{id}_{TT(M\times\mathbb{R})}.
\end{align}

Let $(M,\nabla,h,E)$ be a Jacobi-Koszul-Vinberg manifold. Then $(h,E)$ is regarded as a Jacobi-Koszul-Vinberg structure on $((TM\oplus \mathbb{R},\bar{\nabla},\mathrm{pr}_1),(0,1))$. Therefore the Koszul-Vinbergization $\widetilde{(h,E)}$ of $(h,E)$ is a Koszul-Vinberg structure on $\widetilde{(TM\oplus \mathbb{R})}_{(0,1)}^-$. By Lemma \ref{tilde TM oplus R cong T(M times R)}, $(S^2\varphi)(\widetilde{(h,E)})$ is a Koszul-Vinberg structure on $(T(M\times \mathbb{R}))_{\tilde{\nabla}}$. Hence $\Pi^{(S^2\varphi)(\widetilde{(h,E)})}=(\bigwedge^2\mathcal{L}\varphi)(\Pi^{\widetilde{(h,E)}})$ holds by Proposition \ref{KV equation to Poisson equation}. On the other hand, by Theorem \ref{generalized ABB Jacobi} and Theorem \ref{JKV to Jacobi}, $\Pi^{(h,E)}$ is a Jacobi structure on $(\mathcal{L}(TM\oplus \mathbb{R}),(0,1)^\hh)$ and $(\tilde{\Lambda},\tilde{E}):=(\bigwedge^2\phi)(\Pi^{(h,E)})$ is a Jacobi structure on $(T(TM\oplus\mathbb{R})\oplus\mathbb{R},(0,1))$. Therefore by Proposition \ref{Jacobi equation to Poisson equation}, the Poissonization of $(\tilde{\Lambda},\tilde{E})$ coincides with $(\bigwedge^2\tilde{\phi})(\widetilde{\Pi^{(h,E)}})$, where $\widetilde{\Pi^{(h,E)}}$ is the Poissonization of $\Pi^{(h,E)}$. We define two Poisson structures $\pi_{\mathrm{JP}}$ and $\pi_{\mathrm{KVP}}$ on $TT(M\times\mathbb{R})$ by
\begin{align*}
&\pi_{\mathrm{JP}}:=({\textstyle\bigwedge^2} T\varphi\circ{\textstyle\bigwedge^2} \Phi\circ{\textstyle\bigwedge^2} \tilde{\phi})(\widetilde{\Pi^{(h,E)}}),\\
&\pi_{\mathrm{KVP}}:=(\textstyle\bigwedge^2\displaystyle \rho_{\mathcal{L}(T(M\times\mathbb{R}))}\circ\textstyle\bigwedge^2\displaystyle \mathcal{L}\varphi)(\Pi^{\widetilde{(h,E)}}).
\end{align*}
Then it follows that $\pi_{\mathrm{JP}}=\pi_{\mathrm{KVP}}$ by the equation (\ref{sugoi composition is id}) and Theorem \ref{psi Poisson isomorphism}. Since $(S^2\varphi)(\widetilde{(h,E)})$ is a Koszul-Vinberg structure on $(T(M\times \mathbb{R}))_{\tilde{\nabla}}$ if and only if $(M\times\mathbb{R},(S^2\varphi)(\widetilde{(h,E)}))$ is a Koszul-Vinberg manifold and 
$(\tilde{\Lambda}, \tilde{E})$ is a Jacobi structure on $(T(TM\oplus\mathbb{R})\oplus\mathbb{R},(0,1))$ if and only if $(TM\oplus\mathbb{R},\tilde{\Lambda}, \tilde{E})$, we obtain the following theorem.

\begin{theorem}\label{commute}
For any Jacobi-Koszul-Vinberg manifold $(M,\nabla, h,E)$, the following diagram is commutative:
\begin{align*}
\xymatrix{
\genfrac{}{}{0pt}{0}{(M,\nabla, h,E)}{\text{Jacobi-Koszul-Vinberg manifold}} \ar[r]^-{(\text{KV})}\ar[d]_-{\text{Theorem \ref{JKV to Jacobi}}} \ar@{}[rd]
& \genfrac{}{}{0pt}{0}{(M\times \mathbb{R},\tilde{\nabla},(S^2\varphi)(\widetilde{(h,E)}))}{\text{Koszul-Vinberg manifold}} \ar[d]^-{\text{Proposition \ref{ABB theorem}}}\\
\genfrac{}{}{0pt}{0}{(TM\oplus \mathbb{R},\tilde{\Lambda}, \tilde{E})}{\text{Jacobi manifold}} \ar[r]^-{(\text{P})} & \genfrac{}{}{0pt}{0}{(T(M\times\mathbb{R}), \pi_{\mathrm{JP}})=(T(M\times\mathbb{R}),\pi_{\mathrm{KVP}}),\qquad \quad}{\text{Poisson manifold}}
}
\end{align*}
where (KV) and (P) mean the Koszul-Vinbergization and the Poissonization, respectively.
\end{theorem}

At the end of this paper, we present examples of a Jacobi-Koszul-Vinberg structure on $\mathbb{R}^2$ and show that these structures induce Koszul-Vinberg, Jacobi and Poisson structures. Let $\nabla$ be the standard flat connection on $\mathbb{R}^2$ and ($x,y$) the global affine coordinate on $\mathbb{R}^2$ with respect to $\nabla$.  This means that 
\begin{align*}
\nabla_{\frac{\partial}{\partial x}} \frac{\partial}{\partial x}=\nabla_{\frac{\partial}{\partial x}} \frac{\partial}{\partial y}=\nabla_{\frac{\partial}{\partial y}} \frac{\partial}{\partial x}=\nabla_{\frac{\partial}{\partial y}} \frac{\partial}{\partial y}=0. 
\end{align*}
Set $h\in \Gamma (S^2T\mathbb{R}^2)$, $E\in \mathfrak{X} (\mathbb{R}^2)$ and $\alpha_i \in \Omega^1(\mathbb{R}^2)$ as follows;
\begin{align*}
h&=a_1\frac{\partial}{\partial x}\otimes\frac{\partial}{\partial x}+a_2\left(\frac{\partial}{\partial x}\otimes\frac{\partial}{\partial y}+\frac{\partial}{\partial y}\otimes\frac{\partial}{\partial x}\right)+a_3\frac{\partial}{\partial y}\otimes\frac{\partial}{\partial y},\\
E&=b_1\frac{\partial}{\partial x}+b_2\frac{\partial}{\partial y}, \\
\alpha_i&=f_idx+g_idy
\quad (a_1,a_2,a_3,b_1,b_2,f_i,g_i \in C^{\infty}(\mathbb{R}^2))
\end{align*}
In this setting, the terms appearing in Definition \ref{JKV} are described as follows:
\begin{enumerate}
    \item[(i)] $-(\nabla_{h^{\sharp}\alpha_1} h)(\alpha_2,\alpha_3)+\langle \alpha_1, E \rangle h(\alpha_2,\alpha_3) 
+(\nabla_{h^{\sharp}\alpha_2} h)(\alpha_1,\alpha_3)-\langle \alpha_2, E \rangle h(\alpha_1,\alpha_3)$
\vspace{2mm}\\
$\displaystyle\phantom{=====} =\left(\frac{\partial a_1}{\partial x}a_2-\frac{\partial a_2}{\partial y}a_2-\frac{\partial a_2}{\partial x}a_1+\frac{\partial a_1}{\partial y}a_3+b_1a_2-b_2a_1\right)(f_1g_2-g_1f_2)f_3$\\
$\displaystyle\phantom{=======} -\left(\frac{\partial a_3}{\partial y}a_2-\frac{\partial a_2}{\partial x}a_2-\frac{\partial a_2}{\partial y}a_3+\frac{\partial a_3}{\partial x}a_1+b_2a_2-b_1a_3\right)(f_1g_2-g_1f_2)g_3$,
\item[(ii)] $(\nabla_{E} h)(\alpha_2,\alpha_3)-\langle \alpha_3, \nabla_{h^{\sharp}\alpha_2} E \rangle
+\langle \alpha_2, E \rangle \langle \alpha_3, E \rangle$
\vspace{2mm}\\
$\displaystyle\phantom{====} =\left(\frac{\partial a_1}{\partial x}b_1+\frac{\partial a_1}{\partial y}b_2-a_1\frac{\partial b_1}{\partial x}-a_2\frac{\partial b_1}{\partial y}+b_1^2\right)f_2f_3$\\
$\displaystyle\phantom{======} +\left(\frac{\partial a_2}{\partial x}b_1+\frac{\partial a_2}{\partial y}b_2-a_1\frac{\partial b_2}{\partial x}-a_2\frac{\partial b_2}{\partial y}+b_1b_2\right)f_2g_3$\\
$\displaystyle\phantom{======} +\left(\frac{\partial a_2}{\partial x}b_1+\frac{\partial a_2}{\partial y}b_2-a_2\frac{\partial b_1}{\partial x}-a_3\frac{\partial b_1}{\partial y}+b_1b_2\right)g_2f_3$\\
$\displaystyle\phantom{======} +\left(\frac{\partial a_3}{\partial x}b_1+\frac{\partial a_3}{\partial y}b_2-a_2\frac{\partial b_2}{\partial x}-a_3\frac{\partial b_2}{\partial y}+b_2^2\right)g_2g_3,$
\item[(iii)] $\displaystyle\nabla_E E=\left(b_1\frac{\partial b_1}{\partial x}+b_2\frac{\partial b_1}{\partial y}\right)\frac{\partial}{\partial x}+\left(b_1\frac{\partial b_2}{\partial x}+b_2\frac{\partial b_2}{\partial y}\right)\frac{\partial}{\partial y}$.
\end{enumerate}
From these results, we obtain the following example of Jacobi-Koszul-Vinberg structures on $(\mathbb{R}^2,\nabla)$ by the straightforward calculations.

\begin{prop}
Suppose $h\in \Gamma (S^2T\mathbb{R}^2)$ and $E\in \mathfrak{X} (\mathbb{R}^2)$ are defined as follows;
\begin{align*}
h&=a_1\frac{\partial}{\partial x}\otimes\frac{\partial}{\partial x}+a_2\left(\frac{\partial}{\partial x}\otimes\frac{\partial}{\partial y}+\frac{\partial}{\partial y}\otimes\frac{\partial}{\partial x}\right)+a_3\frac{\partial}{\partial y}\otimes\frac{\partial}{\partial y},\\
E&=\lambda (x+y)\left(\frac{\partial}{\partial x}-\frac{\partial}{\partial y}\right), \\
a_i&=\alpha_i x^2+\beta_i xy+\gamma_i y^2. 
\quad (\alpha_i,\beta_i,\gamma_i,\lambda \in \mathbb{R},\; i=1,2,3) 
\end{align*}
Then, the pair $(h,E)$ is a Jacobi-Koszul-Vinberg structure on $(\mathbb{R}^2,\nabla)$ but not a Koszul-Vinberg structure if and only if the followings are satisfied;
\begin{align*}
\alpha_1&=-\alpha_2=\alpha_3=\gamma_3-\lambda, \\
\beta_1&=-\beta_2=\beta_3=2\gamma_3-\lambda, \\
\gamma_1&=-\gamma_2=\gamma_3. 
\quad (\gamma_3,\:\lambda \in \mathbb{R},\; \lambda \neq 0)
\end{align*}
\end{prop}
Note that $h$ is a Koszul-Vinberg structure on $(\mathbb{R}^2,\nabla)$ in the case of $\lambda=0$.
Hence we have a two-parameter family of Jacobi-Koszul-Vinberg structures on $(\mathbb{R}^2,\nabla)$:
\begin{align*}
 h&=\{(\gamma -\lambda)x+\gamma y\}(x+y)\left(\frac{\partial}{\partial x}\otimes\frac{\partial}{\partial x}-\frac{\partial}{\partial x}\otimes\frac{\partial}{\partial y}-\frac{\partial}{\partial y}\otimes\frac{\partial}{\partial x}+\frac{\partial}{\partial y}\otimes\frac{\partial}{\partial y}\right), \\
 E&=\lambda (x+y)\left(\frac{\partial}{\partial x}-\frac{\partial}{\partial y}\right). \quad\quad (\gamma, \lambda\in\mathbb{R})
\end{align*}
A Koszul-Vinberg structure $\tilde{h}$ on $(\mathbb{R}^3,\tilde{\nabla})$, which is obtained as the Koszul-Vinbergization of $(h,E)$, is as follows:  
 \begin{align*}
 \tilde{h}=e^{-z}(x+y)\Bigg\{\{(\gamma -\lambda)x+\gamma y&\}\left(\frac{\partial}{\partial x}\otimes\frac{\partial}{\partial x}-\frac{\partial}{\partial x}\otimes\frac{\partial}{\partial y}-\frac{\partial}{\partial y}\otimes\frac{\partial}{\partial x}+\frac{\partial}{\partial y}\otimes\frac{\partial}{\partial y}\right)\\
 &+\lambda\left(\frac{\partial}{\partial x}\otimes\frac{\partial}{\partial z}+\frac{\partial}{\partial z}\otimes\frac{\partial}{\partial x}-\frac{\partial}{\partial y}\otimes\frac{\partial}{\partial z}-\frac{\partial}{\partial z}\otimes\frac{\partial}{\partial y}\right)\Bigg\}.
 \end{align*}
A Jacobi structure $(\tilde{\Lambda},\tilde{E})$ on $\mathbb{R}^5$, which is obtained by Theorem \ref{JKV to Jacobi} from the Jacobi-Koszul-Vinberg structure $(h,E)$ on $(\mathbb{R}^2,\nabla)$, is as follows:  
\begin{align*}
 \tilde{\Lambda}=-(x+y)\Bigg\{\{(&\gamma -\lambda)x+\gamma y\}\left(\frac{\partial}{\partial x}\wedge\frac{\partial}{\partial x'}-\frac{\partial}{\partial x}\wedge\frac{\partial}{\partial y'}-\frac{\partial}{\partial y}\wedge\frac{\partial}{\partial x'}+\frac{\partial}{\partial y}\wedge\frac{\partial}{\partial y'}\right)\\
 &\qquad \qquad \qquad \qquad \qquad \qquad \qquad \qquad +\lambda\left(\frac{\partial}{\partial x}\wedge\frac{\partial}{\partial z'}-\frac{\partial}{\partial y}\wedge\frac{\partial}{\partial z'}\right)\Bigg\},\\
 \tilde{E}=-\lambda (x+y)&\left(\frac{\partial}{\partial x'}-\frac{\partial}{\partial y'}\right).
\end{align*}
Here $(x',y',z')$ are the fiber coordinates under the identification $\mathbb{R}^5\cong T\mathbb{R}^2\oplus\mathbb{R}$.

A Poisson structure $\pi$ on $\mathbb{R}^6$, which is obtained by Theorem \ref{generalized ABB} from the Koszul-Vinberg structure $\tilde{h}$ on $(\mathbb{R}^3,\tilde{\nabla})$, and coincides with the Poissonization of the Jacobi structure $(\tilde{\Lambda},\tilde{E})$ on $\mathbb{R}^5$ from Theorem \ref{commute}, is as follows:
\begin{align*}
 \pi=-e^{-z}(x+y)\Bigg\{\{(&\gamma -\lambda)x+\gamma y\}\left(\frac{\partial}{\partial x}\wedge\frac{\partial}{\partial x'}-\frac{\partial}{\partial x}\wedge\frac{\partial}{\partial y'}-\frac{\partial}{\partial y}\wedge\frac{\partial}{\partial x'}+\frac{\partial}{\partial y}\wedge\frac{\partial}{\partial y'}\right)\\
 &\qquad \qquad \quad +\lambda\left(\frac{\partial}{\partial x}\wedge\frac{\partial}{\partial z'}+\frac{\partial}{\partial z}\wedge\frac{\partial}{\partial x'}-\frac{\partial}{\partial y}\wedge\frac{\partial}{\partial z'}-\frac{\partial}{\partial z}\wedge\frac{\partial}{\partial y'}\right)\Bigg\}.
 \end{align*}
Here $(x',y',z')$ are the fiber coordinates under the identification $\mathbb{R}^6\cong T\mathbb{R}^3$.

\bigskip

\address{
Department of Mathematics \\
Faculty of Science Division II \\ 
Tokyo University of Science\\ 
1-3 Kagurazaka, Shinjuku-ku\\
Tokyo 162-8601\\
Japan
}
{n-kimura@rs.tus.ac.jp}
\address{
Academic Support Center \\
Kogakuin University\\
2665-1 Nakano-cho, Hachioji\\
Tokyo 192-0015\\
Japan
}
{kt13676@ns.kogakuin.ac.jp}

\end{document}